\documentclass[11pt,reqno]{amsart}
\usepackage[letterpaper,margin=1.05in,headheight=15pt]{geometry}
\usepackage{amssymb,booktabs,xcolor}
\usepackage{tikz}
\usetikzlibrary{arrows.meta}
\definecolor{ocean}{RGB}{23,70,105}
\definecolor{sky}{RGB}{178,222,235}
\definecolor{accent}{RGB}{200,70,10}
\definecolor{muted}{RGB}{167,184,193}
\definecolor{linkblue}{RGB}{47,151,182}
\usepackage[backend=biber,style=numeric,sorting=nyt,giveninits=true,maxbibnames=99,isbn=false,urldate=long]{biblatex}
\DeclareFieldFormat[article,incollection,inproceedings,misc,online]{title}{\mkbibemph{#1}}
\DeclareFieldFormat{journaltitle}{#1}
\DeclareFieldFormat[article]{volume}{\mkbibbold{#1}}
\renewbibmacro*{in:}{\ifentrytype{article}{}{\printtext{\bibstring{in}\intitlepunct}}}
\DeclareSourcemap{\maps[datatype=bibtex]{\map{\step[fieldsource=mrnumber,fieldtarget=usera]}\map{\step[fieldset=pagetotal,null]}}}
\defbibheading{bibliography}[\refname]{\section*{#1}}
\DeclareFieldFormat{usera}{\href{https://mathscinet.ams.org/mathscinet-getitem?mr=#1}{MR#1}}
\renewbibmacro*{addendum+pubstate}{\printfield{addendum}\newunit\newblock\printfield{pubstate}\newunit\newblock\printfield{usera}}
\usepackage[hypertexnames=false,colorlinks,linkcolor=linkblue,citecolor=linkblue,urlcolor=linkblue]{hyperref}
\usepackage{orcidlink}
\newtheorem{theorem}{Theorem}[section]
\newtheorem{lemma}[theorem]{Lemma}
\newcommand{\Z}{\mathbb Z}
\newcommand{\Q}{\mathbb Q}
\newcommand{\R}{\mathbb R}
\newcommand{\eps}{\varepsilon}
\newcommand{\tor}{\mathrm{tors}}
\newcommand{\Aut}{\operatorname{Aut}}
\newcommand{\vol}{\operatorname{vol}}

\newcommand{\dd}{\,\mathrm d}
\newcommand{\cP}{\mathcal P}
\newcommand{\cB}{\mathcal B}

\allowdisplaybreaks[2]
\usepackage{mathtools}
\usepackage[expansion=false]{microtype}
\newtheorem{proposition}[theorem]{Proposition}
\newtheorem{corollary}[theorem]{Corollary}

\theoremstyle{remark}
\newtheorem{remark}[theorem]{Remark}
\newcommand{\E}{\mathcal E}

\newcommand{\PP}{\mathbb P}
\newcommand{\ind}{\mathbf1}

\newcommand{\rad}{\operatorname{rad}}

\numberwithin{equation}{section}
\hypersetup{pdftitle={Counting elliptic curves over Q with prescribed torsion by discriminant and conductor},pdfauthor={Adrian Barquero-Sanchez}}
\title[Elliptic curves with prescribed torsion]{Counting elliptic curves over \texorpdfstring{$\Q$}{Q} with prescribed torsion\\ by discriminant and conductor}
\author[Adrian Barquero-Sanchez]{Adrian Barquero-Sanchez\,\orcidlink{0000-0001-7847-2938}}
\address{Escuela de Matem\'atica, Universidad de Costa Rica, San Jos\'e 11501, Costa Rica}
\address{Centro de Investigaci\'on en Matem\'atica Pura y Aplicada, Universidad de Costa Rica, San Jos\'e 2060, Costa Rica}
\email{adrian.barquero\_s@ucr.ac.cr}
\AddToHook{cmd/@settitle/before}{\global\topskip=2pt\relax}
\begin{document}
\widowpenalty=7000
\clubpenalty=7000
\begin{abstract}\vspace{-6pt}
\linespread{0.94}\selectfont
By Mazur's theorem, there are precisely fifteen possible isomorphism types for the rational torsion subgroup of an elliptic curve over $\Q$. For each such group $G$ and each $\sigma\in\{+1,-1\}$, we count $\Q$-isomorphism classes of elliptic curves $E/\Q$ satisfying $E(\Q)_{\tor}\simeq G$ and $\operatorname{sgn}(\Delta_E)=\sigma$, where $\Delta_E$ denotes the minimal discriminant of $E$. Let $D_G^\sigma(X)$ count those with $|\Delta_E|\le X$ and $N_G^\sigma(X)$ those with conductor $N_E\le X$. For each nontrivial $G$ we prove that there exist an integer $d=d(G)\in\{2,3,4,6,12,18,24\}$ and explicit constants $A_G^\sigma,B_G^\sigma,C_G^\sigma$ such that
\[
\begin{aligned}
 D_G^\sigma(X)&=X^{1/d}(A_G^\sigma\log X+B_G^\sigma)+O_G(X^{1/d-1/200}),\\
 N_G^\sigma(X)&=C_G^\sigma X^{6/(6+d)}+O_G(X^{6/(6+d)-1/2000}).
\end{aligned}
\]
The first formula is unconditional. So is the second when the count is restricted to curves of naive height $H(E)\le X^{\theta}$ with $\theta=\frac{201}{200}\cdot\frac{6d}{6+d}$. Without this restriction, the second formula and its consequences assume a height moment implied by the truncated Vojta conjecture. The integer $d$ is characterized by the Harron--Snowden estimate \mbox{$\#\{[E]:E(\Q)_{\tor}\simeq G,\,H(E)\le X\}\asymp_G X^{1/d}$} for naive height $H$.

A logarithm occurs for at least one sign precisely when $G$ is cyclic of order $2,3,4$ or $6$. We also show that the relative frequency of two torsion groups can depend on whether elliptic curves are ordered by naive height, discriminant, or conductor, although almost all curves with nontrivial torsion have torsion $\Z/2\Z$ in each of the three orderings (under the height moment for the conductor).

Finally, we show that trivial torsion has density one unconditionally by discriminant and under the height moment by conductor. Under the same moment its counts in both orderings, summed over the two signs $\sigma=\pm1$, are asymptotic to constant multiples of $X^{5/6}$.
\end{abstract}
\maketitle\enlargethispage{8pt}
\vspace{-2.35em}
\section{Introduction and statement of results}
\begingroup\linespread{0.95}\selectfont
\subsection{Which torsion group occurs more often?}\label{opening}
Let $E$ be an elliptic curve over $\Q$. A celebrated theorem of Mazur~\cite{Maz} gives the complete list of fifteen possible isomorphism types of the rational torsion subgroup $E(\Q)_{\tor}$. Once it is known which groups occur, it is natural to ask how often each of them does: how are elliptic curves over $\Q$ distributed among these fifteen groups? For instance, writing $C_n=\Z/n\Z$, which occurs more often,
\[
             E(\Q)_{\tor}\simeq C_3
             \qquad\text{or}\qquad
             E(\Q)_{\tor}\simeq C_2\times C_2\,?
\]

As we shall see, the answer depends on how the curves are ordered. The most common ordering is by naive height. Every elliptic curve over $\Q$ has a unique equation $y^2=x^3+Ax+B$ with integers $A$ and $B$ such that no prime $p$ satisfies both $p^4\mid A$ and $p^6\mid B$. We call it the primitive short equation of $E$, and define the naive height of $E$ by $H(E)=\max\{4|A|^3,27B^2\}$. By a theorem of Duke~\cite{Duke}, $100\%$ of elliptic curves ordered by naive height have trivial rational torsion. Harron and Snowden~\cite{HS} determined the order of growth for each of the fifteen groups. For both groups above, the number of curves of height at most $X$ is of order $X^{1/3}$.

The naive height measures the size of the coefficients, and counting by height amounts to counting lattice points. For many arithmetic questions, however, it is more natural to measure the complexity of $E$ through its reduction at each prime. Two invariants do this: the minimal discriminant $\Delta_E$ and the conductor $N_E$. Both are divisible exactly by the primes of bad reduction, but they weight these primes differently. The exponent $v_p(\Delta_E)$ can be arbitrarily large, whereas $v_p(N_E)$ is $1$ when the reduction is multiplicative and $2$ when it is additive and $p\ge5$, and it never exceeds $8$~\cite[Chapter~IV, \S10]{SilAdv}. Of the two, the conductor is the deeper invariant: it is the level of the modular form attached to $E$, and it enters the functional equation of $L(E,s)$.

In this paper we count elliptic curves over $\Q$ with a prescribed torsion subgroup and a prescribed sign of the minimal discriminant, ordered by $|\Delta_E|$ and by $N_E$. For each of the fourteen nontrivial groups we obtain asymptotic formulas with power-saving error terms and explicit leading constants (Theorems~\ref{thD}, \ref{thN} and~\ref{thNH}, stated in Section~\ref{notation}). The discriminant count is unconditional. The conductor count is unconditional for curves whose height is not much larger than is typical for their conductor, and in general it assumes a height moment implied by the truncated Vojta conjecture, for which a proof has recently been claimed (Section~\ref{hyp}).

The table below compares the three orderings. We count each $\Q$-isomorphism class once and give the orders of growth and the ratio $R(X)$ of the $C_3$ count to the $C_2\times C_2$ count.
\[
\begin{array}{@{}lcccl@{}}
\toprule
 \text{Bound} & C_3 & C_2\times C_2 & R(X) & \text{Coefficient}\\
\midrule
 H(E)\le X & X^{1/3} & X^{1/3} & \to\kappa_H & \kappa_H\approx 1.00441\\
 |\Delta_E|\le X & X^{1/3}\log X & X^{1/3} & \sim\kappa_\Delta\log X & \kappa_\Delta\approx 0.27169\\
 N_E\le X & X^{2/3} & X^{2/3} & \to\kappa_N & \kappa_N\approx 0.16164\\
\bottomrule
\end{array}
\]
By height $C_3$ leads narrowly. By discriminant its lead grows without bound. By conductor the comparison reverses. Proposition~\ref{reverse} proves all three assertions. In the limit there are about six curves with torsion $C_2\times C_2$ for every one with torsion $C_3$ in conductor order, although the convergence is slow (Section~\ref{ss:convergence}).

\par\endgroup
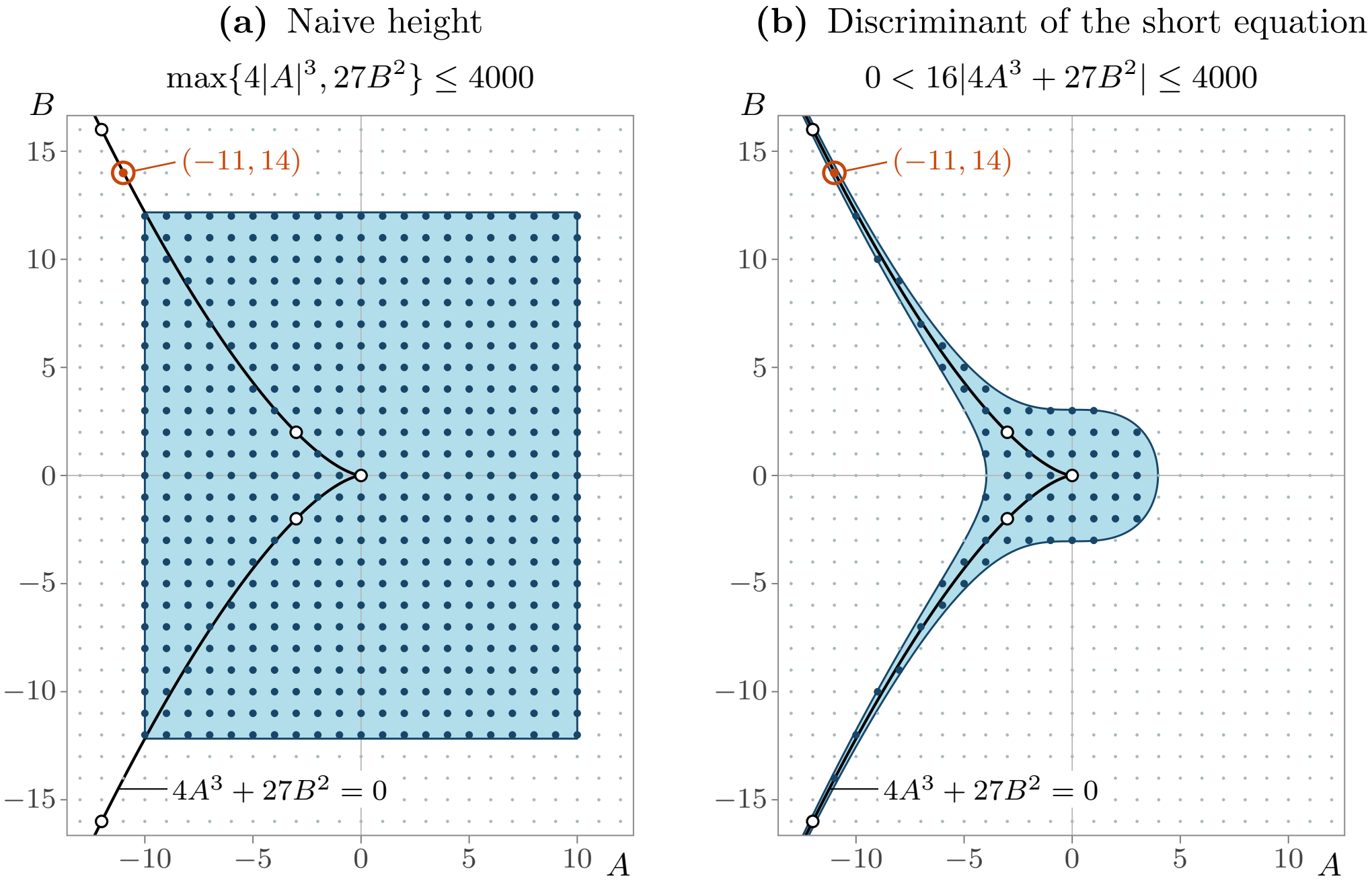
\begin{figure}[!b]
\centering
\makebox[\linewidth][c]{%
\begin{tikzpicture}[x=6.05pt,y=6.05pt,font=\footnotesize,
  boundary/.style={draw=ocean,line width=.55pt,line join=round},
  sing/.style={draw=black,line width=.8pt,line join=round,line cap=round}]
\def\cutoff{4000}
\def\basepanel{%
 \foreach \k in {-10,-5,0,5,10}{
   \draw[black!55,line width=.35pt] (\k,-16.65)--++(0,-.37) node[below,inner sep=1.4pt,font=\scriptsize,text=black!75] {$\k$};}
 \foreach \k in {-15,-10,-5,0,5,10,15}{
   \draw[black!55,line width=.35pt] (-13.6,\k)--++(-.3,0) node[left,inner sep=1pt,font=\scriptsize,text=black!75] {$\k$};}
 \node at (11.9,-18) {$A$};
 \node at (-14.75,17.2) {$B$};}
\def\frameaxes{%
 \draw[black!28,line width=.35pt] (-13.6,0)--(12.6,0) (0,-16.65)--(0,16.65);}
\def\outerframe{\draw[black!45,line width=.38pt] (-13.6,-16.65) rectangle (12.6,16.65);}
\def\cubic{%
 \begin{scope}
  \clip (-13.6,-16.65) rectangle (12.6,16.65);
  \draw[sing] plot[variable=\t,domain=-3.6:3.6,samples=161]
    ({-\t*\t},{.38490018*\t*\t*\t});
 \end{scope}}
\def\points#1{%
 \foreach \a in {-13,...,12}{
  \foreach \b in {-16,...,16}{
   \pgfmathtruncatemacro{\testD}{4*\a*\a*\a+27*\b*\b}
   \ifnum\testD=0
      \draw[black,fill=white,line width=.6pt] (\a,\b) circle[radius=1.6pt];
   \else
     \ifnum#1=1
       \pgfmathtruncatemacro{\keep}{max(abs(4*\a*\a*\a),27*\b*\b)<=\cutoff}
     \else
       \pgfmathtruncatemacro{\keep}{abs(\testD)<=\cutoff/16}
     \fi
     \ifnum\keep=1
       \fill[ocean] (\a,\b) circle[radius=1.05pt];
     \else
       \fill[muted] (\a,\b) circle[radius=.45pt];
     \fi
   \fi
  }
 }}
\def\labels{%
  \draw[accent,line width=.5pt] (-10.45,14.1)--(-8.55,14.5);
  \node[anchor=west,fill=white,text=accent,inner sep=1.4pt,font=\scriptsize] at (-8.6,14.5) {$(-11,14)$};
  \draw[accent,line width=.9pt] (-11,14) circle[radius=3pt];
  \fill[accent] (-11,14) circle[radius=1.25pt];
  \draw[black,line width=.4pt] (-11.24,-14.5)--(-8.95,-14.5);
  \node[anchor=west,fill=white,inner sep=1.4pt,font=\scriptsize] at (-9,-14.5) {$4A^3+27B^2=0$};}
\begin{scope}
 \node[font=\small] at (-.5,20.9) {\textbf{(a)}\enspace Naive height};
 \node at (-.5,18.4) {$\max\{4|A|^3,27B^2\}\le 4000$};
 \basepanel
 \pgfmathsetmacro{\Bmax}{sqrt(\cutoff/27)}
 \fill[sky] (-10,-\Bmax) rectangle (10,\Bmax);
 \frameaxes
 \draw[boundary] (-10,-\Bmax) rectangle (10,\Bmax);
 \cubic
 \points{1}
 \labels
 \outerframe
\end{scope}
\begin{scope}[xshift=199pt]
 \node[font=\small] at (-.5,20.9) {\textbf{(b)}\enspace Discriminant of the short equation};
 \node at (-.5,18.4) {$0<16|4A^3+27B^2|\le 4000$};
 \basepanel
 \begin{scope}
   \clip (-13.6,-16.65) rectangle (12.6,16.65);
   \def\c{3.96850263}
   \def\outerplot{plot[variable=\t,domain=-4.1:4.1,samples=181]
    ({\c-\t*\t},{.38490018*\t*sqrt((\t*\t-3*\c)*\t*\t+3*\c*\c)})}
   \def\innerplot{plot[variable=\t,domain=3.05:-3.05,samples=141]
    ({-\c-\t*\t},{.38490018*\t*sqrt((\t*\t+3*\c)*\t*\t+3*\c*\c)})}
   \path[fill=sky] \outerplot -- plot[variable=\t,domain=3.05:-3.05,samples=141]
    ({-\c-\t*\t},{.38490018*\t*sqrt((\t*\t+3*\c)*\t*\t+3*\c*\c)}) -- cycle;
   \frameaxes
   \draw[boundary] \outerplot;
   \draw[boundary] \innerplot;
 \end{scope}
 \cubic
 \points{2}
 \labels
 \outerframe
\end{scope}
\end{tikzpicture}%
}
\caption{The coefficient lattice at $X=4000$, with equal scales on both axes. Blue dots mark nonsingular pairs satisfying the bound, before imposing primitivity. The black curve is the singular cubic $4A^3+27B^2=0$, and open circles mark the excluded lattice points on it. The point $(-11,14)$ is very close to this cubic but not on it, since $4A^3+27B^2=-32$ there.}\label{fig:boxcusp}
\end{figure}

\subsection{Why the ordering matters}\label{whyordering}
The naive height has long been the standard ordering because the condition $H(E)\le X$ confines the integral coefficients of the primitive short equation to a box (Figure~\ref{fig:boxcusp}(a)), determined by
\[
 H(E)\le X
 \quad\Longleftrightarrow\quad
 |A|\le (X/4)^{1/3}\quad\text{and}\quad |B|\le (X/27)^{1/2}.
\]
One counts the lattice points in this box and then imposes nonsingularity and primitivity. The box has area $4(X/4)^{1/3}(X/27)^{1/2}$, and primitive pairs have density $\prod_p(1-p^{-10})=1/\zeta(10)$ among all integral pairs. This gives $\#\{E: H(E)\le X\}=c_HX^{5/6}+O(X^{1/2})$ with $c_H=2^{4/3}/(3^{3/2}\zeta(10))$ (see, for example, Brumer~\cite[Lemma~4.3]{Bru} and Barquero-Sanchez and Mora-Mora~\cite[Theorem~4.5]{BMM}).

Until very recently, asymptotics even for the total counts by minimal discriminant and conductor remained out of reach. The first difficulty appears even before minimization. The short equation $y^2=x^3+Ax+B$ has discriminant $\Delta_{\rm short}=-16(4A^3+27B^2)$, which differs from the minimal discriminant $\Delta_E$ at most by a twelfth power at the primes $2$ and $3$. In the bound
\[
 0<|\Delta_{\rm short}|=16|4A^3+27B^2|\le X,
\]
two arbitrarily large terms can nearly cancel, and this gives rise to the unbounded branches in Figure~\ref{fig:boxcusp}(b).

Consider the point $(-11,14)$, circled in orange in Figure~\ref{fig:boxcusp}. The curve $E:y^2=x^3-11x+14$ has
\[
 H(E)=\max\{5324,5292\}=5324,\qquad
 \Delta_{\rm short}=-16(-5324+5292)=512.
\]
Since $512=2^9$ has no nontrivial twelfth-power divisor, the equation is already minimal and $\Delta_E=\Delta_{\rm short}=512$. At $X=4000$, as in Figure~\ref{fig:boxcusp}, the pair $(-11,14)$ therefore lies outside the height box, since $H(E)>X$, whereas $E$ is counted by minimal discriminant, since $|\Delta_E|\le X$.

How do the areas of the two regions in Figure~\ref{fig:boxcusp} grow with $X$? Both have exact order $X^{5/6}$, although only the first region is bounded. To see this, rescale the coefficients by
\[
 u=(4/X)^{1/3}A,\qquad v=(27/X)^{1/2}B,\qquad
 \dd A\dd B=\frac{X^{5/6}}{4^{1/3}\,3^{3/2}}\,\dd u\dd v .
\]
In the new coordinates the two conditions become $|u|,|v|\le1$ and $0<|u^3+v^2|\le1/16$, which no longer involve $X$. Each area is therefore $X^{5/6}/(4^{1/3}\,3^{3/2})$ times the area of a fixed region in the $(u,v)$-plane. The square $|u|,|v|\le1$ has area $4$, and with the density $1/\zeta(10)$ this recovers the height count above. The second fixed region is unbounded, but its area is finite. Indeed, at $u=-t$ with $t\ge1$, each branch has vertical width
\[
 \sqrt{t^3+1/16}-\sqrt{t^3-1/16}\sim \frac{1}{16t^{3/2}}\qquad(t\to\infty),
\]
which is integrable at infinity. Both areas are therefore constant multiples of $X^{5/6}$. By discriminant and by conductor, asymptotic formulas for the total counts were obtained only recently, by Chan and Koymans~\cite{CK} and by Jeong, Oh and Park~\cite{JOP}, by means of the $abc$ conjecture and a truncated form of Vojta's conjecture, respectively. Their leading terms are again constant multiples of $X^{5/6}$ (Section~\ref{unrestricted}), so all three orderings share the exponent $5/6$. Between height and discriminant the difference lies in the shape of the region and not in the exponent: to pass from an area to a count in panel~(b), one must control the lattice points far along the branches.

The conductor presents a further difficulty. At a prime $p$ of multiplicative reduction of Kodaira type $\mathrm I_n$ we have $v_p(\Delta_E)=n$ but $v_p(N_E)=1$, however large $n$ is. Consider, for example, the family
\[
 E_b:\quad y^2+xy+by=x^3,\qquad b\in\Z\setminus\{0\},
\]
the specialization $a=1$ of the $C_3$ model of Section~\ref{ss:special}. The point $(0,0)$ has order three, since its tangent $y=0$ meets the cubic there with multiplicity three. The invariants $c_4=1-24b$ and $\Delta=b^3(1-27b)$ are coprime. Thus the equation is minimal and every prime of bad reduction is multiplicative. For $b=-162$ we obtain
\[
 |\Delta_{E_b}|=2^3\cdot3^{12}\cdot5^4\cdot7=18\,600\,435\,000,
 \qquad N_{E_b}=2\cdot3\cdot5\cdot7=210.
\]
In particular, the factor $3^{12}$ in the minimal discriminant contributes just $3$ to the conductor. At $X=4000$, as in Figure~\ref{fig:boxcusp}, the conductor count includes this curve even though $|\Delta_{E_b}|$ exceeds $X$ by a factor of more than four million.

The gap is unbounded even within this family. Since $N_{E_b}$ is the product of the distinct primes dividing $b(1-27b)$, we have
\[
 \frac{|\Delta_{E_b}|}{N_{E_b}}\ge
 \frac{|b^3(1-27b)|}{|b(1-27b)|}=b^2.
\]
Thus the ratio $|\Delta_E|/N_E$ is unbounded, already within this family. Equivalently, there is no constant $C$ such that every curve with $N_E\le X$ satisfies $|\Delta_E|\le CX$: the curves of conductor at most $X$ cannot be confined to a discriminant region of comparable size.

Two different operations are at work in this family. Passing from $b^3(1-27b)$ to $b(1-27b)$ removes a repeated polynomial factor. To obtain the conductor we must still replace the integer $b(1-27b)$ by the product of the distinct primes dividing it, and this second operation depends on the factorization of each individual value.

\smallskip\noindent\emph{How large can the discriminant be compared with the conductor?}
Szpiro's conjecture~\cite{Szp} predicts that for every $\eps>0$, uniformly over elliptic curves $E/\Q$,
\[
 |\Delta_E|\ll_\eps N_E^{6+\eps}.
\]
This suggests measuring the discrepancy on a logarithmic scale. For the curve of conductor $210$ above, $|\Delta_E|/N_E=88\,573\,500$, yet its \emph{Szpiro ratio} is
\[
 \frac{\log|\Delta_E|}{\log N_E}
 =\frac{\log(18\,600\,435\,000)}{\log 210}\approx 4.4223.
\]

In the family $E_b$ one sees directly how the $abc$ conjecture of Masser~\cite{Mas} and Oesterl\'e~\cite{Oes} bounds the discriminant in terms of the conductor. Write $\rad(m)$ for the product of the distinct primes dividing a nonzero integer $m$. The $abc$ conjecture asserts that for every $\eps>0$ and all pairwise coprime nonzero integers $a,b,c$ with $a+b=c$,
\[
 \max\{|a|,|b|,|c|\}\ll_\eps\rad(abc)^{1+\eps}.
\]
We apply it to the identity $27b+(1-27b)=1$, whose terms are pairwise coprime. Every prime of bad reduction of $E_b$ is multiplicative, so $N_{E_b}=\rad\bigl(b(1-27b)\bigr)$, and hence $\rad\bigl(27b(1-27b)\bigr)\le3N_{E_b}$. Therefore
\[
 |b|\ll_\eps \rad\bigl(27b(1-27b)\bigr)^{1+\eps}
 \ll_\eps N_{E_b}^{1+\eps}.
\]
Since $|\Delta_{E_b}|=|b|^3|1-27b|\le28|b|^4$, it follows that $|\Delta_{E_b}|\ll_\eps N_{E_b}^{4+\eps}$ for every $\eps>0$. Thus the gap $|\Delta_{E_b}|/N_{E_b}\ge b^2$, although unbounded, is at most polynomial in the conductor, as Szpiro's conjecture predicts.

For general $E/\Q$, Oesterl\'e~\cite[pp.~169--170]{Oes} showed that $abc$ is equivalent to the \emph{modified Szpiro conjecture}. For the invariants of a global minimal equation it asserts that, for every $\eps>0$,
\[
 H(E)\asymp\max\{|c_4|^3,c_6^2\}\ll_\eps N_E^{6+\eps}.
\]
The identity $c_4^3-c_6^2=1728\Delta_E$ immediately gives the classical discriminant bound. The comparison with $H(E)$ follows by passing to the primitive short equation (Lemma~\ref{scale}).

\smallskip\noindent\emph{How often do large heights occur?}
For $N_E\le X$ the modified Szpiro conjecture, in the form $H(E)\ll_\eps N_E^{6+\eps}$ just displayed, places the coefficients in the box $H(E)\le C_\eps X^{6+\eps}$. Its area grows like $X^{5+5\eps/6}$, whereas the conductor count is expected to grow like $X^{5/6}$. To obtain an asymptotic formula we must therefore estimate how many curves of conductor at most $X$ lie far out in this box. The height moment \eqref{HM} below supplies precisely such an estimate.

\subsection{From total counts to prescribed torsion}\label{unrestricted}
Can the distribution among the fifteen groups be recovered from an asymptotic formula for the total number of curves? It cannot. By minimal discriminant and by conductor, the combined contribution of all fourteen nontrivial groups is smaller than the error terms in the total counts \eqref{CKsum} and \eqref{JOPcount} recalled below (see \eqref{nontriv}). To detect these curves we must count them directly.

We now recall the two asymptotic formulas for the total counts obtained recently, together with the hypotheses on which they rest. Section~\ref{hyp} collects all the hypotheses of the paper.

Write $D_{\rm all}^{\sigma}(X)$ for the number of $\Q$-isomorphism classes with $0<\sigma\Delta_E\le X$, where $\sigma\in\{+1,-1\}$, and $D_{\rm all}(X)=D_{\rm all}^+(X)+D_{\rm all}^-(X)$. Write $N_{\rm all}(X)$ for the number with $N_E\le X$. Both counts include every torsion group. The order $X^{5/6}$ was anticipated by Brumer and McGuinness~\cite{BM} for the discriminant and by Watkins~\cite[Heuristic~4.1]{Wat} for the conductor.
Until recently only the bounds $X^{5/6}\ll N_{\rm all}(X)\ll_\eps X^{1+\eps}$ were known, the lower one by Fouvry, Nair and Tenenbaum~\cite{FNT} and the upper one by Duke and Kowalski~\cite{DK}. Fouvry, Nair and Tenenbaum~\cite[p.~488]{FNT} already anticipated that an asymptotic formula by discriminant would be very delicate.

\smallskip\noindent\emph{Minimal discriminant.}
The difference $c_4^3-c_6^2$ brings us back to the cancellation in Figure~\ref{fig:boxcusp}(b). Suppose that for some fixed $3/8<\lambda\le1/2$ we have
\[
 |x^3-y^2|\gg_\lambda x^\lambda
 \qquad(x,y\in\Z,\ x>0,\ x^3\ne y^2).
\]
This is a weak form of Hall's conjecture~\cite{Hall}, whose original form is the endpoint case $\lambda=1/2$. It bounds how close an integral point $(x,y)$ can come to the cuspidal cubic $x^3=y^2$. The short equation $y^2=x^3+Ax+B$ has invariants $(c_4,c_6)=(-48A,-864B)$, which differ from those of a minimal equation at most by a fourth and a sixth power at the primes $2$ and $3$. In the coordinates $(x,y)=(-48A,-864B)$ the cuspidal cubic is the singular cubic $4A^3+27B^2=0$ of Figure~\ref{fig:boxcusp}, so the hypothesis bounds how far along its branches a curve of bounded discriminant can lie. Under this hypothesis Chan and Koymans~\cite[Theorem~1.1]{CK} prove, for every $\eps>0$,
\begin{equation}\label{CKcount}
 D_{\rm all}^{\pm}(X)=c_\Delta^\pm X^{5/6}
      +O_{\lambda,\eps}\big(X^{1/6+1/(4\lambda)+\eps}\big).
\end{equation}
The leading constants for the two signs are
\[
 c_\Delta^+=\frac{\sqrt3}{10\zeta(10)}
    \int_1^\infty\frac{\dd t}{\sqrt{t^3-1}}\approx0.4202367,
 \qquad c_\Delta^-=\sqrt3\,c_\Delta^+\approx0.7278713.
\]
Under $abc$ we may take $\lambda$ arbitrarily close to $1/2$ from below. Summing over signs and writing $c_\Delta=c_\Delta^++c_\Delta^-$ gives
\begin{equation}\label{CKsum}
 D_{\rm all}(X)=c_\Delta X^{5/6}+O_\eps(X^{2/3+\eps}).
\end{equation}

\smallskip\noindent\emph{Conductor.}
Under the truncated Vojta conjecture for rational points over $\Q$, denoted by \hyperref[V]{(V)} and stated in Section~\ref{heightcut}, Jeong, Oh and Park~\cite[Theorem~1.1]{JOP} prove that for every $\eps>0$
\begin{equation}\label{JOPcount}
 N_{\rm all}(X)=c_N X^{5/6}+O_\eps(X^{7/9+\eps}).
\end{equation}
Here $c_N$ is the product of a real area and local factors given in \eqref{totals}. Their strict cutoff $N_E<X$ gives our convention $N_E\le X$ on replacing $X$ by $\lfloor X\rfloor+1$, which leaves the displayed error unchanged.

\smallskip\noindent\emph{Prescribed torsion.}
How much of each total comes from the fourteen nontrivial groups? For a group $G$ in Mazur's list let $D_G(X)$ and $N_G(X)$ be the numbers of $\Q$-isomorphism classes with $E(\Q)_{\tor}\simeq G$ and with $|\Delta_E|\le X$, respectively $N_E\le X$ (Section~\ref{notation} separates them by the sign of $\Delta_E$), and put
\[
 D_*(X)=\sum_{G\ne\{0\}}D_G(X),\qquad N_*(X)=\sum_{G\ne\{0\}}N_G(X),
\]
the sums running over the fourteen nontrivial groups. For the conductor we use a height moment, stated in~\eqref{HM}, to control curves of bounded conductor and exceptionally large height, such as the curve $E_{-162}$ of Section~\ref{whyordering}, whose naive height exceeds $2\cdot10^{18}$ although its conductor is $210$. This is the only consequence of the truncated Vojta conjecture~\hyperref[V]{(V)} used in our counts for nontrivial torsion. In fact \eqref{HM} suffices for both total counts as well (Proposition~\ref{totalsHM}).

Our Theorems~\ref{thD} and~\ref{thN} give asymptotics for each nontrivial group and each sign. Summing them yields
\begin{equation}\label{nontriv}\begin{aligned}
 D_*(X)&\sim\frac{17}{24\zeta(6)}X^{1/2}\log X
            &&\text{unconditionally},\\
 N_*(X)&\sim\big(C_{C_2}^++C_{C_2}^-\big)X^{3/4}
&&\text{under the height moment \eqref{HM}}.
\end{aligned}\end{equation}
In both lines the entire leading term comes from curves with $E(\Q)_{\tor}\simeq C_2$.

Since $X^{1/2}\log X=o(X^{2/3})$ and $X^{3/4}=o(X^{7/9})$, these contributions lie below the error bounds in \eqref{CKsum} and \eqref{JOPcount}, as announced above, and removing them preserves both main terms and both error bounds. For density one, elementary lower bounds for the totals suffice (Corollary~\ref{density}).

\subsection{Notation and main results}\label{notation}
We now count curves by torsion group and sign of the minimal discriminant.
Let $\E$ be the set of $\Q$-isomorphism classes of elliptic curves over $\Q$. Table~\ref{groups} lists the fifteen groups in Mazur's theorem. Recall that $H(E)=\max\{4|A|^3,27B^2\}$ is computed from the primitive short equation $y^2=x^3+Ax+B$ of $E$, in which no prime $p$ satisfies both $p^4\mid A$ and $p^6\mid B$. We set
\[
 H_G(X)=\#\{[E]\in\E:E(\Q)_{\tor}\simeq G,\ H(E)\le X\}.
\]
Harron and Snowden~\cite[Theorems 1.1 and 1.5]{HS} proved for all fifteen groups that \mbox{$H_G(X)\asymp_G X^{1/d}$}, with $d=d(G)$ as in Table~\ref{groups}. Their height is $\max\{|A|^3,B^2\}$, which gives the same orders of growth but different leading constants. Cullinan, Kenney and Voight~\cite[Corollary~1.3.6]{CKV} use the height $H(E)$, with the factors $4$ and $27$, and give asymptotic formulas for $H_G(X)$ with power-saving error terms. We use $H(E)$ throughout, and in particular in the constant $\kappa_H$ of the table in Section~\ref{opening}.

The discriminant $\Delta_E$ of a global minimal equation is positive precisely when $E(\R)$ has two connected components. For $\sigma\in\{+1,-1\}$ and $X\ge1$ put
\begin{align*}
 D_G^\sigma(X)&=\#\{[E]\in\E:E(\Q)_{\tor}\simeq G,\ 0<\sigma\Delta_E\le X\},\\
 N_G^\sigma(X)&=\#\{[E]\in\E:E(\Q)_{\tor}\simeq G,\ N_E\le X,\ \sigma\Delta_E>0\}.
\end{align*}
We write $D_G(X)=D_G^+(X)+D_G^-(X)$ and $N_G(X)=N_G^+(X)+N_G^-(X)$, and more generally omit $\sigma$ to indicate the sum over both signs. A subscript $*$ denotes all nontrivial torsion groups together, and $\mathrm{all}$ includes the trivial group.

Our first main result gives the asymptotic formulas for the discriminant counts.

\begin{theorem}\label{thD}
Let $G\ne\{0\}$ be a group in Table~\ref{groups}, let $d=d(G)$ be as in that table, so that $H_G(X)\asymp X^{1/d}$, and let $\sigma=\pm1$. Then, unconditionally, there are constants $A_G^\sigma,B_G^\sigma$ such that
\[
 D_G^\sigma(X)=X^{1/d}\big(A_G^\sigma\log X+B_G^\sigma\big)
             +O_G(X^{1/d-1/200}).
\]
The nonzero logarithmic coefficients are precisely
\begin{align*}
 A_{C_2}^+&=\frac{17}{24\zeta(6)},&
 A_{C_3}^+=A_{C_3}^-&=\frac1{4\zeta(4)},\\
 A_{C_4}^+&=\frac3{8\zeta(3)},&
 A_{C_6}^+&=\frac5{24\zeta(2)}.
\end{align*}
For $G\in\{C_2,C_3,C_4,C_6\}$, formulas \eqref{logconstant} and \eqref{second} give $A_G^\sigma$ and $B_G^\sigma$, respectively. For every other nontrivial $G$, $A_G^\sigma=0$ and \eqref{finiteconstant} gives $B_G^\sigma$. Whenever $A_G^\sigma=0$, we have $B_G^\sigma>0$, except when $G$ is noncyclic and $\sigma=-1$. In that case $D_G^-(X)=0$ for all $X$: every curve with $C_2\times C_2\subseteq E(\Q)_{\tor}$ has three rational $2$-torsion points, hence $E(\R)$ has two components and $\Delta_E>0$. See Table~\ref{coeffs} for the individual cases.
\end{theorem}

Theorem~\ref{thD} shows that the sign of the discriminant matters. For $C_2$, $C_4$ and $C_6$ the logarithm occurs only for positive discriminants, whereas for $C_3$ both signs have the same logarithmic coefficient. For the negative sign the constants of $C_2$ and $C_4$ have closed forms (Section~\ref{bothconst}):
\begin{equation}\label{negative}
 B_{C_2}^-=\frac{17\pi}{48\zeta(6)},\qquad
 B_{C_4}^-=\frac{3\pi\sqrt2}{8\zeta(3)} .
\end{equation}

\begin{table}[!ht]
\renewcommand{\arraystretch}{0.96}\caption{Orders of growth, summed over signs. The column $N_G(X)$, and for $G=\{0\}$ also the column $D_G(X)$, assume \eqref{HM} (Theorem~\ref{thN} and Section~\ref{trivial}). Here $m_G=|\Aut G|$ is the number of parameter pairs per curve with torsion exactly $G$ (Lemma~\ref{marks}).}\label{groups}
\centering\small
\begin{tabular}{@{}lrrccc@{}}
\toprule
$G$&$d$&$m_G$&$H_G(X)$&$D_G(X)$&$N_G(X)$\\
\midrule
$\{0\}$&$6/5$&---&$X^{5/6}$&$X^{5/6}$&$X^{5/6}$\\
\midrule
$C_2$&2&1&$X^{1/2}$&$X^{1/2}\log X$&$X^{3/4}$\\
$C_3$&3&2&$X^{1/3}$&$X^{1/3}\log X$&$X^{2/3}$\\
$C_2\times C_2$&3&6&$X^{1/3}$&$X^{1/3}$&$X^{2/3}$\\
$C_4$&4&2&$X^{1/4}$&$X^{1/4}\log X$&$X^{3/5}$\\
$C_5$&6&4&$X^{1/6}$&$X^{1/6}$&$X^{1/2}$\\
$C_6$&6&2&$X^{1/6}$&$X^{1/6}\log X$&$X^{1/2}$\\
$C_2\times C_4$&6&8&$X^{1/6}$&$X^{1/6}$&$X^{1/2}$\\
$C_7$&12&6&$X^{1/12}$&$X^{1/12}$&$X^{1/3}$\\
$C_8$&12&4&$X^{1/12}$&$X^{1/12}$&$X^{1/3}$\\
$C_2\times C_6$&12&12&$X^{1/12}$&$X^{1/12}$&$X^{1/3}$\\
$C_9$&18&6&$X^{1/18}$&$X^{1/18}$&$X^{1/4}$\\
$C_{10}$&18&4&$X^{1/18}$&$X^{1/18}$&$X^{1/4}$\\
$C_{12}$&24&4&$X^{1/24}$&$X^{1/24}$&$X^{1/5}$\\
$C_2\times C_8$&24&16&$X^{1/24}$&$X^{1/24}$&$X^{1/5}$\\
\bottomrule
\end{tabular}
\end{table}

For the conductor count we assume the height moment
\begin{equation}\tag{HM}\label{HM}
 \sum_{\substack{[E]\in\E\\j(E)\ne0,1728}}\frac{H(E)^{1/6}}{N_E^s}<\infty
 \qquad\text{for every real }s>1 .
\end{equation}
Jeong, Oh and Park~\cite[Proposition~3.1]{JOP} prove that the truncated Vojta conjecture~\hyperref[V]{(V)} implies \eqref{HM}. Our second main result gives, under this hypothesis, the asymptotic formulas for the conductor counts.

\begin{theorem}\label{thN}
Assume \eqref{HM}. Let $G\ne\{0\}$ be a group in Table~\ref{groups}, let $d=d(G)$ be as in that table, and let $\sigma=\pm1$. Then there is a constant $C_G^\sigma\ge0$ such that
\[
 N_G^\sigma(X)=C_G^\sigma X^{6/(6+d)}+O_G\big(X^{6/(6+d)-1/2000}\big).
\]
Equation~\eqref{condconst} gives $C_G^\sigma$ as the product of a real area, local integrals at all primes and the factor $1/m_G$, with $m_G$ as in Table~\ref{groups}. It is positive except when $G$ is noncyclic and $\sigma=-1$. In that case there are no curves to count, since $\Delta_E>0$ whenever $C_2\times C_2\subseteq E(\Q)_{\tor}$ (Theorem~\ref{thD}); thus $N_G^-(X)=0$ for all $X$ and $C_G^-=0$.
\end{theorem}

By conductor, the relative frequency of the two signs among curves with torsion $G$ is a ratio of two real areas. For example, under \eqref{HM}, the proportion of curves with positive discriminant among those with torsion $C_3$, ordered by conductor, tends to exactly one third (Section~\ref{ss:consequences}).

The hypothesis \eqref{HM} enters the proof of Theorem~\ref{thN} at a single point, where it is used to discard curves whose height is much larger than expected. For a curve whose torsion subgroup contains $G$ and whose conductor has size $X$, the expected height is of size $X^{6d/(6+d)}$; the exponent is the typical Szpiro ratio discussed in Section~\ref{strategy}. If we count only the curves whose height exceeds this scale by at most a small power of $X$, no hypothesis is needed. Our third main result makes this precise.

\begin{theorem}\label{thNH}
Let $G\ne\{0\}$ be a group in Table~\ref{groups}, let $d=d(G)$ be as in that table, and let $\sigma=\pm1$. For $X,Y\ge1$ put
\[
 N_G^\sigma(X;Y)=\#\{[E]\in\E:E(\Q)_{\tor}\simeq G,\ N_E\le X,\ \sigma\Delta_E>0,\ H(E)\le Y\},
\]
and let
\[
 \theta_G=\frac{201}{200}\cdot\frac{6d}{6+d}.
\]
Then, unconditionally,
\[
 N_G^\sigma\big(X;X^{\theta_G}\big)=C_G^\sigma X^{6/(6+d)}+O_G\big(X^{6/(6+d)-1/2000}\big),
\]
with the same constant $C_G^\sigma$ as in Theorem~\ref{thN}. In particular, unconditionally,
\[
 N_G^\sigma(X)\ge C_G^\sigma X^{6/(6+d)}+O_G\big(X^{6/(6+d)-1/2000}\big).
\]
\end{theorem}

Thus \eqref{HM} is needed in Theorem~\ref{thN} only for the upper bound, that is, to show that the curves with $N_E\le X$ and $H(E)>X^{\theta_G}$ are negligible. Theorem~\ref{thNH} is the analogue for prescribed torsion of the unconditional count of Chan and Koymans~\cite[Corollary~1.3]{CK}, in which the curves of bounded minimal discriminant are counted subject to a bound on $c_4$.

The savings $1/200$ and $1/2000$ in these theorems are uniform over nontrivial $G$. They are chosen for convenience, and we have not tried to optimize them. Returning to the comparison of $C_3$ and $C_2\times C_2$ in Section~\ref{opening}, we obtain (under \eqref{HM} for the conductor ratio)
\[
 \frac{D_{C_3}(X)}{D_{C_2\times C_2}(X)}\asymp\log X,
 \qquad
 \kappa_N=\lim_{X\to\infty}\frac{N_{C_3}(X)}{N_{C_2\times C_2}(X)}
 =\frac{C_{C_3}^++C_{C_3}^-}{C_{C_2\times C_2}^+}.
\]
Both groups have $d=3$, hence the same exponent $\theta_G=201/100$ in Theorem~\ref{thNH}. The limit $\kappa_N$ is therefore attained unconditionally by the ratio of the two counts restricted to $H(E)\le X^{201/100}$ (Proposition~\ref{reverse}).

\smallskip\noindent\emph{A numerical illustration.}
Table~\ref{illus} compares exact counts by minimal discriminant with the main terms of Theorem~\ref{thD}. The counts include the curves with strictly larger torsion, which number $O(X^{1/6}\log X)$. For $C_3$ the count and the main term agree to within $0.01\%$, logarithm included. For $C_2\times C_2$ the convergence is slower, because of a secondary term of order $X^{1/4}$ (Remark~\ref{secondary}). The ratio of the two counts is $8.58$, $10.12$ and $11.76$ at the three values of $X$; it grows like $\log X$, as the opening table predicts.

\begin{table}[!ht]
\caption{Curves whose torsion contains $C_3$, respectively $C_2\times C_2$, with $|\Delta_E|\le X$: the exact count, the value of the main term of Theorem~\ref{thD} for the group, summed over signs, and the relative error of the main term. Here $A_{C_3}=A_{C_3}^++A_{C_3}^-$, $B_{C_3}=B_{C_3}^++B_{C_3}^-$ and $B_{C_2\times C_2}=B_{C_2\times C_2}^+$.}\label{illus}
\centering\small
\begin{tabular}{@{}rrrrrrr@{}}
\toprule
 & \multicolumn{3}{c}{$C_3$} & \multicolumn{3}{c@{}}{$C_2\times C_2$}\\
\cmidrule(lr){2-4}\cmidrule(l){5-7}
$X$ & count & $X^{1/3}(A_{C_3}\log X+B_{C_3})$ & error & count & $B_{C_2\times C_2}X^{1/3}$ & error\\
\midrule
$10^{12}$ & $128\,738$ & $128\,750$ & $-0.009\%$ & $15\,005$ & $17\,004$ & $-11.8\%$\\
$10^{15}$ & $1\,606\,548$ & $1\,606\,616$ & $-0.004\%$ & $158\,783$ & $170\,038$ & $-6.6\%$\\
$10^{18}$ & $19\,257\,429$ & $19\,257\,331$ & $+0.0005\%$ & $1\,637\,155$ & $1\,700\,383$ & $-3.7\%$\\
\bottomrule
\end{tabular}
\end{table}

By conductor the main terms are approached much more slowly. Among the curves of conductor at most $5\cdot10^5$ there are $51\,405$ with torsion $C_3$ and $99\,933$ with torsion $C_2\times C_2$, about $53\%$ and $17\%$ of the main terms. The reversal is nevertheless already visible: $C_2\times C_2$ is the more frequent group at each of the three bounds $10^4$, $10^5$ and $5\cdot10^5$ of Table~\ref{convN}, and the ratio of the two counts decreases there from $0.66$ to $0.51$, in the direction of $\kappa_N$ (Section~\ref{ss:convergence}).

The logarithm also distinguishes groups at height exponent $1/6$. Among $C_5,C_6$ and $C_2\times C_4$, only $C_6$ gains a logarithm in discriminant order, whereas all three have conductor exponent $1/2$ under \eqref{HM}.

\subsection{Trivial torsion and the dominance of \texorpdfstring{$C_2$}{C2}}\label{trivial}
Why does the first row of Table~\ref{groups} have the same power of $X$ in all three columns? The height count gives $d(\{0\})=6/5$. Substituting this value into the two exponent formulas yields
\[
 \frac{1}{d(\{0\})}=\frac{1}{6/5}=\frac56,
 \qquad
 \frac{6}{6+d(\{0\})}=\frac{6}{6+6/5}=\frac56.
\]
The two counts are obtained by subtraction,
\[
 D_{\{0\}}(X)=D_{\rm all}(X)-D_*(X),\qquad
 N_{\{0\}}(X)=N_{\rm all}(X)-N_*(X),
\]
and similarly for each sign of the discriminant. By \eqref{nontriv} the subtracted terms are smaller than the error terms in the discriminant counts \eqref{CKcount} and \eqref{CKsum} of Chan and Koymans~\cite{CK} and in the conductor count \eqref{JOPcount} of Jeong, Oh and Park~\cite{JOP}, so these total counts give asymptotic formulas for trivial torsion under the same hypotheses.

The formulas \eqref{CKcount}, \eqref{CKsum} and \eqref{JOPcount} were obtained under three different hypotheses, but for the purposes of this paper one suffices: the height moment \eqref{HM}, on which Theorem~\ref{thN} rests, also gives both total counts. The reason is the same in the two orderings: a curve that escapes the unconditional part of the count has small conductor and large height, and such curves are exactly what \eqref{HM} controls. The following proposition gives both total counts under \eqref{HM} alone.

\begin{proposition}\label{totalsHM}
Assume \eqref{HM}. Then for each sign and every $\eps>0$,
\[
 D_{\rm all}^{\pm}(X)=c_\Delta^\pm X^{5/6}+O_\eps\big(X^{2/3+\eps}\big),
 \qquad
 N_{\rm all}(X)=c_N X^{5/6}+O_\eps\big(X^{7/9+\eps}\big).
\]
\end{proposition}

Subtracting the nontrivial contributions now gives asymptotic formulas for trivial torsion under each of the hypotheses above.

\begin{corollary}\label{trivialcor}
Let $\eps>0$, and let $c_\Delta^\pm$, $c_\Delta=c_\Delta^++c_\Delta^-$ and $c_N$ be the constants in \eqref{CKcount}, \eqref{CKsum} and \eqref{JOPcount}; see also \eqref{totals}.
\begin{enumerate}
\item[(i)] If the weak Hall inequality of Section~\ref{unrestricted} holds for some $3/8<\lambda\le1/2$, then for each sign
\[
 D_{\{0\}}^\pm(X)=c_\Delta^\pm X^{5/6}+O_{\lambda,\eps}\big(X^{1/6+1/(4\lambda)+\eps}\big).
\]
\item[(ii)] Under the $abc$ conjecture,
\[
 D_{\{0\}}(X)=c_\Delta X^{5/6}+O_\eps\big(X^{2/3+\eps}\big).
\]
\item[(iii)] Under the height moment \eqref{HM}, for each sign,
\[
 D_{\{0\}}^\pm(X)=c_\Delta^\pm X^{5/6}+O_\eps\big(X^{2/3+\eps}\big),
 \qquad
 N_{\{0\}}(X)=c_N X^{5/6}+O_\eps\big(X^{7/9+\eps}\big).
\]
\end{enumerate}
\end{corollary}

Since \hyperref[V]{(V)} implies \eqref{HM}, part (iii) holds in particular under \hyperref[V]{(V)}. The same subtraction transfers any future improvement of the total counts to trivial torsion, as long as the error term is not smaller than the nontrivial contribution. If $D_{\rm all}^\pm(X)=M(X)+O(R(X))$ with $R(X)\gg X^{1/2}\log X$, then unconditionally $D_{\{0\}}^\pm(X)=M(X)+O(R(X))$. Likewise, if $N_{\rm all}(X)=M(X)+O(R(X))$ with $R(X)\gg X^{3/4}$, then $N_{\{0\}}(X)=M(X)+O(R(X))$ under \eqref{HM}, which is needed for the bound $N_*(X)\ll X^{3/4}$.

Corollary~\ref{trivialcor} uses the main terms of the total counts. For density one it suffices to know that each total is $\gg X^{5/6}$, and this weaker input is available unconditionally.

\begin{corollary}\label{density}
We have $D_*(X)/D_{\rm all}(X)\ll X^{-1/3}\log X$ unconditionally.
Under \eqref{HM}, $N_*(X)/N_{\rm all}(X)\ll X^{-1/12}$.
With $c_\Delta,c_N$ as in \eqref{totals} and $C_{C_2}^\pm$ as in \eqref{condconst}, under \eqref{HM} we have
\[
 \frac{D_*(X)}{D_{\rm all}(X)}
 \sim\frac{17}{24\zeta(6)c_\Delta}X^{-1/3}\log X,
 \qquad
 \frac{N_*(X)}{N_{\rm all}(X)}
 \sim\frac{C_{C_2}^++C_{C_2}^-}{c_N}X^{-1/12},
\]
and the first of these equivalences also holds under $abc$.
\end{corollary}

In both numerators the entire main term comes from the single group $C_2$. This is a general phenomenon: among curves with nontrivial torsion, those with torsion exactly $C_2$ have density one by height and by discriminant, and under \eqref{HM} also by conductor.

\begin{corollary}\label{c2dominates}
Ordered by naive height or by minimal discriminant, and under \eqref{HM} also by conductor, almost all elliptic curves with nontrivial torsion have torsion exactly $C_2$. More precisely, as $X\to\infty$,
\[
 \frac{H_{C_2}(X)}{H_*(X)}=1+O\big(X^{-1/6}\big),
 \qquad
 \frac{D_{C_2}(X)}{D_*(X)}=1+O\big(X^{-1/6}\big),
\]
unconditionally, and under \eqref{HM}
\[
 \frac{N_{C_2}(X)}{N_*(X)}=1+O\big(X^{-1/12}\big).
\]
\end{corollary}

We prove Proposition~\ref{totalsHM} and Corollaries~\ref{trivialcor}, \ref{density} and~\ref{c2dominates} in Section~\ref{ss:totalproofs}.

\subsection{The hypotheses}\label{hyp}
Theorems~\ref{thD} and~\ref{thNH} are unconditional. Every other result of this paper that requires a hypothesis can be proved under a single one, the height moment \eqref{HM}. It is assumed in Theorem~\ref{thN} and in Proposition~\ref{totalsHM}, and hence also in Corollary~\ref{trivialcor}(iii) and in the equivalences of Corollary~\ref{density}.

Three further statements occur as sufficient conditions.
\begin{itemize}
\item[(V)] The truncated Vojta conjecture for rational points over $\Q$, stated in Section~\ref{heightcut}. It implies \eqref{HM} by~\cite[Proposition~3.1]{JOP}.
\item[(H$_\lambda$)] The weak Hall inequality $|x^3-y^2|\gg_\lambda x^\lambda$ of Section~\ref{unrestricted}, for a fixed $3/8<\lambda\le1/2$. It gives \eqref{CKcount}, and hence Corollary~\ref{trivialcor}(i).
\item[($abc$)] The $abc$ conjecture, as stated in Section~\ref{whyordering}. It implies (H$_\lambda$) for every $\lambda<1/2$ and gives \eqref{CKsum}, and hence Corollary~\ref{trivialcor}(ii).
\end{itemize}

In December 2026 OpenAI posted manuscripts, accompanied by formalizations in the proof assistant Lean, which claim proofs of $abc$ and of a form of Vojta's conjecture that includes \hyperref[V]{(V)}~\cite{OAIabc,OAI}. As of 29 December 2026 these claims are still being examined. We take no position on them: all four statements are treated as hypotheses, and we indicate for each result which of them it uses.

\subsection{Where the logarithm comes from}\label{logintro}
Why does the discriminant count acquire a factor $\log X$ for $C_3$ but not for $C_2\times C_2$, although the two groups have the same exponents of $X$ in each ordering (Table~\ref{groups})? The answer lies in the shape of the discriminant region in the plane of the two parameters of each family. For $C_3$ this region has an unbounded arm along the line $b=0$, and its sections by the lines $b=n$, on which the integral points lie, have length of order $X^{1/3}/n$. Summing over $1\le n\ll X^{1/4}$ gives a harmonic sum, and hence the order $X^{1/3}\log X$. For $C_2\times C_2$ the corresponding sections have length of order $X^{1/4}n^{-1/2}$. That sum is dominated by the terms with $n$ large and gives $X^{1/3}$, without a logarithm. In the conductor ordering the discriminant is replaced by the product of its distinct irreducible factors, the arm becomes much thinner, and the logarithm disappears. Section~\ref{logsec} explains these three phenomena in detail.

\subsection{Relation to previous work}\label{previous}

Duke \cite{Duke} proved that almost every elliptic curve, ordered by height, has surjective mod-$p$ Galois representation for every prime $p$. Grant \cite{Grant} obtained an asymptotic for the complementary set. A nonzero rational point of prime order gives a fixed vector, so Duke's theorem implies that trivial torsion has density one. An elementary coefficient-box version was studied by Gonz\'alez-Jim\'enez and Tornero \cite{GT}. Counts by height of curves with a prescribed level structure, over number fields, are due to Bruin and Najman~\cite{BN} and to Phillips~\cite{Phi}. For rational isogenies of small degree see Pizzo, Pomerance and Voight~\cite{PPV} and Boggess and Sankar~\cite{BoS}, and for the families with a marked point of order two or three in height order, Bhargava and Ho~\cite{BH}.

Cullinan, Kenney and Voight~\cite[Corollary~1.3.6 and Table~1.3.8]{CKV} give height asymptotics for all fifteen groups. In Section~\ref{comparison} we compare the height constants for the two groups in our opening question and discuss the normalization at $3$ for full rational two-torsion (Remark~\ref{heightremark}).

Earlier work of Shankar, Shankar and Wang~\cite{SSW} gives conductor asymptotics for large families subject to restrictions including good reduction at $2$ and $3$ and a bound on the $j$-invariant. For local densities of reduction types in the space of Weierstrass equations, see Cremona and Sadek~\cite{CS}. For the two-parameter families of curves with a prescribed torsion subgroup, Barrios and Roy~\cite{BR} classified the reduction types and conductor exponents at the primes of additive reduction. Cowan~\cite[Theorems~1.7 and~1.9]{Cow} studied the distribution of conductors among the curves in a box of bounded height.

Our proof of Theorem~\ref{thN} follows the general plan of Jeong, Oh and Park~\cite{JOP} for the family of all elliptic curves: the height is truncated by means of \eqref{HM}, and a single divisor sum then detects both primitivity and the quotient of the model discriminant by the conductor (compare \eqref{weight} with~\cite[(8)]{JOP}). The present setting differs in two respects. First, each group has its own two-parameter family, with weights depending on $G$, so that the local information cannot be taken from the known tables for short Weierstrass equations. Lemmas~\ref{scale}, \ref{modulus} and~\ref{rho} supply it, including a fixed modulus at the primes $2,3,5,7$ that remains valid near the singular locus. Second, in~\cite{JOP} the pairs for which the quotient $|\Delta|/N_E$ of the model discriminant by the conductor is large are removed by the height moment itself, through the inequality $|\Delta|/N_E\ll H(E)/N_E$. We remove them unconditionally instead, by the local densities of Lemma~\ref{rho} and the bound for large prime squares of Lemma~\ref{squares}. The hypothesis is thereby confined to the truncation of the height, and this is what makes Theorem~\ref{thNH} unconditional.

Watkins~\cite[Section~5]{Wat} gave heuristics for curves with a rational point of order two. By discriminant he estimates about $\sqrt X$ such curves, and by conductor he concludes that they are negligible among all elliptic curves, in agreement with Corollary~\ref{density}. Tsang and Xiao \cite[Theorem 1.9]{TX} established that a logarithm is present, in a count of marked two-torsion models with $|b^2(a^2-4b)|\le X$. Their count is of models, before minimization at $2$. Here we derive the constants for the minimal discriminant, in the same parametrization as the other groups.

Xiao \cite[Theorem 1.1]{Xiao} studied the scale $X^{3/4}$ for curves with a marked rational point of order two, with good reduction at $2$ and $3$ and additional restrictions involving the conductor polynomial $b(a^2-4b)$ or the Szpiro ratios of the two isogenous curves. We count the curves with each exact rational torsion group and each sign of the discriminant, with no conditions at small primes or on the quotient $|\Delta_E|/N_E$.

Chan \cite[Theorem 1.4]{Chan} determines the typical Szpiro ratio for prescribed torsion in height order. Her ratios equal $6d/(6+d)$, suggesting the conductor exponent in Theorem~\ref{thN}. A density statement in height order does not bound the contribution of curves lying far beyond the natural height range. The moment \eqref{HM} supplies exactly the missing estimate.

\subsection{Strategy of the proofs}\label{strategy}
We first fix notation for the families and explain the heuristic that predicts the exponents, and then describe the four steps by which the proofs make it rigorous.

\smallskip\noindent\emph{The families and their weights.}
For each nontrivial group $G$, Section~\ref{params} gives a Weierstrass equation $E(a,b)$ depending on two integral parameters $a,b$, together with rational points realizing a copy of $G$ in its group of rational points. We write $F(a,b)$ for the discriminant of this equation and $P(a,b)$ for the product of the distinct irreducible factors of $F$, with the content removed. For $C_3$ and $C_2\times C_2$ these are the polynomials $F_3,F_{2,2}$ and $P_3,P_{2,2}$ of Section~\ref{logsec}. Both $F$ and $P$ are weighted homogeneous: there is a rational number $k\ge1$, depending on $G$, such that
\[
 F(Ta,T^kb)=T^{D_0}F(a,b),\qquad P(Ta,T^kb)=T^{L}P(a,b)\qquad(T>0),
\]
for positive integers $D_0$ and $L$, the weighted degrees of $F$ and $P$. For example, $k=3$, $D_0=12$ and $L=6$ for $C_3$, and $k=1$, $D_0=6$ and $L=3$ for $C_2\times C_2$. The same substitution $(a,b)\mapsto(Ta,T^kb)$ multiplies the area of every region in the $(a,b)$-plane by $T^{w}$, where $w=1+k$, and it multiplies the size $R=\max(|a|,|b|^{1/k})$ of a pair by $T$.

\smallskip\noindent\emph{The exponents.}
Up to the local corrections described in Step~2 below, counting curves with $|\Delta_E|\le X$ amounts to counting integral pairs in the region $0<|F(a,b)|\le X$, and counting curves with $N_E\le X$ amounts to counting integral pairs in the region $0<|P(a,b)|\le X$. By weighted homogeneity, the first region is the image of $0<|F|\le1$ under the substitution with $T=X^{1/D_0}$, and the second is the image of $0<|P|\le1$ with $T=X^{1/L}$. When the fixed regions have finite area, the two areas are therefore constant multiples of $X^{w/D_0}$ and $X^{w/L}$. A direct calculation from the explicit forms gives $D_0=dw$ and $L=w+D_0/6$ (see \eqref{weights}), and hence
\[
 \frac{w}{D_0}=\frac1d
 \qquad\text{and}\qquad
 \frac{w}{L}=\frac{1}{1+D_0/(6w)}=\frac6{6+d},
\]
which are the exponents of Theorems~\ref{thD} and~\ref{thN}. The quotient $D_0/L=6d/(6+d)$ of the two weighted degrees is the typical Szpiro ratio in height order found by Chan~\cite{Chan}.

When the region $0<|F|\le1$ has infinite area, the discriminant count acquires a factor $\log X$. Section~\ref{logsec} explains on the examples $C_3$ and $C_2\times C_2$ how this happens, and why it occurs precisely when a real branch of $F=0$ has multiplicity $d$. Inspection of the forms in Section~\ref{params} shows that this is the case exactly for the branch $b=0$ in the families of $C_2$, $C_3$, $C_4$ and $C_6$. The region $0<|P|\le1$ always has finite area, so the conductor count has no logarithm.

\smallskip\noindent\emph{The four steps.}
Every count in this paper, for each group and for both orderings, passes through the same four steps. The first two reduce the problem to counting lattice points with congruence conditions. The third is the counting itself, which is quite different for the discriminant and for the conductor. The fourth passes from marked curves to curves with torsion exactly $G$. We fix a nontrivial group $G$.

\smallskip\noindent\emph{Step 1: from curves to lattice points} (Section~\ref{params}).
We first count \emph{marked} curves, that is, curves $E$ together with a \emph{marking} of $E$ by $G$, an element of the set $\operatorname{Inj}(G,E(\Q)_{\tor})$ of injective homomorphisms $G\hookrightarrow E(\Q)_{\tor}$. The modular curve classifying such markings has genus zero and a rational parametrization. For the ten groups of \eqref{binary} the marking has no automorphisms, and a rational point $[a:b]$ of this curve determines the marked curve. For the four groups of \eqref{special} we use classical normal forms with two weighted coefficients. For $C_2$ and $C_2\times C_2$ this is necessary: the automorphism $-1$ preserves every marking, so a point of the modular curve determines the marked curve only up to quadratic twist. For $C_2$, for instance, the pairs $(1,1)$ and $(2,4)$ give the same point and differ by the quadratic twist by $2$. For $C_3$ and $C_4$ the weighted coordinates are a convenient choice. In every case we obtain an explicit Weierstrass equation $E(a,b)$ with two integral parameters, together with points realizing the marking. The changes of coordinates that preserve the shape of the equation act by $(a,b)\mapsto(u^ia,u^jb)$ for weights $(i,j)$ depending on $G$, and an integral pair is primitive exactly when no prime $p$ satisfies both $p^i\mid a$ and $p^j\mid b$. Lemma~\ref{marks} shows that a curve $E$ is represented by exactly $|\operatorname{Inj}(G,E(\Q)_{\tor})|$ primitive pairs. A count of primitive pairs therefore counts the curves with torsion exactly $G$ with multiplicity $m_G=|\Aut G|$, and curves with larger torsion with bounded multiplicity.

\smallskip\noindent\emph{Step 2: reading the invariants from the parameters} (Section~\ref{local}).
Put $S=\{2,3,5,7\}$. At a prime $p\notin S$ the equation $E(a,b)$ is minimal at every primitive pair, and the exponent of $p$ in $N_E$ is $0$, $1$ or $2$ according to a simple rule. At the primes of $S$ the equation need not be minimal. For a primitive pair $(a,b)$, with $E=E(a,b)$, write $u_p(a,b)=(v_p(F(a,b))-v_p(\Delta_E))/12$ for the defect of minimality at $p$ and $f_p(a,b)=v_p(N_E)$ for the conductor exponent. These are bounded, and for $p\in S$ they depend only on $(a,b)$ modulo a fixed power of $p$ (Lemmas~\ref{scale} and~\ref{modulus}). The last statement is delicate near the zeros of $F$, where $v_p(F)$ is unbounded; there we use the fact that the curve is a quadratic twist of a Tate curve. Consequently, for a primitive pair,
\[
 \Delta_E=\frac{F(a,b)}{U_0(a,b)^{12}},\qquad N_E=\frac{|P(a,b)|}{z(a,b)},
\]
where
\[
 U_0(a,b)=\prod_{p\in S}p^{u_p(a,b)},\qquad z(a,b)=\prod_pp^{v_p(P(a,b))-f_p(a,b)}.
\]
Since each $u_p(a,b)$ with $p\in S$ depends only on $(a,b)$ modulo a fixed power of $p$, the integer $U_0(a,b)$ depends only on the residue class of $(a,b)$ modulo $h=\prod_{p\in S}p^{h_p}$, with $h_p$ as in Lemma~\ref{modulus}. The primitive pairs therefore fall into finitely many residue classes modulo $h$, on each of which $U_0$ is constant. The discriminant count is thus a sum, over these classes, of counts of primitive lattice points in the regions $0<\sigma F(a,b)\le XU_0^{12}$, with $U_0$ the value on the class. The conductor count is harder, because $z$ is unbounded and depends on the factorization of the integer $P(a,b)$.

\smallskip\noindent\emph{Step 3a: counting by discriminant} (Sections~\ref{finite} and~\ref{logs}).
Primitivity is imposed by M\"obius inversion. This is possible because $F$ is weighted homogeneous: if $(a,b)=(n^ia',n^jb')$, then taking $T=n^i$ in the weighted homogeneity, so that $T^k=n^j$, gives $F(a,b)=n^{iD_0}F(a',b')$. The divided pair therefore satisfies an inequality of the same shape, with $X$ replaced by $Xn^{-iD_0}$ \eqref{invert}. It remains to count all integral pairs in a residue class in the region $0<\sigma F\le Y$. This region is unbounded, and there are two mechanisms, according to the multiplicities of the real branches of $F=0$, as explained in Section~\ref{logsec}. For the ten groups other than $C_2,C_3,C_4,C_6$ every branch has multiplicity less than $d$, and the region has finite area. At an integral point with $F\ne0$ every irreducible factor of $F$ is a nonzero integer, and this confines the integral points to a box in which Lemma~\ref{grid} applies (Lemma~\ref{sector}). For $C_2,C_3,C_4,C_6$ the branch $b=0$ has multiplicity $d$, and we count along the lines $b=\pm n$ instead. With $T=Y^{1/D_0}$ and $k=j/i$, the line $b=\pm n$ meets the region in a bounded number of intervals of total length $\lambda T^{w}/n+O(n^{1/k})$ for $n\le T^k$, where $\lambda\ge0$ depends on $G$ and the signs, and the sum of the first term over $n$ is a harmonic sum. It produces the term in $\log Y$, and, over an arithmetic progression, a constant involving a value of the digamma function (Proposition~\ref{harmonic}). The constant terms also record the effect of minimization at $2$ (Section~\ref{bothconst}).

\smallskip\noindent\emph{Step 3b: counting by conductor} (Sections~\ref{sieve} and~\ref{global}).
Put $T=X^{1/L}$, so that the expected main term has order $T^w=X^{6/(6+d)}$. Three obstacles arise, and each is met by a separate device.
\begin{enumerate}
\item[(i)] \emph{The height is not controlled by the conductor.} For a primitive pair $H(E)\asymp_GR^{D_0}$ (Lemma~\ref{scale}), so the natural height at conductor $X$ is $T^{D_0}$, but curves with $N_E\le X$ can have height far beyond it. We discard the pairs outside the box $R\le B=T^{1+\delta}$, $\delta=1/200$, by means of \eqref{HM} (Section~\ref{heightcut}). This is the only use of the hypothesis. Without it, the remaining steps prove Theorem~\ref{thNH}.
\item[(ii)] \emph{The quotient $|P|/N_E$ is unbounded.} We attach to each pair an integer $q$ that records the excess $v_p(P)-f_p$ at each prime, so that $N_E=D_S|P|/q$ with $D_S$ taking finitely many values (Section~\ref{ss:quotient}). We split according to $q=n\le M=T^{1/10}$ and discard $q>M$. If $q$ has only small prime factors this is controlled by the local densities of Lemma~\ref{rho}; otherwise $P(a,b)$ is divisible by the square of a large prime, which is rare by Lemma~\ref{squares}.
\item[(iii)] \emph{M\"obius inversion is unavailable.} Dividing the parameters by $(n^i,n^j)$ does not change the curve, so the condition $N_E\le X$ gives no smaller inequality for the divided pair. We therefore let each failure of primitivity at a prime outside $S$ contribute to $q$ as well. A single M\"obius sum, truncated at $nl\le M$, then detects both $q=n$ and primitivity. Every term is a congruence condition to a modulus bounded by a power of $M$, so Lemma~\ref{grid} applies in the box, and \eqref{realtail} controls the part of the real region outside it. Because the sum is truncated, it can give weight to pairs that fail primitivity at a large prime. The bounds of (ii) are therefore proved for all pairs primitive at $S$ (Section~\ref{boxsieve}).
\end{enumerate}
Finally, the sum of the local densities is identified with the Euler product \eqref{condconst} (Section~\ref{ss:mainterm}).

\smallskip\noindent\emph{Step 4: exact torsion} (Section~\ref{finish}).
Curves whose torsion strictly contains $G$ are counted by the families of the larger groups, and $d$ increases strictly under proper inclusion in Table~\ref{groups}. Their contribution is therefore of lower order, and division by $m_G$ completes the proofs. Proposition~\ref{reverse} requires only inequalities between leading constants. By height we enclose a real integral between explicit rational bounds, and by conductor we compare the local factors of the two Euler products prime by prime.

\subsection{Organization of the paper}\label{organization}
Section~\ref{logsec} explains, on two examples, where the logarithm in the discriminant count comes from. Sections~\ref{params} and~\ref{local} set up the fourteen two-parameter families: primitive parameter pairs count markings (Lemma~\ref{marks}), and the minimal discriminant and the conductor are read from the parameters (Lemmas~\ref{scale} and~\ref{modulus}). Sections~\ref{finite} and~\ref{logs} prove Theorem~\ref{thD} for primitive pairs, first for the ten groups whose discriminant region has finite area and then for $C_2$, $C_3$, $C_4$ and $C_6$. Sections~\ref{sieve} and~\ref{global} prove Theorem~\ref{thN} for primitive pairs, together with the unconditional count in a box (Proposition~\ref{boxcount}) on which Theorem~\ref{thNH} rests. Section~\ref{finish} passes to exact torsion, which completes the proofs of the three theorems, and proves Proposition~\ref{reverse} and the results of Section~\ref{trivial}. Section~\ref{numerics} gives the constants and their numerical values.

Sections~\ref{sieve} and~\ref{global} use only Sections~\ref{params} and~\ref{local} and Lemma~\ref{grid}, so a reader interested mainly in the conductor may pass directly from Section~\ref{local} to Section~\ref{sieve}.

\section{The logarithm in two examples}\label{logsec}
This section explains, on the two groups of the opening question, why the discriminant count for $C_3$ carries a factor $\log X$ while that for $C_2\times C_2$ does not, and why the logarithm disappears in the conductor ordering. Both groups have $d=3$, so they have the same exponent $1/3$ by height and the same exponent $2/3$ by conductor (Table~\ref{groups}). The difference is therefore not a matter of exponents but of the shape of a region in the plane. The discussion is heuristic: we count integral parameter pairs and ignore primitivity, minimality and exact torsion, which are restored in Steps~1, 2 and~4 of Section~\ref{strategy}. The rigorous counts are carried out in Sections~\ref{finite} and~\ref{logs} for the discriminant and in Sections~\ref{sieve} and~\ref{global} for the conductor.

\subsection{Two models}\label{ss:twomodels}
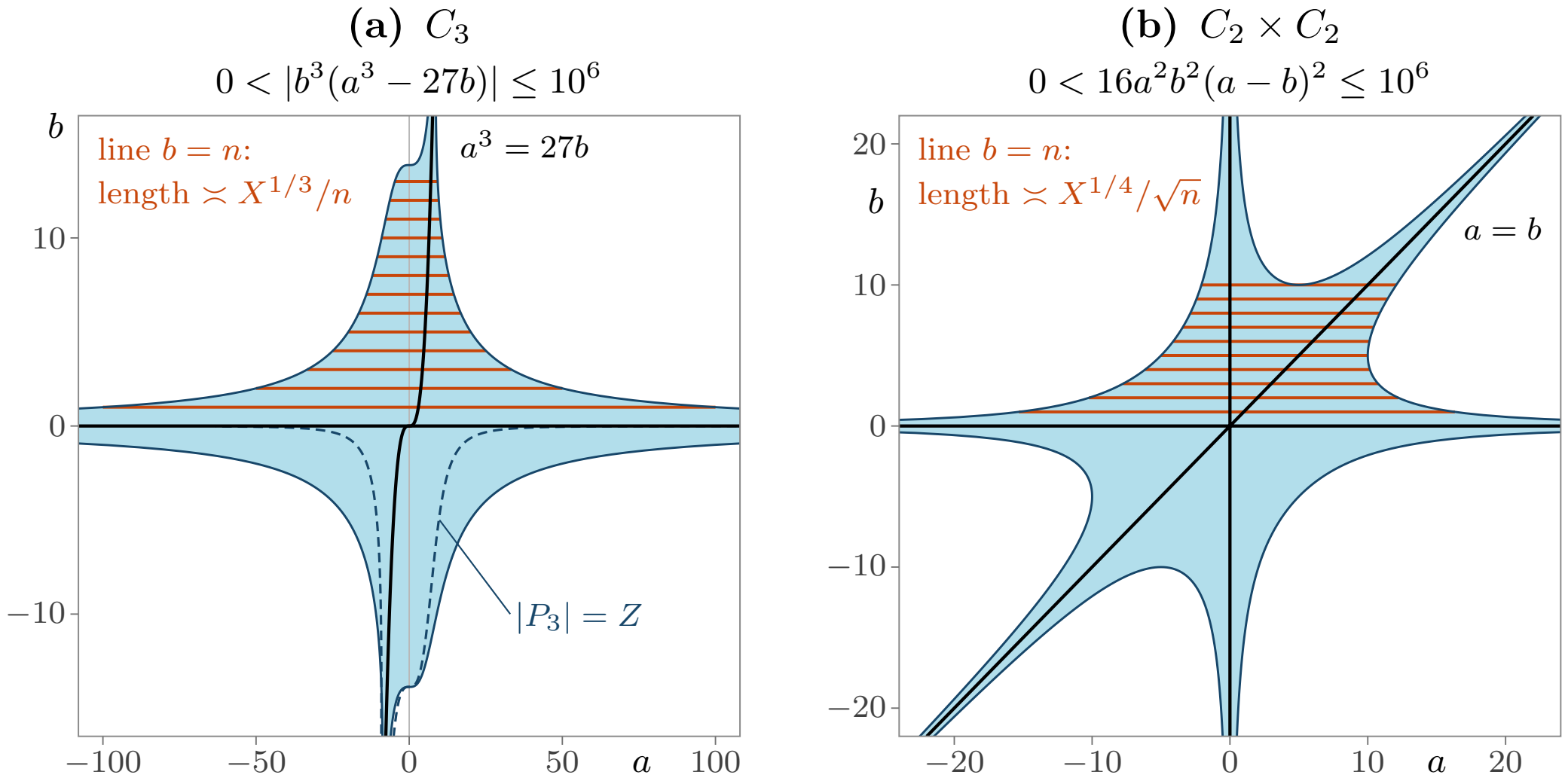
\begin{figure}[!t]
\centering
\makebox[\linewidth][c]{%
\begin{tikzpicture}[font=\footnotesize,
  boundary/.style={draw=ocean,line width=.55pt,line join=round},
  sing/.style={draw=black,line width=.8pt,line join=round},
  slice/.style={draw=accent,line width=.75pt},
  cond/.style={draw=ocean,line width=.6pt,dash pattern=on 2.4pt off 1.5pt}]
\begin{scope}[x=.765pt,y=4.7pt]
 \node[font=\small] at (0,21.2) {\textbf{(a)}\enspace $C_3$};
 \node at (0,18.3) {$0<|b^3(a^3-27b)|\le 10^6$};
 \begin{scope}
  \clip (-108,-16.5) rectangle (108,16.5);
  \def\h{13.872}
  \def\leftedge{-- plot[variable=\t,domain=.9:10,samples=90] ({-100/\t*(1-(\t/\h)^4)^(1/3)},{\t})
    -- plot[variable=\s,domain=.9005:-1.1,samples=60] ({-100/(\h*(1-\s*\s*\s)^.25)*\s},{\h*(1-\s*\s*\s)^.25})}
  \def\rightedge{-- plot[variable=\t,domain=17.1:.9,samples=140] ({100/\t*(1+(\t/\h)^4)^(1/3)},{\t})}
  \def\condleft{-- plot[variable=\t,domain=.02:1,samples=60] ({-17.3205*\t^(-1/3)*(1-(\t/\h)^2)^(1/3)},{\t})
    -- plot[variable=\t,domain=1:8,samples=50] ({-17.3205*\t^(-1/3)*(1-(\t/\h)^2)^(1/3)},{\t})
    -- plot[variable=\s,domain=.8739:-.82,samples=50] ({-17.3205*(\h*sqrt(1-\s*\s*\s))^(-1/3)*\s},{\h*sqrt(1-\s*\s*\s)})}
  \def\condright{-- plot[variable=\t,domain=17.1:1,samples=90] ({17.3205*\t^(-1/3)*(1+(\t/\h)^2)^(1/3)},{\t})
    -- plot[variable=\t,domain=1:.02,samples=60] ({17.3205*\t^(-1/3)*(1+(\t/\h)^2)^(1/3)},{\t})}
  \foreach \r in {0,180}{\begin{scope}[rotate=\r]
    \fill[sky] (-112,0) \leftedge \rightedge -- (112,0) -- cycle;
  \end{scope}}
  \draw[black!28,line width=.35pt] (0,-16.5)--(0,16.5);
  \foreach \n in {1,...,13}{
    \draw[slice] ({-100/\n*(1-(\n/\h)^4)^(1/3)},\n)--({100/\n*(1+(\n/\h)^4)^(1/3)},\n);}
  \foreach \r in {0,180}{\begin{scope}[rotate=\r]
    \draw[boundary] (-112,0) \leftedge; \draw[boundary] (9.7,17.2) \rightedge;
  \end{scope}}
  \begin{scope}[rotate=180]\draw[cond] (-112,0) \condleft; \draw[cond] (9.2,17.2) \condright;\end{scope}
  \draw[sing] (-108,0)--(108,0);
  \draw[sing] plot[variable=\t,domain=-2.6:2.6,samples=80] ({3*\t},{\t*\t*\t});
 \end{scope}
 \draw[black!45,line width=.38pt] (-108,-16.5) rectangle (108,16.5);
 \foreach \k in {-100,-50,0,50,100}{
   \draw[black!55,line width=.35pt] (\k,-16.5)--++(0,-.45) node[below,inner sep=1.4pt,font=\scriptsize,text=black!75] {$\k$};}
 \foreach \k in {-10,0,10}{
   \draw[black!55,line width=.35pt] (-108,\k)--++(-2.6,0) node[left,inner sep=1pt,font=\scriptsize,text=black!75] {$\k$};}
 \node at (76,-18) {$a$}; \node at (-115.5,16) {$b$};
 \node[text=accent,align=left,anchor=north west,inner sep=0pt,font=\scriptsize] at (-102,15.4)
   {line $b=n$:\\[1pt] length $\asymp X^{1/3}/n$};
 \node[anchor=west,inner sep=1pt,font=\scriptsize] at (15,15) {$a^3=27b$};
 \draw[ocean,line width=.4pt] (9.9,-5)--(33,-10);
 \node[text=ocean,anchor=west,inner sep=1pt,font=\scriptsize] at (33,-10.2) {$|P_3|=Z$};
\end{scope}
\begin{scope}[xshift=205pt,x=3.4425pt,y=3.525pt]
 \node[font=\small] at (0,28.27) {\textbf{(b)}\enspace $C_2\times C_2$};
 \node at (0,24.4) {$0<16a^2b^2(a-b)^2\le 10^6$};
 \begin{scope}
  \clip (-24,-22) rectangle (24,22);
  \def\outerleft{-- plot[variable=\t,domain=.35:22.5,samples=160] ({(\t-sqrt(\t*\t+1000/\t))/2},{\t})}
  \def\outerright{-- plot[variable=\t,domain=22.5:.35,samples=160] ({(\t+sqrt(\t*\t+1000/\t))/2},{\t})}
  \def\inner{plot[variable=\s,domain=-3.54:3.54,samples=91]
    ({((10+\s*\s)+\s*sqrt(((10+\s*\s)^2+10*(10+\s*\s)+100)/(10+\s*\s)))/2},{10+\s*\s})}
  \foreach \r in {0,180}{\begin{scope}[rotate=\r]
    \fill[sky,even odd rule] (-27,0) \outerleft \outerright -- (27,0) -- cycle \inner -- cycle;
  \end{scope}}
  \foreach \n in {1,...,10}{
    \draw[slice] ({(\n-sqrt(\n*\n+1000/\n))/2},\n)--({(\n+sqrt(\n*\n+1000/\n))/2},\n);}
  \foreach \r in {0,180}{\begin{scope}[rotate=\r]
    \draw[boundary] (-27,0) \outerleft; \draw[boundary] (23,22.6) \outerright; \draw[boundary] \inner;
  \end{scope}}
  \draw[sing] (-24,0)--(24,0) (0,-22)--(0,22) (-22,-22)--(22,22);
 \end{scope}
 \draw[black!45,line width=.38pt] (-24,-22) rectangle (24,22);
 \foreach \k in {-20,-10,0,10,20}{
   \draw[black!55,line width=.35pt] (\k,-22)--++(0,-.6) node[below,inner sep=1.4pt,font=\scriptsize,text=black!75] {$\k$};
   \draw[black!55,line width=.35pt] (-24,\k)--++(-.58,0) node[left,inner sep=1pt,font=\scriptsize,text=black!75] {$\k$};}
 \node at (15,-24) {$a$}; \node at (-25.7,16) {$b$};
 \node[text=accent,align=left,anchor=north west,inner sep=0pt,font=\scriptsize] at (-22.7,20.5)
   {line $b=n$:\\[1pt] length $\asymp X^{1/4}/\sqrt n$};
 \node[anchor=west,inner sep=1pt,font=\scriptsize] at (16.6,14) {$a=b$};
\end{scope}
\end{tikzpicture}%
}
\caption{The regions $0<|F_3|\le X$ and $0<|F_{2,2}|\le X$ at $X=10^6$; the scales on the axes differ. The black curves are the real zeros of the two forms. The orange segments are the sections of the regions by the lines $b=n$ for $1\le n\le13$ in~(a) and $1\le n\le10$ in~(b). The dashed curves, drawn only in the lower half of~(a), bound the region $|P_3|\le Z$ relevant to the conductor, where $P_3=b(a^3-27b)$ and $Z=(27X)^{1/2}$ is chosen so that both regions meet the axis $a=0$ in the same segment.}\label{fig:logarm}
\end{figure}

If $E$ has a rational point of order three, we can move this point to $(0,0)$ and make its tangent line $y=0$. If all the points of order two on $E$ are rational, we can move one of them to $(0,0)$ and call the $x$-coordinates of the other two $a$ and $b$. This gives the following models, with their discriminants:
\begin{align*}
 E_3(a,b)&:\quad y^2+axy+by=x^3,
 & F_3(a,b)&=b^3(a^3-27b),\\
 E_{2,2}(a,b)&:\quad y^2=x(x-a)(x-b),
 & F_{2,2}(a,b)&=16a^2b^2(a-b)^2.
\end{align*}
These are the models of Section~\ref{ss:special} for $C_3$ and $C_2\times C_2$. Up to the corrections just mentioned, counting curves with $|\Delta_E|\le X$ amounts to counting integral pairs $(a,b)$ in the region $0<|F(a,b)|\le X$. Figure~\ref{fig:logarm} shows both regions. Each has unbounded arms along the real zeros of its discriminant form: the lines $b=0$ and the curve $a^3=27b$ for $F_3$, and the three lines $a=0$, $b=0$ and $a=b$ for $F_{2,2}$.

\subsection{Counting along the lines \texorpdfstring{$b=n$}{b=n}}\label{ss:lines}
An unbounded region can contain many lattice points far from the origin, so the area alone does not decide the count. We therefore count the integral points line by line. Every integral point lies on a horizontal line $b=n$ with $n\in\Z$. For fixed $n\ne0$ the section of the region by this line is $\{a\in\R:0<|F(a,n)|\le X\}$. Since $F(a,n)$ is a polynomial in $a$ of degree at most four, this section is a union of a bounded number of intervals, and the number of integers in it is its length plus $O(1)$. The count is therefore the sum of the section lengths over $n$, up to an error of the order of the number of lines involved. The arm along $b=0$ is the decisive one, and we compute its sections.

\smallskip\noindent\emph{The family $C_3$.}
We restrict to the part of the arm where $a^3$ dominates $27b$, namely $|a|^3\ge54|b|$. There $\frac12|a|^3\le|a^3-27b|\le\frac32|a|^3$, hence
\[
 \tfrac12|ab|^3\le|F_3(a,b)|\le\tfrac32|ab|^3 .
\]
Fix an integer $n\ge1$. Every $a$ with $(54n)^{1/3}\le|a|\le(2X/3)^{1/3}/n$ satisfies $0<|F_3(a,n)|\le X$, and every $a$ in the section with $|a|^3\ge54n$ satisfies $|a|\le(2X)^{1/3}/n$. The two bounds on $|a|$ are compatible as long as $n\ll X^{1/4}$. Thus, for a sufficiently small absolute constant $c>0$ and $1\le n\le cX^{1/4}$, this part of the section has length of exact order $X^{1/3}/n$. Summing over these lines, we obtain a contribution of order
\[
 X^{1/3}\sum_{1\le n\le cX^{1/4}}\frac1n\asymp X^{1/3}\log X ,
\]
while the errors $O(1)$ per line add up to only $O(X^{1/4})$. Each dyadic range $N<n\le2N$ contributes the same amount, of order $X^{1/3}$, and there are about $\frac14\log_2X$ such ranges. The lines $b=-n$ give a contribution of the same order, and Section~\ref{logs} shows that the rest of the region contributes only $O(X^{1/3})$.

\smallskip\noindent\emph{The family $C_2\times C_2$.}
Here we restrict to $|a|\ge2|b|$, where $\frac12|a|\le|a-b|\le\frac32|a|$, so that $|F_{2,2}(a,b)|$ is of exact order $a^4b^2$. On the line $b=n$ with $n\ge1$ the section of this part therefore has length of order $(X/n^2)^{1/4}=X^{1/4}n^{-1/2}$, and it is nonempty only when $X^{1/4}n^{-1/2}\gg n$, that is, $n\ll X^{1/6}$. The corresponding sum is
\[
 X^{1/4}\sum_{1\le n\le cX^{1/6}}\frac1{\sqrt n}\asymp X^{1/4}\cdot X^{1/12}=X^{1/3}.
\]
The sections now decrease only like $n^{-1/2}$, but they start from the smaller length $X^{1/4}$. The dyadic range $N<n\le2N$ contributes about $X^{1/4}N^{1/2}$, which grows geometrically in $N$, so the sum is comparable with its last range and no logarithm appears. Permuting the roots $0,a,b$ and translating interchanges the three arms of Figure~\ref{fig:logarm}(b), so the other two arms behave in the same way.

\smallskip\noindent\emph{What decides the matter.}
The two computations differ in a single exponent. The weighted dilation $(a,b)\mapsto(Ta,T^3b)$ multiplies $F_3$ by $T^{12}$ and areas by $T^4$, and the dilation $(a,b)\mapsto(Ta,Tb)$ multiplies $F_{2,2}$ by $T^6$ and areas by $T^2$. In both cases the region $0<|F|\le X$ is a dilate of $0<|F|\le1$ by a factor whose area scale is $X^{1/3}$. If $0<|F|\le1$ had finite area, the count would therefore be of order $X^{1/3}$. Near $b=0$, however, $F_3\approx a^3b^3$, so the arm of $0<|F_3|\le1$ has sections of length about $1/|b|$, and its area $\int_0\dd b/b$ diverges logarithmically. For integral points the integral is cut off at $|b|\ge1$, and the divergence turns into the factor $\log X$. For $F_{2,2}\approx16a^4b^2$ the sections have length about $|b|^{-1/2}$, the integral converges, and the region has finite area.

In general, write $F\approx c\,a^{e}b^{m}$ near the branch $b=0$, with $c\ne0$. The sections then have length about $|b|^{-m/e}$, and the logarithm occurs exactly when $m=e$. Weighted homogeneity forces $e+km=D_0$, so that $m=e$ means $m=D_0/(1+k)=d$. Thus a logarithm occurs precisely when a real branch of $F=0$ has multiplicity equal to $d$. Along $b=0$ the form $F_3$ vanishes to order $3=d(C_3)$, whereas every branch of $F_{2,2}=0$ has multiplicity $2<3=d(C_2\times C_2)$. Inspection of the forms in Section~\ref{params} shows that this criterion singles out exactly $C_2$, $C_3$, $C_4$ and $C_6$, and Step~3a of Section~\ref{strategy} describes how the logarithm is extracted.

\subsection{Why the conductor removes the logarithm}\label{ss:condlog}
At a prime of multiplicative reduction the conductor exponent is $1$, whatever the exponent of the prime in the discriminant. This suggests replacing $F$ by the product $P$ of its distinct irreducible factors, omitting the content. In our examples,
\[
 P_3=b(a^3-27b),\qquad P_{2,2}=ab(a-b).
\]
For a typical pair $N_E$ is comparable with $|P(a,b)|$, so the conductor count is modelled on the region $0<|P|\le Z$ with $Z$ of the order of $X$.

For $C_3$ the arm along $b=0$ becomes much thinner. In the part $|a|^3\ge54|b|$ we now have $|P_3|\asymp|a|^3|b|$, so the condition $|P_3|\le Z$ requires $|b|\ll Z/|a|^3$, whereas $|F_3|\le X$ allows $|b|\ll X^{1/3}/|a|$; see the dashed curves in Figure~\ref{fig:logarm}(a). On the line $b=n$ the section of the new arm has length of order $(Z/n)^{1/3}$ for $n\ll Z^{1/2}$, and the sum of these lengths is dominated by the largest values of $n$, as for $C_2\times C_2$ above. In terms of the criterion, the branch $b=0$ of $P_3$ has multiplicity one. For $C_2\times C_2$ we have $F_{2,2}=16P_{2,2}^2$, so the two regions have the same shape.

The exponent can be read off by scaling. The map $(a,b)\mapsto(Ta,T^3b)$ multiplies $P_3$ by $T^6$ and area by $T^4$, and the dilation $(a,b)\mapsto(Ta,Tb)$ multiplies $P_{2,2}$ by $T^3$ and area by $T^2$. Both regions $0<|P|\le1$ have finite area, and both scalings predict the exponent $4/6=2/3$ for the conductor count, in agreement with Table~\ref{groups}. To justify this prediction we must control the pairs for which $|P(a,b)|/N_E$ is large, and also the curves of small conductor and very large height; Step~3b of Section~\ref{strategy} explains how.

\section{Integral parameters and markings}\label{params}
This section sets up the parameter spaces on which all the counting takes place. For each nontrivial group $G$ we write down an explicit Weierstrass equation depending on two integral parameters $(a,b)$, together with distinguished points realizing a copy of $G$ in its group of rational points, and we record its discriminant $F$ and its reduced polynomial $P$. Four of the families, those for $C_2$, $C_3$, $C_4$ and $C_2\times C_2$, live naturally on a weighted plane (Section~\ref{ss:special}). The other ten are parametrized by a point $[a:b]$ of the projective line (Section~\ref{ss:binary}). Counting curves then becomes a problem about lattice points, provided we know exactly how many primitive pairs $(a,b)$ give a fixed curve $E$. This is the content of Lemma~\ref{marks}: the number is $|\operatorname{Inj}(G,E(\Q)_{\tor})|$. Its proof has two ingredients. For the four special models the normalization of the equation leaves only a scaling, and each orbit of the scaling has a primitive representative that is unique up to sign. For the binary families we must also know that the parameter line maps isomorphically onto the modular curve $X_G$ classifying marked curves, and does not merely cover it. We prove this in Section~\ref{ss:markings} by comparing the degree of $j$ as a function of $[a:b]$ with the degree of the forgetful map from $X_G$ to the $j$-line.

Throughout Sections~\ref{params}--\ref{global}, $G$ denotes one of the fourteen nontrivial groups in Table~\ref{groups}. A \emph{marking} of an elliptic curve $E/\Q$ by $G$ is an injective homomorphism $\iota:G\hookrightarrow E(\Q)_{\tor}$, and we write $\operatorname{Inj}(G,E(\Q)_{\tor})$ for the set of markings. A \emph{marked curve} is a pair $(E,\iota)$. Two marked curves $(E,\iota)$ and $(E',\iota')$ are identified when there is an isomorphism $\varphi:E\to E'$ over $\Q$ with $\varphi\circ\iota=\iota'$. Since $\Aut_\Q(E)=\{\pm1\}$, the markings $\iota$ and $-\iota$ of a single curve give the same marked curve.

A model with a distinguished point of order $n$ also represents curves with larger torsion. For example, if $E(\Q)_{\tor}\simeq C_6$, then $E$ occurs in the parametrizations for $C_2$, $C_3$ and $C_6$. We therefore keep track of the chosen points until we have estimates for all the families.

Two multiplicities must be taken into account: a curve can admit several markings, and distinct integral parameters can represent the same marked curve. Lemma~\ref{marks} combines them.

\subsection{The four special models}\label{ss:special}
Each equation in \eqref{special} below has two parameters $a,b$ and a pair of weights $(i,j)$. The weights describe how the parameters change under a rational scaling, so they also specify which powers of a prime can be removed simultaneously. We write $F$ for the discriminant before minimization.

For a prime $p$ write $\cP_p$ for the set of pairs in $\Z_p^2$ for which $p^i\mid a$ and $p^j\mid b$ do not hold simultaneously. A pair of integers is primitive if it belongs to every $\cP_p$. We leave out the pairs with $F=0$.
\begin{equation}\label{special}
\begin{array}{ccll}
 G &(i,j)&\text{equation}&F\\ \hline
 C_2&(2,4)& y^2=x^3+ax^2+bx&16b^2(a^2-4b)\\
 C_3&(1,3)& y^2+axy+by=x^3& b^3(a^3-27b)\\
 C_4&(1,2)& y^2+axy-aby=x^3-bx^2&a^2b^4(a^2+16b)\\
 C_2\times C_2&(2,2)&y^2=x(x-a)(x-b)&16a^2b^2(a-b)^2
\end{array}
\end{equation}
These are classical normal forms; we follow the presentation of Barrios~\cite[Section~2]{Bar}. The $C_2$ row is the normal form $y^2=x^3+a_2x^2+a_4x$ of a curve with a rational point of order two at the origin~\cite[Section~2.1]{Bar}, and the $C_2\times C_2$ row is the case in which the quadratic factor splits~\cite[Lemma~2.2]{Bar}. The $C_3$ row is the normal form $y^2+a_1xy+a_3y=x^3$ of a curve with a rational point of order three at the origin~\cite[Lemma~2.4 and Corollary~2.5]{Bar}, \cite[Lemma~1.1]{Baa}. The $C_4$ row is the Tate normal form $y^2+xy-ty=x^3-tx^2$ for a point of order four~\cite[Table~3]{Kub}, \cite[Lemma~2.6 and Table~1]{Bar}: putting $t=b/a^2$ and replacing $(x,y)$ by $(x/a^2,y/a^3)$ turns it into the $C_4$ row; here $a\ne0$, since $F$ vanishes when $a=0$. Barrios normalizes the parameters differently, since his aim is to classify minimal models; the normalizations used here are derived below.

Throughout we write $k=j/i$, $w=1+k$ and $R(a,b)=\max(|a|,|b|^{1/k})$, so that the box $R\le B$ has area $4B^w$. Both coordinates range over all integers. For $C_2$ complete the square and translate the marked root to zero. For $C_2\times C_2$ take the roots corresponding to the images of the two standard generators and their sum, in that order, translating the first to zero. The changes preserving these normalizations are scalings with weights $(2,4)$ and $(2,2)$.

For $C_3,C_4$ put the marked point at the origin and its tangent at $y=0$. This is possible because the tangent is nonvertical. The equation becomes
\[
 y^2+a_1xy+a_3y=x^3+a_2x^2,\qquad a_3\ne0 .
\]
Let $Q=(0,0)$. Setting $y=0$ gives $x^2(x+a_2)=0$, so the third intersection of the tangent with the cubic is $-2Q=(-a_2,0)$. Thus $3Q=0$ precisely when $a_2=0$, and we take $(a,b)=(a_1,a_3)$. If $a_2\ne0$, then $Q$ has order four precisely when $(-a_2,0)$ equals its inverse. Since inversion sends $(x,y)$ to $(x,-y-a_1x-a_3)$, this condition reads $a_3=a_1a_2$. Taking $(a,b)=(a_1,-a_2)$ gives the $C_4$ row of \eqref{special}.

A change of Weierstrass coordinates fixing the origin of the affine plane and its distinguished tangent has no translation or shear term. Only a scaling remains. For each of the four models the orbit of a rational pair under $(a,b)\mapsto(u^ia,u^jb)$ has a primitive integral representative. To see uniqueness up to sign, put
\[
 t_p=\min\left\{\left\lfloor\frac{v_p(a)}{i}\right\rfloor,
                   \left\lfloor\frac{v_p(b)}{j}\right\rfloor\right\},
 \qquad v_p(0)=+\infty .
\]
Integrality requires $v_p(u)\ge-t_p$, and primitivity forces equality. The product $\prod_p p^{-t_p}$ is finite since the pair is nonzero. The remaining unit $\pm1$ gives one representative for the even weights and two for the other rows. The sign acts by $(a,b)\mapsto(-a,-b)$ for $C_3$ and by $(a,b)\mapsto(-a,b)$ for $C_4$. Minimality of the Weierstrass equation is a separate local question, addressed in Section~\ref{local}.

\subsection{The ten binary families}\label{ss:binary}
The remaining models come from a rational parameter $[a:b]\in\PP^1(\Q)$. A choice of coprime homogeneous coordinates gives $(i,j)=(1,1)$ and $k=1$. In particular $[a:b]$ has the two representatives $(a,b)$ and $(-a,-b)$. These are homogeneous versions of Kubert's Tate normal forms~\cite[Table~3]{Kub}. We use the equations of Barrios~\cite[Tables~3 and~6]{Bar}, recording the data to fix the normalization. Put
\[
 J=a^2-ab+b^2,\quad K=a^2-3ab+3b^2,\quad U=a^2-2ab+2b^2,
 \qquad W=a^2+4ab+8b^2 .
\]
Use the equation
\begin{equation}\label{binary}
 y^2+lxy+mr y=x^3+mx^2 .
\end{equation}
The coefficient $m$ is distinct from the marking multiplicity $m_G$.
\begin{center}\small\setlength{\tabcolsep}{4pt}
\begin{tabular}{@{}clll@{}}
\toprule
$G$&$l$&$m$&$r$\\\midrule
$C_5$&$a-b$&$-ab$&$a$\\
$C_6$&$a-b$&$-b(a+b)$&$a$\\
$C_7$&$a^2+ab-b^2$&$ab^2(a-b)$&$a^2$\\
$C_8$&$-a^2+4ab-2b^2$&$-b^2(a-2b)(a-b)$&$ab$\\
$C_9$&$a^3+ab^2-b^3$&$ab^2(a-b)J$&$a^3$\\
$C_{10}$&$a^3-2a^2b-2ab^2+2b^3$&$-ab^3(a-2b)(a-b)$&$a(a^2-3ab+b^2)$\\
$C_{12}$&$-a^4+2a^3b+2a^2b^2-8ab^3+6b^4$&$b(a-2b)(a-b)^2KU$&$-a(a-b)^3$\\
$C_2\times C_4$&$a$&$-b(a+4b)$&$a$\\
$C_2\times C_6$&$-19a^2+2ab+b^2$&$-2a(a-b)^2(5a-b)$&$b^2-9a^2$\\
$C_2\times C_8$&$-a^4-8a^3b-24a^2b^2+64b^4$&$-4ab^2(a+2b)(a+4b)^2W$&$-2b(a+4b)(a^2-8b^2)$\\
\bottomrule
\end{tabular}
\end{center}
We index the model discriminants by $n$ for $C_n$ and by $(2,n)$ for $C_2\times C_n$. With this convention we obtain
\begin{align*}
 F_5&=-(ab)^5(a^2+11ab-b^2),\\
 F_6&=a^2b^6(a+b)^3(a+9b),\\
 F_7&=-(ab(a-b))^7(a^3+5a^2b-8ab^2+b^3),\\
 F_8&=a^2b^8(a-2b)^4(a-b)^8(a^2-8ab+8b^2),\\
 F_9&=-(ab(a-b))^9J^3(a^3+3a^2b-6ab^2+b^3),\\
 F_{10}&=a^5 b^{10}(a-2b)^5(a-b)^{10}(a^2-3ab+b^2)^2(a^2+2ab-4b^2),\\
 F_{12}&=a^2 b^{12}(a-2b)^6(a-b)^{12}(a^2-6ab+6b^2)U^3K^4,\\
 F_{2,4}&=a^2 b^4(a+4b)^4(a+8b)^2,\\
 F_{2,6}&=64a^6(a-b)^6(3a-b)^2(3a+b)^2(5a-b)^6(9a-b)^2,\\
 F_{2,8}&=256(ab(a+2b)(a+4b))^8(a^2-8b^2)^2W^4(a^2+8ab+8b^2)^2.
\end{align*}
With $n=mr$, $u=l^2+4m$, $v=ln$ and $z=n^2$, the formulas to check are
\[
 c_4=u^2-24v,\quad c_6=-u^3+36uv-216z,\quad
 F=-u^2mz-8v^3-27z^2+9uvz .
\]
In particular all irreducible factors have degree at most three. For every group define $P$ to be the product of the distinct primitive integral irreducible factors of $F$, up to an irrelevant overall sign. Contents are omitted. For instance $P_4=ab(a^2+16b)$ and $P_{2,2}=ab(a-b)$.

\subsection{Why the parameter counts markings}\label{ss:markings}
For the ten models in \eqref{binary} we first specify the points giving the marking. We then compare degrees over the $j$-line to show that each isomorphism class of marked curves arises from a unique projective parameter, a fact that does not follow from the orders of the points alone.

For $C_n$ in \eqref{binary} use $O_1=(0,0)$ as generator of order $n$. For $C_2\times C_n$ mark this generator of order $n$ and an independent point of order two with abscissa
\[
 ab,\quad 2a(a-b)^2(3a-b),\quad
 8b^3(a+2b)(a^2-8b^2)W
\]
in the order $n=4,6,8$. Its ordinate is $-(lx+mr)/2$. These assertions follow from the Tate normal forms in \cite[Section~2]{Bar}, and they can also be checked directly. The second multiple of $O_1$ is $(-m,lm-mr)$. From $(x,y)=iO_1$ with $x\ne0$, the next coordinates are
\[
 x'=(y/x)^2+l(y/x)-m-x,\qquad y'=-(y/x+l)x'-mr.
\]
To verify that $O_1$ has order exactly $n$, set $a=1$, regard $l,m,r$ as polynomials in $b$, and iterate these formulas in the field $\Q(b)$, starting from $2O_1$. For each row one finds that the abscissa of $iO_1$ is a nonzero rational function of $b$ for $2\le i\le n-2$, so that the formulas apply at every step, and that $(n-1)O_1=(0,-mr)$. This last point is $-O_1$, the other point of the curve with abscissa $0$. Hence $nO_1=O$, while none of the points $iO_1$ with $1\le i\le n-1$ is $O$. The three displayed abscissas solve $4x^3+ux^2+2vx+z=0$ and differ from $x((n/2)O_1)$. For instance the $C_2\times C_4$ cubic factors as $(x-ab)(4x+a^2+4ab)(x-b(a+4b))$, and the last root is $x(2O_1)$. These finite rational function identities are verified by the script \texttt{verify\_models.py} of the code that accompanies this paper~\cite{Code}. These identities hold for the generic member of the family, and we need them for every pair $(a,b)$ with $F(a,b)\ne0$. They persist for the following reason. On an elliptic curve over a field of characteristic zero the points of order dividing $N$ form a group of exactly $N^2$ elements, so in a family of elliptic curves two distinct torsion sections never meet on a smooth fibre. In the language of schemes, the $N$-torsion of the family is finite \'etale over the locus $F\ne0$. Hence a point of exact order $n$ on the generic member specializes to a point of exact order $n$ on every smooth member, and the marked point of order two remains different from $(n/2)O_1$.

\smallskip
\noindent\emph{Degree of the forgetful map.}
Write $X_G$ for the smooth compactification of the modular curve classifying the indicated markings. This curve is geometrically connected. Indeed, over $\mathbb C$, the modular group is transitive on primitive vectors modulo $n$ by the surjectivity of $\mathrm{SL}_2(\Z)\to\mathrm{SL}_2(\Z/n\Z)$. For $C_2\times C_n$ the stabilizer of the first basis vector contains the shear taking the second to its sum with the first. Modulo two this interchanges the two allowed additional points. Thus the generic degrees of the forgetful maps to the $j$-line are
\[
 \frac{n^2}2\prod_{p\mid n}(1-p^{-2})\quad\text{and}\quad
 n^2\prod_{p\mid n}(1-p^{-2}),
\]
respectively, by identifying markings under simultaneous negation. Indeed the Chinese remainder theorem gives
$\prod_{p^e\parallel n}(p^{2e}-p^{2e-2})$
choices of a vector of order $n$. For $C_2\times C_n$ the nonzero vector given by the multiple $n/2$ of that point leaves two possibilities for the extra point of order two. Finally the generic automorphism group $\{\pm1\}$ acts freely on either set of choices.

\smallskip
\noindent\emph{Degree of the parametrization.}
The markings have trivial stabilizer. Indeed, in each of the ten groups the marking contains a point of order at least four. The automorphism $[-1]$ fixes only points of order dividing two. Any other nonidentity geometric automorphism $\xi$ occurs only for $j=0,1728$ and acts as multiplication by a root of unity $\zeta$ of order $3$, $4$ or $6$. Its fixed points form the kernel of $1-\xi$, a group of order $\deg(1-\xi)=|1-\zeta|^2$, which is $3$, $2$ or $1$ respectively. Such a group contains no point of order four or more. Equivalently one can use the fine moduli description in \cite[Section~2.3]{Bar}. We recall what is used about $X_G$ \cite[Sections~1.5 and~2.3]{DS}. Over $\mathbb C$ it is the compactification of the quotient of the upper half-plane by the congruence subgroup $\Gamma\subseteq\mathrm{SL}_2(\Z)$ that fixes the marking, which is $\Gamma_1(n)$ for $C_n$. Its points outside the cusps correspond to the isomorphism classes of marked curves over $\mathbb C$, and the forgetful map to the $j$-line has degree equal to the number of markings of a generic curve up to sign, computed above. Because the markings have trivial stabilizer, the image of $\Gamma$ in $\mathrm{PSL}_2(\Z)$ acts freely on the upper half-plane. Consequently distinct points of $X_G$ outside the cusps carry nonisomorphic marked curves, and the forgetful map is unramified except above $j=0$, $1728$ and $\infty$; this is used again in Section~\ref{geometry}. The marked family therefore gives a rational map from $\PP^1$ to this modular curve, extending to the smooth compactification by properness. The binary forms $F$ and $c_4$ have no common projective zero, as is checked by the resultants below. The composite $j=c_4^3/F$ thus has degree $\deg F$, exactly the corresponding generic degree just computed. For example, for $C_2\times C_6$ the forgetful map has degree $6^2(1-2^{-2})(1-3^{-2})=24$ and $F_{2,6}$ has degree $24$. In every row we therefore have
\[
 \deg(j:\PP^1\to\PP^1)
 =\deg(\PP^1\to X_G)\deg(X_G\to\PP^1)
 =\deg(X_G\to\PP^1).
\]
It follows that $\PP^1\to X_G$ has degree one and hence is an isomorphism over $\Q$. The open subset where $F\ne0$ is precisely the inverse image of the finite $j$-line.

Let $(E,\iota)$ be a marked curve over $\Q$ in one of the ten binary families. Its moduli point has a unique inverse image $[a:b]$ under the isomorphism just obtained. This parameter is rational since the isomorphism is defined over $\Q$. Choose coprime integral coordinates. Over $\overline{\Q}$ the resulting marked curve is isomorphic to $(E,\iota)$. Such an isomorphism is unique because the geometric stabilizer of the marking is trivial. Every Galois conjugate is therefore the same isomorphism, so it is defined over $\Q$. The two signed pairs $(a,b)$ and $(-a,-b)$ are the only coprime representatives of $[a:b]$.

\begin{lemma}\label{marks}
Let $G$ be a nontrivial group in Table~\ref{groups} and let $E/\Q$ be an elliptic curve. The number of primitive parameter pairs in the family for $G$ representing the $\Q$-isomorphism class of $E$ is
\[
 \bigl|\operatorname{Inj}\bigl(G,E(\Q)_{\tor}\bigr)\bigr|,
\]
the number of injective homomorphisms from $G$ to $E(\Q)_{\tor}$.
In particular this number is $m_G=|\operatorname{Aut}G|$ for exact torsion $G$, and is bounded uniformly in $E$.
\end{lemma}
\begin{proof}
A primitive pair $(a,b)$ defines a marked curve: the model $E(a,b)$ together with the injection of $G$ given by its marked points. Two primitive pairs define isomorphic marked curves exactly when they are equal or one is obtained from the other by the remaining sign $(a,b)\mapsto\bigl((-1)^ia,(-1)^jb\bigr)$ (Sections~\ref{ss:special} and~\ref{ss:markings}). Hence each isomorphism class of marked curves contains two primitive pairs if $i$ or $j$ is odd, and one if both are even. Both weights are even exactly for $C_2$ and $C_2\times C_2$, that is, exactly when $2G=0$.

Now fix $E$. Choosing an isomorphism from a marked curve to $E$ transports its marking to an injection $G\hookrightarrow E(\Q)_{\tor}$, and two choices differ by an element of $\Aut_\Q(E)$. This group is $\{\pm1\}$, even for $j=0,1728$, since the further automorphisms are defined only over $\Q(\sqrt{-3})$ or $\Q(i)$. Thus the isomorphism classes of marked curves with underlying curve $E$ correspond to the orbits of $\{\pm1\}$ on $\operatorname{Inj}(G,E(\Q)_{\tor})$. If $2G\ne0$, some $g\in G$ has $2g\ne0$, so $-\iota\ne\iota$ for every injection $\iota$; there are $|\operatorname{Inj}|/2$ orbits, each carrying two primitive pairs. If $2G=0$, negation fixes every injection; there are $|\operatorname{Inj}|$ orbits, each carrying one pair. In both cases the number of pairs is $|\operatorname{Inj}(G,E(\Q)_{\tor})|$. For exact torsion $G$ this is $|\Aut G|$, and the uniform bound follows from Mazur's list.

For instance, an ordered basis of $C_2\times C_2$ gives $3\cdot2=6$ choices. For exact $C_3$ the two generators give a single marked class with two signed pairs. A curve with torsion $C_6$ in the example at the start of this section gives respectively $1,2,2$ pairs in the $C_2,C_3,C_6$ families.
\end{proof}

\section{Local normalization}\label{local}
The equations of Section~\ref{params} are integral, but they need not be minimal, and so $F(a,b)$ and $P(a,b)$ are not yet the minimal discriminant and the conductor. This section measures the difference one prime at a time. In Section~\ref{geometry} we fix the weights used to measure regions in the parameter plane, record the degree identities $D_0=dw$ and $L=w+D_0/6$ behind the two exponents, and prove Lemma~\ref{scale}. It states that outside $S=\{2,3,5,7\}$ the displayed equation is minimal at every primitive pair, with conductor exponent $0$, $1$ or $2$ given by a simple rule, and that at the primes of $S$ the scale $u_p$ from the displayed equation to a minimal one is bounded. The same lemma gives $H(E)\asymp_GR^{D_0}$, which ties the size of the parameters to the height. A bound on $u_p$ does not suffice for counting, however. For the congruence arguments of the later sections we need $u_p$ and the conductor exponent $f_p$ to be determined by $(a,b)$ modulo a fixed power of $p$, even as the parameters approach the singular locus $F=0$, where $v_p(F)$ is unbounded. This is Lemma~\ref{modulus}, proved in Section~\ref{ss:modulus}. Finally, in Section~\ref{mass} we compute exactly, for the four logarithmic families, the proportion of primitive pairs at which minimization changes the discriminant. This happens only at the prime $2$, and the resulting factors \eqref{masses} enter the leading coefficients of Theorem~\ref{thD}.

\smallskip\noindent\emph{Conventions on Weierstrass equations.}
We recall the standard facts used throughout this section \cite[Chapter~III, \S1 and Chapter~VII, \S\S1 and~5]{Sil}. A Weierstrass equation $y^2+a_1xy+a_3y=x^3+a_2x^2+a_4x+a_6$ has invariants $c_4$, $c_6$ and a discriminant $\Delta$, which are polynomials in the coefficients with integer coefficients and satisfy $c_4^3-c_6^2=1728\Delta$; the $j$-invariant is $c_4^3/\Delta$. Two Weierstrass equations of the same curve over a field $K$ differ by a change of variables $x=u^2x'+r$, $y=u^3y'+su^2x'+t$ with $u\in K^\times$ and $r,s,t\in K$, and then
\[
 c_4'=u^{-4}c_4,\qquad c_6'=u^{-6}c_6,\qquad \Delta'=u^{-12}\Delta .
\]
An equation with coefficients in $\Z_p$ is \emph{minimal at $p$} if $v_p(\Delta)$ is least among all such equations of the curve over $\Q_p$. Every elliptic curve $E/\Q$ has an equation over $\Z$ that is minimal at all primes; its discriminant is the minimal discriminant $\Delta_E$. If an integral equation is not minimal at $p$, a minimal one is obtained by a change of variables with $v_p(u)\ge1$, so that
\[
 v_p(c_4)\ge4,\qquad v_p(c_6)\ge6,\qquad v_p(\Delta)\ge12 .
\]
Thus an integral equation for which one of these three inequalities fails is minimal at $p$. This is the test we apply most often. For $p\ge5$ it is sharp: an integral equation is minimal at $p$ if and only if $v_p(\Delta)<12$ or $v_p(c_4)<4$. For $p=2$ and $p=3$ the three inequalities do not suffice for a division to be possible, and at $2$ we shall use the criterion of Kraus \eqref{two}. Finally, for an equation that is minimal at $p$, the reduction is good if $p\nmid\Delta$, multiplicative if $p\mid\Delta$ and $p\nmid c_4$, and additive if $p\mid\Delta$ and $p\mid c_4$. The conductor exponent $f_p=v_p(N_E)$ is $0$ in the first case and $1$ in the second. In the third case $f_p\ge2$, with equality when $p\ge5$.

\subsection{Weights and resultants}\label{geometry}
We use $(i,j)$ to impose primitivity and $(1,k)=(1,j/i)$ to measure the size of a region in the parameter plane. For example, in the $C_2$ model a common scaling at $p$ removes $(p^2,p^4)$, whereas a real box has side lengths $2B$ and $2B^2$. The first convention gives the density $1-p^{-6}$ at $p$ and the second gives the volume $4B^3$.

Let $D_0,L$ be the weighted degrees of $F,P$ for weights $(1,k)$. Thus $F(Ta,T^kb)=T^{D_0}F(a,b)$, and similarly for $P$ with exponent $L$. Direct calculation gives
\begin{equation}\label{weights}
 \deg c_4=D_0/3,\quad \deg c_6=D_0/2,\quad
 D_0=dw,\quad L=w+D_0/6 .
\end{equation}
The four special rows in \eqref{special} have $(D_0,L)=(6,4),(12,6),(12,5),(6,3)$ respectively. In the binary rows $D_0=2d$.

Use $S=\{2,3,5,7\}$ throughout the conductor argument. The following table verifies, for the ten binary rows, that the primes outside $S$ cause no difficulty. We need to know that away from $S$ a primitive zero of $P$ modulo $p$ lies on just one factor, that this zero is simple in an affine chart, and that $c_4$ is a unit there. The primes at which this could fail are listed in the last column. They are the prime divisors of the leading coefficient and discriminant of $P$ and of the resultant of $P,c_4$, computed in both charts $(1,t),(t,1)$, together with the primes dividing the content of $F$. The column $M_F$ is the maximum of $r m'$ over irreducible factors of $F$ of degree $r$ and multiplicity $m'$.
\begin{center}\small
\begin{tabular}{@{}lrrrl@{\qquad}lrrrl@{}}
\toprule
$G$&$D_0$&$L$&$M_F$&primes&$G$&$D_0$&$L$&$M_F$&primes\\\midrule
$C_5$&12&4&5&5&$C_{10}$&36&8&10&2,5\\
$C_6$&12&4&6&2,3&$C_{12}$&48&10&12&2,3\\
$C_7$&24&6&7&7&$C_2\times C_4$&12&4&4&2\\
$C_8$&24&6&8&2&$C_2\times C_6$&24&6&6&2,3,5\\
$C_9$&36&8&9&3&$C_2\times C_8$&48&10&8&2\\
\bottomrule
\end{tabular}
\end{center}
For example $P_6=ab(a+b)(a+9b)$ has four linear factors. A collision of two projective zeros can occur only at primes dividing $9$ or $9-1$, namely $3$ or $2$. The resultant with $c_4$ introduces no further primes. The two charts include the direction at infinity as well as the finite slopes. In the four special rows the same nonintersection away from the origin in characteristic zero and outside $S$ follows by substituting each factor of $F$. In particular $c_4,c_6$ have no common zero away from the origin in characteristic zero by $c_4^3-c_6^2=1728F$.

\begin{lemma}\label{scale}
At a nonsingular pair in $\cP_p$ write $u_p=(v_p(F)-v_p(\Delta_E))/12$ and $f_p=v_p(N_E)$, using a local minimal equation and the local conductor. Then $u_p$ is a nonnegative integer bounded in terms of $G,p$. For $p\notin S$ we have $u_p=0$ and
\[
 f_p=\begin{cases}
 0&p\nmid P,\\
 2&p\mid a,\ p\mid b,\\
 1&\text{otherwise}.
 \end{cases}
\]
The middle case can occur only in the four special rows.

For a nonsingular primitive integral pair the corresponding global quantities satisfy
\[
 U_0=\prod_p p^{u_p}\ll_G1,\qquad
 \Delta_E=F/U_0^{12},\qquad H(E)\asymp_G R^{D_0}.
\]
\end{lemma}
\begin{proof}
\emph{Primes outside $S$.}
Suppose first that $p\notin S$ and at least one of $a,b$ is a $p$-adic unit. The primes dividing the content of $F$ lie in $S$, so $F(a,b)$ and $P(a,b)$ are divisible by the same primes outside $S$. If $p\nmid P(a,b)$, the discriminant $F(a,b)$ is a $p$-adic unit, the equation is minimal at $p$, the reduction is good, and $u_p=f_p=0$. If $p\mid P(a,b)$, then $c_4(a,b)$ is a $p$-adic unit, because $p$ divides neither the resultant of $P$ and $c_4$ in either affine chart (Section~\ref{geometry}) nor the analogous quantities in the four special rows. Since $v_p(c_4)=0<v_p(F)$, the equation is minimal at $p$ and the reduction is multiplicative, so $u_p=0$ and $f_p=1$.

Suppose next that $p$ divides both parameters. This is compatible with local primitivity only in \eqref{special}. The displayed equation reduces to the cuspidal cubic $y^2=x^3$. To conclude that the reduction is additive, we must first verify minimality. A division by $p$ would require all three inequalities
\[
            v_p(c_4)\ge4,\qquad v_p(c_6)\ge6,\qquad v_p(F)\ge12 .
\]
It suffices to rule out one in each case. Put $r=v_p(a),t=v_p(b)$.
\begin{itemize}
\item For $C_2$, $c_4=16(a^2-3b)$ and $c_6=-32a(2a^2-9b)$. Since $p\ge5$, $v_p(c_4)=v_p(a^2-3b)$, which equals $\min(2r,t)$ unless $2r=t$. Primitivity for the weights $(2,4)$ excludes $r\ge2$ together with $t\ge4$. Hence $\min(2r,t)\le3$, and $2r=t$ forces $r=1$, $t=2$. In that case $v_p(c_4)\ge4$ would require $a^2\equiv3b\bmod p^4$. Then $2a^2-9b\equiv-3b\bmod p^4$ has valuation $2$, so $v_p(c_6)=1+2=3<6$.
\item For $C_3$, $t\le2$ and $v_p(F)=4t<12$.
\item For $C_4$, $t=1$ and $c_4=a^4+16a^2b+16b^2$ has valuation two.
\item For $C_2\times C_2$ divide $a,b$ by $p$. At least one of the new invariants $c_4,c_6$ is a unit. The original valuations have gained two and three respectively.
\end{itemize}
The equation is therefore minimal and the reduction additive. Since $p\ge5$, the conductor exponent is two by the standard local rule \cite[(4)]{JOP}.

\emph{Bounded scales at the remaining primes.}
For any fixed $p$, $\cP_p$ is compact and excludes the origin. The continuous function $\max(|c_4|_p,|c_6|_p)$ is bounded below by a positive constant. Since $p^{4u_p}\mid c_4$ and $p^{6u_p}\mid c_6$, this bounds $u_p$. As $S$ is finite, we obtain $U_0\ll_G1$. The formula for $\Delta_E$ follows from the transformation law for discriminants.

\emph{Comparison with the short height.}
On the real shell $R=1$ the maximum of $|c_4|^3,c_6^2$ is bounded above and below. Writing $c_{4,\min},c_{6,\min}$ for the invariants of a minimal equation, homogeneity gives
\[
 \max\{|c_{4,\min}|^3,c_{6,\min}^2\}
   =U_0^{-12}\max\{|c_4|^3,c_6^2\}\asymp_G R^{D_0}.
\]
The short equation with coefficients $-27c_{4,\min},-54c_{6,\min}$ has invariants $6^4c_{4,\min}$ and $6^6c_{6,\min}$. If passing to the primitive short equation divides the coefficients by $v^4,v^6$, respectively, its discriminant is $(6/v)^{12}\Delta_E$. Minimality at each prime implies $v_p(v)\le v_p(6)$, so $v\mid6$. The resulting change in height is bounded by an absolute factor.
\end{proof}

\smallskip\noindent\emph{Why the two degree identities hold.}
By Lemma~\ref{scale} the number of primitive parameters giving height at most $X$ lies between the counts in two boxes $R\le cX^{1/D_0}$ with different fixed constants $c>0$. Both counts have order $X^{w/D_0}$. Indeed, even ordinary coprime pairs have positive density in these boxes, by M\"obius inversion, and $F=0$ has density zero. By Lemma~\ref{marks} the same order holds for curves admitting a marking. Summing the estimates of Harron and Snowden~\cite{HS} over the possible torsion groups containing $G$ gives order $X^{1/d}$, since every proper overgroup has larger $d$ by Table~\ref{groups}. This explains $D_0=dw$.

For the ten binary families, $w=2$ and the degree of the map to the $j$-line is $\mu=D_0$ by Section~\ref{params}. Its poles are the distinct zeros of $F$ on $\PP^1(\mathbb C)$, so there are $L=\deg P$ of them. The marking has trivial geometric stabilizer. The modular covering is therefore unramified away from $0,1728,\infty$, with indices $3$ and $2$ above $0$ and $1728$, respectively (see \cite[Section~3.1]{DS}). The ramification contribution above infinity is the sum of the pole orders minus the number of poles. Riemann--Hurwitz now gives
\[
 -2=-2\mu+\frac{2\mu}{3}+\frac{\mu}{2}+(\mu-L),
 \qquad L=2+\mu/6 .
\]
For the four special models the weighted identity $L=w+D_0/6$ follows directly from the degrees above.

\subsection{Fixed moduli at the exceptional primes}\label{ss:modulus}
The nonsingular pairs form an open subset of $\cP_p$ which is not compact, and $v_p(F)$ grows without bound near the zeros of $F$. We show that a single modulus nevertheless determines both $u_p$ and $f_p$.

\begin{lemma}\label{modulus}
For a fixed $p$ there is an integer $h_p$ such that $u_p$ and $f_p$ at every nonsingular pair in $\cP_p$ are determined by $(a,b)\bmod p^{h_p}$.
\end{lemma}
\begin{proof}
It suffices to cover $\cP_p$ by residue balls on each of which the two exponents are constant on the nonsingular pairs. Such balls must also be constructed about the zeros of $F$. Since $\cP_p$ is compact, finitely many of these balls then cover it, and the largest of their depths works throughout.

\emph{The scale.} Let $\mathcal I\subset\Z_p^2$ be the set of pairs $(c_4,c_6)$ that are the invariants of some Weierstrass equation with coefficients in $\Z_p$, singular equations included. We claim that $\mathcal I$ is open and closed. It is the image of the compact set $\Z_p^5$ of coefficient vectors under a continuous map, hence compact and closed. For fixed $(a_1,a_2,a_3)$ the map $(a_4,a_6)\mapsto(c_4,c_6)$ is affine and triangular, with diagonal entries $-48$ and $-864$; its image is therefore a coset of an open subgroup of $\Z_p^2$, so $\mathcal I$ is also open. Now an elliptic curve over $\Q_p$ with invariants $(c_4,c_6)$ has an integral Weierstrass equation with invariants $(p^{-4u}c_4,p^{-6u}c_6)$ exactly when this pair lies in $\mathcal I$. Indeed, a Weierstrass equation over $\Q_p$ with invariants $(c_4',c_6')$ and $c_4'^3\ne c_6'^2$ is isomorphic over $\Q_p$ to $y^2=x^3-27c_4'x-54c_6'$, so it is determined up to isomorphism by its invariants; and an integral equation for $E$ whose invariants are $(p^{-4u}c_4,p^{-6u}c_6)$ is one obtained from our model by a scaling with $v_p(u')=u$. Hence, at a nonsingular pair,
\[
 u_p(a,b)=\max\{u\ge0:\ (p^{-4u}c_4(a,b),\,p^{-6u}c_6(a,b))\in\mathcal I\}.
\]
By Lemma~\ref{scale} only the finitely many values $0\le u\le U$ occur, with $U$ depending on $G$ and $p$. For each such $u$ the condition in the braces defines an open and closed subset of $\cP_p$, since $(a,b)\mapsto(p^{-4u}c_4,p^{-6u}c_6)$ is continuous. A finite Boolean combination of open and closed subsets of the compact set $\cP_p$ is a finite union of residue balls. Hence $u_p$ is determined by $(a,b)$ modulo a fixed power of $p$, singular parameters included in the covering.

\emph{The conductor at smooth points.} At a pair with $F\ne0$ the conductor exponent is locally constant, by Tate's algorithm \cite[Proposition 3.3]{DD}. Every nonsingular pair therefore has a ball around it on which $f_p$ is constant.

\emph{The conductor near the singular locus.} Let $(a_0,b_0)\in\cP_p$ with $F(a_0,b_0)=0$. Then $c_4$ and $c_6$ do not vanish there: from $c_4^3-c_6^2=1728F$ we get $c_4^3=c_6^2$, and $c_4,c_6$ have no common zero away from the origin (Section~\ref{geometry}). As $(a,b)\to(a_0,b_0)$ through nonsingular pairs, $|F|_p\to0$ while $|c_4|_p$ stays fixed, so $|j|_p=|c_4^3/F|_p\to\infty$. On a sufficiently small ball, every nonsingular pair therefore gives a curve with $|j|_p>1$, that is, with potentially multiplicative reduction. Such curves are described by Tate's theory, which we now recall \cite[Chapter~V, Sections~3 and~5]{SilAdv}. For every $q\in\Q_p^\times$ with $|q|_p<1$ there is an elliptic curve $E_q$ over $\Q_p$, the \emph{Tate curve} with parameter $q$. It is given by an explicit equation $y^2+xy=x^3+a_4(q)x+a_6(q)$ whose coefficients are power series in $q$ with integral coefficients and without constant term. The curve $E_q$ has split multiplicative reduction. Its $j$-invariant is $j(E_q)=q^{-1}+744+196884q+\cdots$, so that $|j(E_q)|_p=|q|_p^{-1}$, and every $j\in\Q_p$ with $|j|_p>1$ equals $j(E_q)$ for exactly one $q$. Its points are uniformized: there is an isomorphism of groups $\overline{\Q}_p^{\,\times}/q^{\Z}\simeq E_q(\overline{\Q}_p)$ that commutes with the action of $\operatorname{Gal}(\overline{\Q}_p/\Q_p)$. Tate's theorem states that an elliptic curve $E/\Q_p$ with $|j(E)|_p>1$ becomes isomorphic to the Tate curve $E_q$ with $j(E_q)=j(E)$ over the field $\Q_p(\sqrt{\gamma})$. Here $\gamma=-c_4/c_6$ is computed from any Weierstrass equation of $E$, and its class in $\Q_p^\times/(\Q_p^\times)^2$ does not depend on the equation. In other words, $E$ is the quadratic twist of $E_q$ by the character $\chi$ of $\operatorname{Gal}(\overline{\Q}_p/\Q_p)$ attached to $\Q_p(\sqrt\gamma)$, which is trivial when $\gamma$ is a square. We show that the square class of $-c_4/c_6$ is constant near $(a_0,b_0)$. Write
\[
 -\frac{c_4}{c_6}=-c_6\cdot\frac{c_4}{c_6^2},\qquad
 \frac{c_4^3}{c_6^2}=1+\frac{1728F}{c_6^2}.
\]
The second factor $c_4/c_6^2$ is a square times $c_4^3/c_6^2$, and $1728F/c_6^2\to0$. Since $1+p\Z_p$ for odd $p$, and $1+8\Z_2$ for $p=2$, consist of squares, $c_4^3/c_6^2$ is a square once the ball is small enough ($1728=2^6\cdot27$ is divisible by $8$). Hence $-c_4/c_6$ has the square class of $-c_6$, and $-c_6(a,b)$ has the square class of $-c_6(a_0,b_0)\ne0$ on a small ball, by the same fact about $1+p\Z_p$ and $1+8\Z_2$. The character $\chi$ is therefore constant on the nonsingular pairs of a ball around $(a_0,b_0)$.

The conductor exponent depends only on $\chi$. To see this we use the description of $f_p$ in terms of Galois representations \cite[Chapter~IV, \S10]{SilAdv}. Fix a prime $\ell\ne p$ and let $V_\ell(E)=T_\ell(E)\otimes_{\Z_\ell}\Q_\ell$, where $T_\ell(E)$ is the $\ell$-adic Tate module of $E$, the inverse limit of the groups of $\ell^n$-torsion points. It is a two-dimensional representation of $\operatorname{Gal}(\overline{\Q}_p/\Q_p)$. Let $I$ be the inertia subgroup and $I^{\rm w}\subset I$ the wild inertia subgroup, which is a pro-$p$ group. Then
\[
 f_p=\big(2-\dim V_\ell(E)^{I}\big)+\operatorname{sw}\big(V_\ell(E)\big),
\]
where the Swan conductor $\operatorname{sw}$ depends only on the action of $I^{\rm w}$ and vanishes when $I^{\rm w}$ acts trivially.

Consider first the Tate curve. By the uniformization, the $\ell^n$-torsion of $E_q$ is generated by a primitive $\ell^n$-th root of unity and an $\ell^n$-th root of $q$. Since $\ell\ne p$, inertia fixes the roots of unity of $\ell$-power order. In a suitable basis of $V_\ell(E_q)$ every $\sigma\in I$ therefore acts by a matrix $\left(\begin{smallmatrix}1&\tau(\sigma)\\0&1\end{smallmatrix}\right)$, where the homomorphism $\tau:I\to\Z_\ell$ records the action of $\sigma$ on the $\ell$-power roots of $q$. It is nonzero because $v_p(q)>0$, and it is trivial on $I^{\rm w}$ because a pro-$p$ group has no nontrivial homomorphism to $\Z_\ell$. Thus $V_\ell(E_q)^I$ is a line and $I^{\rm w}$ acts trivially, and the formula gives $f_p=1$ for $E_q$.

Now $V_\ell(E)=V_\ell(E_q)\otimes\chi$. If $\chi$ is unramified, inertia acts on $V_\ell(E)$ as on $V_\ell(E_q)$; the curve has multiplicative reduction and $f_p=1$. If $\chi$ is ramified, choose $\sigma_0\in I$ with $\chi(\sigma_0)=-1$. It acts on $V_\ell(E)$ by the negative of a unipotent matrix, whose only eigenvalue is $-1$, so $V_\ell(E)^I=0$. The wild inertia group acts on $V_\ell(E)$ through $\chi$ alone, that is, as on $\chi\oplus\chi$, and hence $\operatorname{sw}(V_\ell(E))=2\operatorname{sw}(\chi)$. The Artin conductor exponent of the ramified character $\chi$ is $a(\chi)=1+\operatorname{sw}(\chi)$, and we obtain
\[
 f_p=2+2\big(a(\chi)-1\big)=2a(\chi),
\]
independently of the Tate parameter $q$. For odd $p$ this is $2$, and for $p=2$ it is $4$ or $6$. Thus $f_p$ is constant on the nonsingular pairs of a ball around every singular parameter.

\emph{Conclusion.} Every point of the compact set $\cP_p$ has a residue ball on whose nonsingular pairs $u_p$ and $f_p$ are constant. Finitely many such balls cover $\cP_p$, and the largest of their depths is the required $h_p$.
\end{proof}

\subsection{Exact scales in the four logarithmic cases}\label{mass}
Here we compute the proportion of primitive parameters for which minimization changes the discriminant. This matters even for the leading term. If the scale at $2$ is $2$, then $|\Delta_E|\le X$ permits $|F|\le2^{12}X$, increasing the leading weight of that residue class by $2^{12/d}$.

\smallskip
\noindent\emph{Odd primes.}
In all four cases the displayed equation is minimal at every odd prime. Write $r=v_p(a)$ and $t=v_p(b)$ as before. For $C_2$ the proof of Lemma~\ref{scale} applies for all $p\ge5$, leaving 3. At $3$ a unit $a$ gives a unit $c_4$, and $3\mid a$, $3\nmid b$ gives a unit $F$. Suppose $r,t\ge1$. When $r=1$ and $t\ge2$ we have
\[
 v_3(a^2)=2<1+t=v_3(3b),\qquad v_3(c_4)=2 .
\]
This covers arbitrarily large $t$. In the remaining cases either $t=1$ or $r\ge2$ and $t\le3$ by primitivity. Thus $t<2r$ and $v_3(F)=3t\le9$.

For $C_3$ at any prime with $p\mid a,b$, $t\le2$ gives $v_p(F)<12$ since the valuation is $4t$ away from $3$, and at $3$ we have
\[
 v_3(F)=3t+\min(3r,3+t)\le11
\]
as $3r$ and $3+t$ differ. If $a$ is a unit a bad prime has unit $c_4=a(a^3-24b)$. If $p\mid a$ and $b$ is a unit only $p=3$ can be bad, and $v_3(-a^6+36a^3b-216b^2)=3$. This proves minimality at 2 as well for $C_3$.

For $C_4$ the proof of Lemma~\ref{scale} works at every odd prime. For $C_6$ the resultant table leaves only $3$ among the odd primes. Here
\[
 c_4=(a+3b)(a^3+9a^2b+3ab^2+3b^3).
\]
If $3\nmid a$ this is a unit. Otherwise $b$ is a unit and the second factor has valuation one. If $9\mid a+3b$ then $v_3(a)=v_3(a+9b)=1$ and $v_3(F)=3$. In the remaining case $v_3(c_4)=2$.

\smallskip
\noindent\emph{The criterion at $2$.}
To test a division by $2^u$, put $x=c_4/2^{4u}$ and $y=c_6/2^{6u}$. At $2$, a pair $(x,y)$ of integral scaled invariants is admissible precisely when
\begin{equation}\label{two}
 x^3\equiv y^2\bmod64,\quad
 \big[y\equiv-1\bmod4\ \text{or}\
 (16\mid x,\ y\equiv0,8\bmod32)\big].
\end{equation}
This is the local criterion of Kraus \cite[Proposition 2]{Kraus}. It can also be checked by fixing $a_1,a_2,a_3$ as above. Variations of $a_4,a_6$ contain $64\Z_2\times32\Z_2$ in invariant space since the off-diagonal coefficient is $72(a_1^2+4a_2)$. Enumerating $a_1,a_2,a_3,a_4$ modulo $64,16,32,4$ with $a_6=0$ yields exactly the sixteen pairs modulo $(64,32)$ in \eqref{two}.

\smallskip
\noindent\emph{The three possible corrections.}
For $C_2$, a second division by 2 would require $16\mid a^2-3b$ and $128\mid a(2a^2-9b)$. For $v_2(a)\ge2$ the first violates primitivity, and for $v_2(a)=0,1$ it forces the latter expression to have valuation $0,3$ respectively. Thus the only possible nontrivial scale is 2. Test
\[
 x=a^2-3b,\qquad y=-a(2a^2-9b)/2
\]
for integrality and \eqref{two}. We derive the successful classes directly.

Since $x^3-y^2=27b^2(a^2-4b)/4$, the first congruence of \eqref{two} requires $256\mid b^2(a^2-4b)$. If $a$ is odd this forces $16\mid b$, and $y\equiv-a^3\bmod4$ then requires $a\equiv1\bmod4$. If $a$ is even and $b$ is odd, write $a=2A$. We need $b\equiv A^2\bmod64$, so $A$ is odd and $y\equiv A^3\bmod4$ requires $A\equiv3\bmod4$.

If both are even, $y$ is even, so \eqref{two} requires $16\mid x$. For $4\mid a$ this contradicts primitivity. Otherwise $a=2A$ with $A$ odd, and $16\mid x$ gives $b\equiv12\bmod16$, whence $y\equiv4\bmod8$, also impossible. Modulo $64$, the first family has $16$ choices for $a$ and four for $b$. In the second, the eight choices $a\equiv6\bmod8$ each determine $b$ since replacing $A$ by $A+32$ preserves $A^2\bmod64$. This gives $16\cdot4+8=72$ pairs.

One can also see sufficiency on the equations. For $a\equiv1\bmod4$ and $16\mid b$, substitute $x=4\xi$, $y=8\eta+4\xi$ and divide by $64$ to get
\[
 \eta^2+\xi\eta=\xi^3+\frac{a-1}{4}\xi^2+\frac b{16}\xi.
\]
In the second family translate $x=z-A$ to get
\[
 y^2=z^3-Az^2+(b-A^2)z-A(b-A^2).
\]
Now $z=4\xi$, $y=8\eta+4\xi$ gives integral coefficients after division by $64$, since $A\equiv3\bmod4$ and $64\mid b-A^2$.

For $C_4$, odd $a$ gives unit $c_4$. Put $a=2A$, $4\nmid b$. Then $x=c_4/16=A^4+4A^2b+b^2$ is never divisible by $16$ (reduce modulo $16$). Also
\[
 c_6/32=-2(A^2-b)^3-18(A^2-b)A^2b-27A^2b^2 .
\]
A division by $2$ requires $y=c_6/64$ to be integral, and by this formula that happens exactly when $Ab$ is even. The criterion \eqref{two} involves only $x\bmod64$ and $y\bmod32$, and these are determined by $(A,b)$ modulo $64$. Among the $2048$ residue pairs $(A,b)$ modulo $64$ with $4\nmid b$ and $Ab$ even, the criterion holds for exactly $128$, namely those with $8\mid A$ and $b\equiv3\bmod4$. Thus the scale is $2$ precisely for $16\mid a$, $b\equiv3\bmod4$. A second division is excluded because $v_2(c_4)=4$ on these classes.

For $C_6$ parameters of opposite parity have odd $c_4$. When both are odd divide them by the unit $b$, so the pair is $(a/b,1)$. Write $t=a/b$, an odd $2$-adic integer. To apply \eqref{two} to $x=c_4(t,1)/16$ and $y=c_6(t,1)/64$ we need $x$ modulo $64$ and $y$ modulo $32$, that is, $c_4(t,1)$ modulo $2^{10}$ and $c_6(t,1)$ modulo $2^{11}$. Both are determined by $t$ modulo $2^{11}=2048$. Among the $1024$ odd residues $t$ modulo $2048$, the pair $(x,y)$ is integral for $512$ and satisfies \eqref{two} for exactly $256$, namely those with $t\equiv7\bmod8$. This is the condition $8\mid a+b$. In this case $v_2(c_4)=4$, excluding a further division. The finite tests are reproduced by \texttt{verify\_models.py}~\cite{Code}.

These criteria agree with the classification of minimal discriminants by Barrios~\cite[Theorem~4.4 and Table~2]{Bar}, once his parameters are translated into ours. We write $(a_0,b_0)$ for his parameters, and $e$ for his squarefree parameter. For $C_6$ our model is his, and his condition for the model to be nonminimal is $v_2(a_0+b_0)\ge3$, as here. For $C_4$ he takes $a_0,b_0$ coprime and writes $a_0=c^2e$ with $e$ squarefree. Scaling his equation by $c$ gives our model with $(a,b)=(ce,b_0e)$, and his condition for a further factor $2$, namely that $v_2(a_0)\ge8$ is even and $b_0e\equiv3\bmod4$, is equivalent to $16\mid a$ and $b\equiv3\bmod4$. For $C_2$ his equation is $y^2=x^3+2a_0x^2+(a_0^2-b_0^2e)x$ with $\gcd(a_0,b_0)$ and $e$ squarefree. The pair $(2a_0,\,a_0^2-b_0^2e)$ is primitive in our sense unless $a_0$ is even and $16\mid a_0^2-b_0^2e$. In that case $v_2(a_0)=v_2(b_0)=1$, our primitive pair is $(a,b)=(a_0/2,\,(a_0^2-b_0^2e)/16)$, and his scale is twice ours. With this dictionary his scale $4$, which occurs for $v_2(b_0^2e-a_0^2)\ge8$ and $a_0\equiv2\bmod8$, is our first family $a\equiv1\bmod4$, $16\mid b$. His scale $2$ with $v_2(b_0)\ge3$ and $a_0\equiv3\bmod4$ is our second family $a\equiv6\bmod8$, $a^2\equiv4b\bmod256$. His two remaining cases of scale $2$ are those in which the factor $2$ only restores primitivity, and they correspond to minimal models here. The reduction types and conductor exponents at the primes of additive reduction in these families were classified by Barrios and Roy~\cite{BR}. We shall not need that classification, because Lemmas~\ref{scale} and~\ref{modulus} provide what the sieve requires in the present normalization.

The following measures refer to $\Z_2^2$ of volume one. The last column gives the proportion among primitive pairs.
\begin{center}\small
\begin{tabular}{@{}lccc@{}}
\toprule
$G$ & $\vol(\cP_2\cap\{u_2=1\})$ & $\vol(\cP_2)$ & $\Pr(u_2=1\mid\cP_2)$\\\midrule
$C_2$ & $72/4096$ & $4032/4096$ & $1/56$\\
$C_3$ & $0$ & $15/16$ & $0$\\
$C_4$ & $1/64$ & $7/8$ & $1/56$\\
$C_6$ & $1/16$ & $3/4$ & $1/12$\\
\bottomrule
\end{tabular}
\end{center}
With Haar probability measure on each $\Z_p^2$, this gives
\begin{equation}\label{masses}
 \prod_p\int_{\cP_p}p^{12u_p/d}\dd a\dd b
 =\frac{17}{8\zeta(6)},\quad\frac1{\zeta(4)},\quad
 \frac9{8\zeta(3)},\quad\frac5{4\zeta(2)}
\end{equation}
in the same order. Indeed the ordinary primitivity product is $1/\zeta(i+j)$, and at 2 the multiplier is one plus the indicated fraction times $2^{12/d}-1$.

\smallskip
\noindent\emph{Full two-torsion.}
The same criterion determines the scale at $2$ exactly for $C_2\times C_2$. We shall use this in Section~\ref{comparison}, and it gives the constant $B_{C_2\times C_2}^+$ in closed form (Section~\ref{ss:numvalues}). For $y^2=x(x-a)(x-b)$ we have
\[
 F=16a^2b^2(a-b)^2,\qquad c_4=16(a^2-ab+b^2),\qquad c_6=32(a+b)(2a-b)(a-2b).
\]
The equation is minimal at every odd prime $p$. Indeed, if one of $a,b$ is a $p$-adic unit, then $c_4$ is a unit at each zero of $ab(a-b)$ modulo $p$. If $p$ divides both, then after division of $a$ and $b$ by $p$ either $c_4$ or $F$ is a unit, so that $v_p(c_4)=2$ or $v_p(F)=6$.

At $2$ primitivity excludes only the pairs with $4\mid a$ and $4\mid b$. The maps
\[
 (a,b)\mapsto(b,a),\qquad(a,b)\mapsto(-b,a-b)
\]
permute and translate the roots $0,a,b$. They preserve the curve, Haar measure and primitivity. Suppose first that $a$ and $b$ are both even, say $a=2a'$ and $b=2b'$ with $a',b'$ not both even. Then $a'^2-a'b'+b'^2$ is odd, so $v_2(c_4)=6$, and a division by $2$ would give $x=c_4/16$ with $v_2(x)=2$. In \eqref{two} the congruence $x^3\equiv y^2\bmod64$ then makes $y$ even, while $16\nmid x$. Neither alternative holds, and the equation is minimal. In the remaining case exactly one of $a$, $b$, $a-b$ is even, and after applying one of the two maps we may assume that it is $a$. Then $v_2(F)=4+2v_2(a)$, so that a division by $2$ requires $16\mid a$. Conversely let $16\mid a$. Then $x=c_4/16$ is odd, the difference $x^3-y^2=1728F/2^{12}$ has valuation $2v_2(a)-2\ge6$, and
\[
 y=\frac{c_6}{64}=\frac{(a+b)(2a-b)(a-2b)}{2}\equiv b^3\equiv b\pmod 4 .
\]
Since $x$ is odd, \eqref{two} holds precisely when $b\equiv3\bmod4$, and no second division is possible. Thus $u_2=1$ exactly on the set $\{16\mid a,\ b\equiv3\bmod4\}$ and on its two images
\[
 \{16\mid b,\ a\equiv3\bmod4\},\qquad\{16\mid a-b,\ a\equiv1\bmod4\},
\]
and $u_2=0$ elsewhere. The three sets are disjoint, since a different pair among the roots $0,a,b$ is $2$-adically closest in each, and each has measure $1/64$. As $\vol(\cP_2)=15/16$, the proportion among primitive pairs is $1/20$, and
\begin{equation}\label{mass22}
 \prod_p\int_{\cP_p}p^{12u_p/3}\dd a\dd b
 =\frac1{\zeta(4)}\Big(1+\frac{2^{4}-1}{20}\Big)=\frac{7}{4\zeta(4)} .
\end{equation}

\section{Discriminant counts with finite area}\label{finite}
We now count parameter pairs of a fixed sign. This section proves Theorem~\ref{thD}, at the level of primitive parameter pairs, for the ten nontrivial groups other than $C_2,C_3,C_4,C_6$. These are the groups for which the region $0<\sigma F\le1$ has finite area. For all of them $k=1$, so that regions are measured with ordinary homogeneous coordinates, although for $C_2\times C_2$ primitivity is still tested with the weights $(2,2)$.

The argument has three steps. Lemma~\ref{grid} is a general count of lattice points in prescribed residue classes inside a weighted box cut out by polynomial inequalities, and it will be used again for the conductor. Lemma~\ref{sector} applies it to the region $0<\sigma F\le Y$. This region is unbounded, so we must first show that its integral points lie in a box of controlled size, and that the area left outside that box is negligible. Section~\ref{ss:restore} then passes from all integral pairs in a residue class to primitive pairs, and from the model discriminant to the minimal one. Primitivity away from $S$ is imposed by the M\"obius inversion \eqref{invert}, and minimality is handled by congruences to a fixed modulus supported on $S$. The outcome is the formula \eqref{finiteconstant} for $B_G^\sigma$. We set up \eqref{invert} for all fourteen groups, since Section~\ref{logs} uses it as well.

\begin{lemma}\label{grid}
For $B\ge1$ let $\cB(B)=\{(a,b)\in\R^2:R(a,b)\le B\}$, the box $|a|\le B$, $|b|\le B^k$. Let $\Omega\subseteq\cB(B)$ be the set of points of $\cB(B)$ satisfying a given finite list of polynomial inequalities in $a$ and $b$, strict or weak, with real coefficients. Let $h\ge1$ be an integer, let $\mathcal A$ be a union of residue classes of $\Z^2$ modulo $h$, and put $\theta=|\mathcal A|/h^2$. Then
\[
 \#\{(a,b)\in\Z^2\cap\Omega:\ (a,b)\bmod h\in\mathcal A\}
 =\theta\vol(\Omega)+O\big(hB^{w-1}+h^2\big),
\]
where $\vol$ is Lebesgue measure and $B^{w-1}=B^k$. The implied constant depends only on the number of inequalities and on a bound for their degrees; it does not depend on $h$, on $\mathcal A$, or on the coefficients.
\end{lemma}
\begin{proof}
Tile the plane by half-open squares of side $h$ with corners on $h\Z^2$. In each coordinate a half-open interval of length $h$ with integral endpoints contains every residue exactly once. Each complete square has exactly $\theta h^2$ such points. The boundary is covered by $O(1)$ isolated points and arcs, each monotone in both coordinates. Each such arc lies in the box, so its length is at most $2B+2B^k$, and the total length is $O(B+B^k)$. The arcs are obtained as follows. Discard the constant polynomials, add the four linear polynomials defining the sides of the box, and let $q_1,\dots,q_m$ be the distinct irreducible factors over $\R$ of the resulting polynomials; their number and degrees are bounded. The boundary of $\Omega$ lies in the union of their zero sets. A factor depending on one variable only contributes at most one horizontal or vertical segment of the box. Let $q$ be a factor depending on both variables. Since $q$ is irreducible and $\partial q/\partial x$, $\partial q/\partial y$ are nonzero polynomials of smaller degree, B\'ezout's theorem bounds the number of common zeros of $q$ with either partial derivative, and with any other factor $q'$, by the product of the degrees. Let $E$ be the finite set of abscissas of all these points; its size is bounded. Over each open interval between consecutive points of $E$, the zero set of $q$ is a union of disjoint graphs of functions of $x$, by the implicit function theorem, and these functions are strictly monotone because $\partial q/\partial x$ does not vanish on them. A vertical line meets the zero set of $q$ in at most $\deg q$ points, so there are at most $\deg q$ such graphs. These graphs, together with the vertical segments of the box above the points of $E$ and the segments contributed by the factors in one variable, cover the boundary, and their number is bounded in terms of the number and degrees of the polynomials alone. A monotone arc meets $O(1+\text{length}/h)$ squares, counting also squares incident to a grid line on the arc. Each boundary square costs $O(h^2)$. There are $O(1+(B+B^k)/h)$ such squares. Multiplication by $h^2$ gives the stated error since $k=w-1\ge1$. In particular the bound does not depend on how many residue classes occur in the union.
\end{proof}

We turn to the region $0<\sigma F\le Y$. Two estimates are needed before Lemma~\ref{grid} can be applied: one places all the integral points in a box, and the other bounds the real area left outside it. The degree $r$ of an irreducible factor of multiplicity $m'$ enters the first estimate, whereas only the multiplicity of a real root enters the second. The criterion of Section~\ref{logsec}, that every real branch have multiplicity less than $d$, concerns only the area. For the integral points we use the stronger information on $rm'/D_0$ in the column $M_F$ of Section~\ref{geometry}.

\begin{lemma}\label{sector}
Let $G$ be one of the ten nontrivial groups other than $C_2,C_3,C_4,C_6$, so that $k=1$, and let $F$ be its discriminant form, of degree $D_0$. Let $h\ge1$, let $\mathbf c$ be a residue class of $\Z^2$ modulo $h$, and let $\sigma=\pm1$. For $Y\ge1$ put $T=Y^{1/D_0}$. Then
\[
 \#\{(a,b)\in\Z^2:\ (a,b)\equiv\mathbf c\bmod h,\ 0<\sigma F(a,b)\le Y\}
 =h^{-2} V_F^\sigma T^2+O_{G,h}(T^{12/7}),
\]
where $V_F^\sigma=\vol\{(x,y)\in\R^2:0<\sigma F(x,y)\le1\}$ is finite. Since $12/7<2$, the error term is smaller than the main term by a power of $T$.
\end{lemma}
\begin{proof}
The largest value of $r m'/D_0$ in these rows is $5/12$, attained for $C_5$; for $C_2\times C_2$ the value is $1/3$. On $B<R\le2B$, $B$ a sufficiently large multiple of $T$, a pair lies near one of finitely many real projective zeros. If the corresponding irreducible factor has degree $r$ and multiplicity $m'$, all other factors have their full order of magnitude. Write $F=\Phi^{m'}\Psi$ with $\deg\Phi=r$ for this factor. On the part of the shell in question, $|\Psi|\asymp B^{D_0-rm'}$. At an integral point with $F\ne0$, $|\Phi|\ge1$. Consequently
\[
 B^{D_0-rm'}\ll Y=T^{D_0},\qquad
 B\ll T^{1/(1-rm'/D_0)}\le T^{12/7}.
\]
This confines the integral points to a box of radius $CT^{12/7}$.

For the area, write $\theta$ for a local angular coordinate relative to the zero. The root of $\Phi$ is simple, so $|\Phi|\asymp B^r|\theta|$ close to that direction. The bound $|F|\le Y$ forces $|\theta|\ll (T/B)^{D_0/m'}$. Since $D_0/m'\ge12/5$, each such sector has area $O(B^2(T/B)^{12/5})$. The area beyond the box is consequently
\[
 \ll \sum_{B\ \mathrm{dyadic},\,B\gg T^{12/7}} B^2(T/B)^{12/5}
 \ll T^{12/7}.
\]
In the last estimate the first shell dominates, since $T^{12/5}(T^{12/7})^{-2/5}=T^{12/7}$. This proves finiteness and permits use of Lemma~\ref{grid} on the box. The discrepancy there is $O_h(T^{12/7})$, and the full real region has area $T^2 V_F^\sigma$ by homogeneity.
\end{proof}

\subsection{Restoring minimality and primitivity}\label{ss:restore}
For any row, choose a fixed integer $h$ supported on $S$ and divisible by all primes of $S$, with sufficiently large powers to determine primitivity and the scale at those primes by Lemma~\ref{modulus}. Let $\mathcal C$ be the set of allowed pairs modulo $h$ and put $U_{\mathbf c}=\prod_{p\in S}p^{u_p}$ there. The scale is invariant under $(a,b)\mapsto(n^ia,n^jb)$ for $(n,h)=1$. Indeed this changes the model by a unit scaling locally, with invariant weights $(4,6)$ in \eqref{special} and $(4D_0/12,6D_0/12)$ in \eqref{binary}.

To impose primitivity away from $S$, use the identity
\[
 \ind_{\text{primitive outside }S}(a,b)=
 \sum_{\substack{n^i\mid a,\ n^j\mid b\\(n,h)=1}}\mu(n).
\]
If $(a,b)=(n^ia',n^jb')$ then $F(a,b)=n^{iD_0}F(a',b')$. Multiplication by these powers of $n$ permutes the classes in $\mathcal C$ and preserves their values of $U_{\mathbf c}$. We may therefore index the sum by the residue class of $(a',b')$.

Let $L_{\mathbf c}^\sigma(Y)$ count all integral pairs in class $\mathbf c$ satisfying $0<\sigma F\le Y$. M\"obius inversion outside $S$ gives the primitive marked parameter count
\begin{equation}\label{invert}
 \sum_{\substack{n\ge1\\(n,h)=1}}\mu(n)
 \sum_{\mathbf c\in\mathcal C}
 L_{\mathbf c}^\sigma(X U_{\mathbf c}^{12} n^{-iD_0}).
\end{equation}
The inner variable is the divided pair. The sum is finite since $|F|\ge1$. This convention avoids any dependence of the residue classes on $n$.

For the rows of Lemma~\ref{sector}, $w=2$ and $2/D_0=1/d$. The sum of the errors in \eqref{invert} is
\[
 \ll X^{12/(7D_0)}\sum_{n\ge1} n^{-12i/7}\ll X^{12/(7D_0)}.
\]
The main term for a fixed $\mathbf c$ has weight $U_{\mathbf c}^{12/d}/h^2$ times $V_F^\sigma X^{1/d}$ and the sum of $\mu(n)n^{-2i}$ over $(n,h)=1$. Extending the latter beyond $(XU_{\mathbf c}^{12})^{1/(iD_0)}$ costs $O(X^{1/(iD_0)})$ in the count. Since $2i=i+j$ here, its Euler factors are the primitivity densities outside $S$. At the remaining primes the Chinese remainder theorem gives
\[
 \frac1{h^2}\sum_{\mathbf c\in\mathcal C}U_{\mathbf c}^{12/d}
 =\prod_{p\in S}\int_{\cP_p}p^{12u_p/d}\dd a\dd b ,
\]
where $\Z_p^2$ has Haar measure one. Thus the integrals already include the proportion of primitive pairs. For an exact group, after the removal of overgroups justified in Section~\ref{finish}, the coefficient is
\begin{equation}\label{finiteconstant}
 B_G^\sigma=\frac{V_F^\sigma}{m_G}
 \prod_p\int_{\cP_p}p^{12u_p/d}\dd a\dd b .
\end{equation}
The error before removing overgroups is $O(X^{12/(7D_0)})$, saving at least $2/(7\cdot48)>1/200$ in the exponent.

\section{Four harmonic sums}\label{logs}
For $C_2$, $C_3$, $C_4$ and $C_6$ the region $0<\sigma F\le1$ has infinite area for at least one sign, and Lemma~\ref{sector} is no longer available. In this section we replace it by Proposition~\ref{harmonic}, a two-term asymptotic formula for the number $L_{\mathbf c}^\sigma(Y)$ of integral pairs in a residue class $\mathbf c$ with $0<\sigma F\le Y$. The method is to cut the region by the lines $b=\pm n$ and to sum the lengths of the sections. Section~\ref{realsections} studies these lengths as a function $\ell_{\sigma,\tau}$ of the rescaled height. It isolates a singular part $\lambda_{\sigma,\tau}/v$ and shows that the remainder is integrable and of bounded variation. Section~\ref{ss:progressions} proves the proposition. The singular part, summed over $n$ in a progression, is a harmonic sum and produces the logarithm, while the remainder gives a Riemann sum. The same subsection bounds the number of lattice points with $|b|$ large, which the lengths alone do not control. Section~\ref{bothconst} inserts the proposition into the M\"obius inversion \eqref{invert}, derives the formulas \eqref{logconstant} and \eqref{second} for $A_G^\sigma$ and $B_G^\sigma$, and evaluates the closed forms \eqref{negative}.

We begin with the simplest case, which shows where the logarithm comes from. Take $C_3$, positive discriminant, $Y=T^{12}$ and $b=n>0$. The section $0<n^3(a^3-27n)\le Y$ is the interval
\[
                  3n^{1/3}<a\le(27n+T^{12}/n^3)^{1/3}.
\]
Its length is $T^4/n+O(n^{1/3})$ uniformly for $1\le n\le T^3$, by subadditivity of the cube root. The errors sum to $O(T^4)$, and rounding costs $O(T^3)$. The harmonic sum contributes $3T^4\log T$. Simultaneous negation gives the same contribution for $b<0$, hence a logarithmic term $\tfrac12Y^{1/3}\log Y$ before primitivity and division by $m_G$. The estimates below show that $|b|>T^3$ contributes only $O(T^4)$.

To determine the coefficient of $Y^{1/d}$ as well, we must retain the discrepancy between each section length and its harmonic approximation. We do this for each sign in a fixed progression, so that the sieve \eqref{invert} can account for minimization at $2$.

\subsection{Real sections}\label{realsections}
Write $\vol_1$ for Lebesgue measure on $\R$. For $\tau=\pm1$ define
\[
 \ell_{\sigma,\tau}(v)=\vol_1\{x\in\R:0<\sigma F(x,\tau v)\le1\}
 \qquad(v>0).
\]
Let $c=16$ for $C_2$ and $c=1$ otherwise. Put
\[
 \lambda_{\sigma,\tau}=
 \begin{cases}
 1 &G=C_3,\\
 2c^{-1/d}&G=C_2,C_4,C_6,\ \sigma=+1,\\
 0&\text{otherwise},
 \end{cases}\qquad
 I_{\sigma,\tau}=\int_0^\infty
 \left(\ell_{\sigma,\tau}(v)-\lambda_{\sigma,\tau}\frac{\ind_{v\le1}}v\right)\dd v .
\]
The coefficient $\lambda_{\sigma,\tau}$ counts the unbounded ends allowed by the sign, each with weight $c^{-1/d}$. This explains why the order-three family behaves differently. The leading term in $a$ has odd degree there, so each sign selects one end. For the other three families the leading term has even degree and positive coefficient, so both ends contribute to the positive sign.

The lengths are unchanged by removing isolated zeros. To see that the regularized length is integrable and of bounded variation, put $x=v^{1/k}t$ and $J_\tau(t)=F(t,\tau)$. This is a degree $d$ polynomial of leading coefficient of absolute value $c$. In fact
\[
 F(v^{1/k}t,\tau v)=v^{D_0/k}J_\tau(t),\qquad
 \ell_{\sigma,\tau}(v)=v^{1/k}
 \vol_1\{t:0<\sigma J_\tau(t)\le v^{-D_0/k}\}.
\] At small $v$, each allowed infinite end has endpoint of magnitude $c^{-1/d}v^{-w/k}+O(1)$. The bounded intervals contribute $O(1)$ in the $t$-coordinate. Hence
\[
 \ell_{\sigma,\tau}(v)=\lambda_{\sigma,\tau}/v+O(v^{1/k}) .
\]
Here the power $-1$ is $1/k-w/k$. This is the singular part we subtract in the definition of $I_{\sigma,\tau}$.

For large $v$ the real root multiplicities of $J_\tau$ are bounded by $1,1,2,3$ respectively for $C_2,C_3,C_4,C_6$. A root of multiplicity $m'$ contributes $O(v^{1/k-D_0/(km')})$, giving the four bounds $O(v^{-5/2})$, $O(v^{-11/3})$, $O(v^{-5/2})$ and $O(v^{-3})$. 

It remains to show that the regularized length $g(v)=\ell_{\sigma,\tau}(v)-\lambda_{\sigma,\tau}\ind_{v\le1}/v$ has bounded variation on $(0,\infty)$. Put $\mathcal L(y)=\vol_1\{t:0<\sigma J_\tau(t)\le y\}$, a nondecreasing function of $y>0$, so that $\ell_{\sigma,\tau}(v)=v^{1/k}\mathcal L(v^{-D_0/k})$. We treat three ranges of $v$.

On a compact interval $[v_0,v_1]\subset(0,\infty)$ the function $\ell_{\sigma,\tau}$ is the product of the increasing function $v^{1/k}$ and the nonincreasing function $\mathcal L(v^{-D_0/k})$, both bounded there, and a product of two bounded monotone functions has bounded variation. The jump of $g$ at $v=1$ adds $\lambda_{\sigma,\tau}$ to the variation.

For large $v$, the same remark on an interval $[V,2V]$ bounds the variation of $\ell_{\sigma,\tau}$ there by $2(2V)^{1/k}\mathcal L(V^{-D_0/k})\ll\ell_{\sigma,\tau}(V)\ll V^{-5/2}$, by the bounds just proved. The sum over $V=2^{m}$, $m\ge0$, converges.

For small $v$, put $y=v^{-D_0/k}$, which is large. Choose $R_0>0$ such that $[-R_0,R_0]$ contains all real zeros of $J_\tau$ and of its derivative. For $y$ larger than the maximum of $|J_\tau|$ on this interval, the set $\{0<\sigma J_\tau\le y\}$ consists of the part of $\{\sigma J_\tau>0\}$ in $[-R_0,R_0]$ and, on each allowed infinite end $e$, of the interval between $\pm R_0$ and the unique point $t_e(y)$ of that end at which $\sigma J_\tau=y$. Hence $\mathcal L(y)=\sum_e|t_e(y)|+C$ with a constant $C$ independent of $y$. In the coordinate $s=1/t$ the equation $|J_\tau(t)|=y$ reads $y^{-1/d}=c^{-1/d}|s|\,(1+c_1s+\cdots+c_ds^d)^{-1/d}$. The right-hand side is analytic in $s$ near $0$, with nonzero derivative at $s=0$. By the inverse function theorem $s$ is an analytic function of $y^{-1/d}$ near $0$, and therefore $|t_e(y)|=c^{-1/d}y^{1/d}\phi_e(y^{-1/d})$ with $\phi_e$ analytic near $0$ and $\phi_e(0)=1$. Since $y^{1/d}=v^{-w/k}$ and $v^{1/k}\,v^{-w/k}=v^{-1}$, we obtain for small $v$
\[
 g(v)=\frac{c^{-1/d}}{v}\sum_e\big(\phi_e(v^{w/k})-1\big)+Cv^{1/k}.
\]
This is a continuously differentiable function of $v$ whose derivative is $O(v^{1/k-1})$, which is integrable at $0$. Hence $g$ has bounded variation near $0$ as well. The same formula gives again $\ell_{\sigma,\tau}(v)=\lambda_{\sigma,\tau}/v+O(v^{1/k})$.

\subsection{Summing in progressions}\label{ss:progressions}
For $\mathbf c=(c_1,c_2)\bmod h$ let $r_\tau$ be the representative of $\tau c_2\bmod h$ in $\{1,\ldots,h\}$. Let $\psi=\Gamma'/\Gamma$ and put
\begin{equation}\label{progress}
\begin{aligned}
 a_\sigma&=\frac{k}{D_0}\sum_\tau\lambda_{\sigma,\tau},\\
 b_{\sigma,\mathbf c}&=\sum_{\tau=\pm1}
 \left(I_{\sigma,\tau}-\lambda_{\sigma,\tau}\big(\log h+\psi(r_\tau/h)\big)\right).
\end{aligned}
\end{equation}
\begin{proposition}\label{harmonic}
For $Y\ge1$, put $T=Y^{1/D_0}$. With $a_\sigma$ and $b_{\sigma,\mathbf c}$ as in \eqref{progress}, we have
\[
 L_{\mathbf c}^\sigma(Y)=\frac{Y^{1/d}}{h^2}
 \big(a_\sigma\log Y+b_{\sigma,\mathbf c}\big)+O_h(T^{w-1/4}).
\]
\end{proposition}
\begin{proof}
\emph{Replacing lattice counts by lengths.}
Writing $b=\tau n$ with $n>0$ and substituting $a=Tx$ gives
\[
  0<\sigma F(a,b)\le Y
  \quad\Longleftrightarrow\quad
  0<\sigma F(x,\tau n/T^k)\le1.
\]
Thus the total length in $a$ is $T\ell_{\sigma,\tau}(n/T^k)$. We need a cutoff beyond $T^k$ so that the omitted lengths have a power saving, but below $T^{k+1}$ so that the accumulated rounding errors also have a power saving. We take $B_0=T^{k+1/4}$ and check separately that the actual lattice points beyond this cutoff satisfy the required bound. For $0<|b|\le B_0$, count $a\equiv c_1\bmod h$ by length divided by $h$. Each section has a bounded number of intervals, so the total rounding cost is $O(T^{k+1/4})$. In the four cases $b=0$ is singular.

\emph{The tail of the lengths.}
All four bounds for large $v$ are $O(v^{-5/2})$ or better. Hence
\[
 T\sum_{n>B_0}\ell_{\sigma,\tau}(n/T^k)
 \ll T^{1+5k/2}B_0^{-3/2}=T^{w-3/8}.
\]
We can therefore extend the length sum to infinity. We still need to bound the actual integer points with $|b|>B_0$, since the $O(1)$ rounding errors on infinitely many sections cannot be summed.

\emph{The tail of the integer points.}
Consider $B<|b|\le2B$ with $B\ge B_0$, first for sufficiently large $T$. The useful observation is that there are at most $2Z$ nonzero integers of absolute value at most $Z$, even for $Z<1$.
\begin{itemize}
\item For $C_2,C_3$ the discriminant bound gives
\[
       0<|a^k-\beta b|\ll Y/B^d,\qquad
       (k,\beta)=(2,4)\ \text{or}\ (3,27).
\]
Since $Y/B^{d+1}=o(1)$ in these two cases, $|a|\asymp B^{1/k}$. For each $a$ the nonzero difference determines $b$, giving $O(YB^{1/k-d})$ pairs in the block.
\item For $C_4$ use $F=a^2b^4(a^2+16b)$. If $a^2\asymp B$ then
$0<|a^2+16b|\ll Y/B^5$, yielding $O(YB^{-9/2})$ pairs by first choosing $a$. If $a^2$ is smaller than a sufficiently small multiple of $B$, then $|a^2+16b|\asymp B$. Hence $0<|a|\ll Y^{1/2}B^{-5/2}$, yielding $O(Y^{1/2}B^{-3/2})$ pairs by first choosing $b$. When $a^2$ exceeds a sufficiently large multiple of $B$, the bound $|F|\le Y$ is impossible since $B^6\gg YT^{3/2}$.
\item For $C_6$ the inequality becomes
\[
 0<|(a/b)^2(a/b+1)^3(a/b+9)|\le(T/B)^{12}.
\]
The ratio $a/b$ must lie near $0,-1$ or $-9$, of multiplicity $m'=2,3,1$ respectively. For each $b$ the corresponding nonzero integral linear factor has magnitude $O(B(T/B)^{12/m'})$. The whole block contributes $O(B^2(T/B)^4)$.
\end{itemize}
All the powers of $B$ in these estimates are negative. Substituting $B=B_0$ therefore bounds the dyadic sums up to constant factors. For instance, the two $C_4$ estimates give $T^{15/8}$ and $T^{21/8}$, both smaller than $T^{3-1/4}$. The other rows likewise give $O(T^{w-1/4})$. Bounded $T$ is absorbed by increasing the implied constant.

\emph{Evaluation of the sum.}
The resulting expression is
\[
 \frac{T}{h}\sum_{\tau=\pm1}\sum_{\substack{n\ge1\\n\equiv r_\tau\bmod h}}
 \ell_{\sigma,\tau}(n/T^k)+O_h(T^{w-1/4}).
\]
Denote the integrand defining $I_{\sigma,\tau}$ by $g$. The sample points $(r_\tau+jh)/T^k$, $j\ge0$, occur once in each successive interval of length $h/T^k$, taking intervals open on the left. On each such interval the difference between the sampled value and the mean of $g$ is bounded by the variation there. Summing gives
\[
 \sum_{j\ge0}g\big((r_\tau+jh)/T^k\big)
 =\frac{T^k}{h}I_{\sigma,\tau}+O(1).
\] For the subtracted length use
\[
 \sum_{\substack{1\le n\le Z\\n\equiv r\bmod h}}\frac1n
 =\frac{\log Z-\log h-\psi(r/h)}h+O_h(Z^{-1})
 \quad(1\le r\le h).
\]
Indeed, for $N_0$ terms on the left the exact answer is
$h^{-1}(\psi(N_0+r/h)-\psi(r/h))$. Now use $\psi(x)=\log x+O(1/x)$ at infinity. With $Z=T^k$, the singular part thus contributes
\[
 \frac{T^{k+1}}{h^2}\lambda_{\sigma,\tau}
       \big(k\log T-\log h-\psi(r_\tau/h)\big)+O_h(T)
\]
for each $\tau$. Combining both parts and using $T^{k+1}=Y^{1/d}$ and $\log T=(\log Y)/D_0$ proves the proposition.
\end{proof}

\subsection{Both coefficients}\label{bothconst}
Define $Z_h(s)=\prod_{p\nmid h}(1-p^{-s})$ for $s>1$ and put $s_0=i+j=iw$. In \eqref{invert} the argument $Y=XU_{\mathbf c}^{12}n^{-iD_0}$ satisfies
\[
 Y^{1/d}=X^{1/d}U_{\mathbf c}^{12/d}n^{-s_0},\qquad
 \log Y=\log X+12\log U_{\mathbf c}-iD_0\log n .
\]
The last two terms both contribute to the coefficient of $X^{1/d}$. In particular we must keep the change in the logarithm under minimization. By Proposition~\ref{harmonic}, the main term of $L_{\mathbf c}^\sigma(XU_{\mathbf c}^{12}n^{-iD_0})$ is
\[
 \frac{X^{1/d}\,U_{\mathbf c}^{12/d}}{h^2\,n^{s_0}}
 \Big(a_\sigma\log X+12a_\sigma\log U_{\mathbf c}-iD_0\,a_\sigma\log n+b_{\sigma,\mathbf c}\Big).
\]
We multiply by $\mu(n)$ and sum over the integers $n$ coprime to $h$, using
\[
 \sum_{(n,h)=1}\frac{\mu(n)}{n^{s}}=Z_h(s),\qquad
 \sum_{(n,h)=1}\frac{\mu(n)\log n}{n^{s}}=-Z_h'(s)\qquad(s>1).
\]
The coefficient of $X^{1/d}\log X$ in \eqref{invert} is therefore $a_\sigma Z_h(s_0)\,h^{-2}\sum_{\mathbf c\in\mathcal C}U_{\mathbf c}^{12/d}$. Here $Z_h(s_0)=\prod_{p\notin S}(1-p^{-i-j})$ is the product of the primitivity densities outside $S$, and $h^{-2}\sum_{\mathbf c}U_{\mathbf c}^{12/d}$ is the product of the local integrals at the primes of $S$, as in Section~\ref{ss:restore}. The coefficient of $X^{1/d}$ collects the remaining three terms, and the term in $\log n$ contributes $+iD_0a_\sigma Z_h'(s_0)$. After division by $m_G$ we find
\begin{align}
 A_G^\sigma&=\frac{a_\sigma}{m_G}\prod_p\int_{\cP_p}p^{12u_p/d}\dd a\dd b,\label{logconstant}\\
 B_G^\sigma&=\frac1{m_Gh^2}\sum_{\mathbf c\in\mathcal C} U_{\mathbf c}^{12/d}
 \left[Z_h(s_0)\big(b_{\sigma,\mathbf c}+12a_\sigma\log U_{\mathbf c}\big)
 +iD_0 a_\sigma Z_h'(s_0)\right].\label{second}
\end{align}
Truncating the main sums at $n\ll X^{1/(iD_0)}$ costs $O(X^{1/(iD_0)}\log(2X))$ on extension to infinity. The errors sum absolutely since $i(w-1/4)>1$. The saving $1/(4D_0)$ is at least $1/48$ here. Equations \eqref{masses} and \eqref{logconstant} give the logarithmic coefficients of Theorem~\ref{thD}. For example, in the $C_3$ family we have $k=3$, $D_0=12$, $\lambda_{\sigma,+}=\lambda_{\sigma,-}=1$ and $m_G=2$. Thus each sign contributes
\[
 A_{C_3}^\sigma=\frac{1}{2}\frac{3}{12}(1+1)\frac1{\zeta(4)}
                =\frac1{4\zeta(4)}.
\]

Here we may take $h=1$ in \eqref{invert} by imposing primitivity at all primes through the M\"obius sum, since this model is already minimal at every prime on primitive pairs. Thus $r_\tau=1$, $\psi(1)=-\gamma$ with $\gamma$ Euler's constant, $Z_1=1/\zeta$ and $U_{\mathbf c}=1$. By \eqref{progress}, $a_\sigma=\tfrac{3}{12}(1+1)=\tfrac12$ and $b_{\sigma,\mathbf c}=I_{\sigma,+}+I_{\sigma,-}+2\gamma$, while $s_0=4$, $iD_0=12$ and $Z_1'(4)=-\zeta'(4)/\zeta(4)^2$. Substituting in \eqref{second} gives
\[
 B_{C_3}^\sigma
 =\frac{I_{\sigma,+}+I_{\sigma,-}+2\gamma}{2\zeta(4)}
   -\frac{3\zeta'(4)}{\zeta(4)^2}.
\]
Thus only the regularized real lengths distinguish the two constant terms.
For $C_2$ the leading coefficient for the positive sign instead contains the factor $17/8$ from minimization at $2$. In \eqref{second} one may use just powers of 2 for $h$ in these rows since all odd primes are minimal.

For numerical evaluation one may integrate in the direction variable. Put $H_\tau=\sigma J_\tau$ and $\lambda=\lambda_{\sigma,\tau}$. Changing the order of integration over $v\ge\varepsilon$ gives
\[
 I_{\sigma,\tau}=\lim_{\varepsilon\downarrow0}
 \left[\frac{k}{w}\int_{H_\tau>0}
 (H_\tau(t)^{-1/d}-\varepsilon^{w/k})_+\dd t
 -\lambda\log(1/\varepsilon)\right],
 \qquad x_+=\max(x,0).
\]
For an allowed end, subtract $c^{-1/d}/|t|$ beyond $|t|=R_0$ containing all roots. The missing constant inside the factor $k/w$ is
$c^{-1/d}(\log(c^{-1/d})-\log R_0-1)$ per such end, by the endpoint estimate above. This gives the convergent integrals used for Table~\ref{nums}.

For the negative signs in \eqref{negative}, both $\lambda_{-,\tau}$ vanish, so Fubini's theorem identifies the integrated section lengths with $V_F^-$. Thus \eqref{second} reduces to \eqref{finiteconstant}, as it does for $C_6$ with negative sign. For $C_2$ put $a=2\sqrt b\,t$ with $b>0$ and $|t|<1$. For $C_4$ put $b=-v$ and $a=4\sqrt v\,t$ with $v>0$ and $0<|t|<1$. The bounds are $64b^3(1-t^2)\le1$ and $256v^6t^2(1-t^2)\le1$, respectively. Integrating first in $b$ or $v$ gives
\[
 V_{F_2}^-=\frac16\int_{-1}^1\frac{\dd t}{\sqrt{1-t^2}}=\frac\pi6,
 \qquad
 V_{F_4}^-=\frac23\int_{-1}^1\frac{\dd t}{|t|^{1/2}(1-t^2)^{1/4}}
 =\frac23\mathrm B(1/4,3/4)=\frac{2\pi\sqrt2}{3}.
\]
Here $\mathrm B$ is Euler's beta function. Multiplying by the factors in \eqref{masses} and dividing by $m_G$ gives \eqref{negative}.

\section{The local conductor quotient and its distribution}\label{sieve}
We turn to the conductor. For a primitive pair, $N_E$ differs from $|P(a,b)|$ by a quotient which is unbounded, since a prime can divide the integer $P(a,b)$ to a high power while contributing only $p$ or $p^2$ to the conductor. This section collects the estimates that control this quotient. In Section~\ref{ss:quotient} we define an auxiliary integer $q$ which records, at each prime, both the excess of $v_p(P)$ over the conductor exponent and any failure of primitivity. We derive from it the candidate \eqref{condconst} for the leading constant, and we prove in Lemma~\ref{rho} that the density of pairs with $p^h\mid q$ decays like $p^{-h-1}$ outside $S$. Densities say nothing about a single prime that is large compared with the box, so in Section~\ref{ss:squares} we bound directly the number of pairs at which $P$ is divisible by the square of a large prime (Lemma~\ref{squares}). Section~\ref{ss:realtails} bounds the area of the region $|P|\le Y$ outside a box, which is needed because this region is unbounded.

The arguments of this section are unconditional. The height moment will enter only in Section~\ref{heightcut}, to restrict the range of parameters.

\subsection{The quotient to be sieved}\label{ss:quotient}
Recall the difference between a polynomial and its values. Although $P$ has no repeated irreducible factor, the integer $P(a,b)$ can be divisible by a high power of a prime. For instance take $P_3=b(a^3-27b)$, with $p\notin S$, $p\nmid a$ and $v_p(b)=t\ge1$. Then
\[
 v_p(F_3)=3t,\qquad v_p(P_3)=t,\qquad f_p=1.
\]
Passing from $F_3$ to $P_3$ removes the fixed multiplicity three. We still have to account for the excess $t-1$ at $p$.

For primitive pairs set
\[
 q_p=v_p(P)-f_p,\qquad \frac{|P|}{N_E}=\prod_p p^{q_p}.
\]
Negative $q_p$ can occur at primes of $S$. Put $\alpha=w/L=6/(6+d)$. To see the weight carried by each local quotient, suppose temporarily that $|P|/N_E$ has a fixed value $z$. The condition on the conductor becomes $|P|\le Xz$. Dilation by $(Xz)^{1/L}$ in the weighted coordinates multiplies area by $X^\alpha z^\alpha$. This leads to the candidate constant
\begin{equation}\label{condconst}
 C_G^\sigma=\frac{V_P^\sigma}{m_G}\prod_p
 \int_{\cP_p}p^{\alpha q_p}\dd a\dd b,\quad
 V_P^\sigma=\vol\{(a,b)\in\R^2:\sigma F>0,\ |P|\le1\}.
\end{equation}
Notice that $F$ determines the sign even when $P$ is of odd degree. The integral is over $\cP_p$ with the original Haar measure, and consequently includes the density of primitivity.

Why can we not impose primitivity as in \eqref{invert}? Dividing the parameters by $n^i,n^j$ divides the model discriminant by $n^{iD_0}$. The new pair represents the same curve, so its conductor is unchanged. The conductor inequality gives no smaller bound after division. Both $|P|$ and $|P|/N_E$ drop by a factor $n^{iL}$.

We therefore keep the original pairs. We impose primitivity at $S$ from the start and record each failure outside $S$ in an auxiliary integer $q$. Its exponents $e_p$ extend the sieve to this larger set. At $S$ we retain the whole valuation of $P$ to avoid negative exponents,
\begin{equation}\label{edef}
 q=\prod_p p^{e_p},\qquad
 e_p=\begin{cases}
 v_p(P)&p\in S,\\
 v_p(P)-f_p&p\notin S,\ (a,b)\in\cP_p,\\
 1&p\notin S,\ (a,b)\notin\cP_p .
 \end{cases}
\end{equation}
In the second line $f_p$ is the local rule in Lemma~\ref{scale}. The missing conductor factors at $S$ are collected in $D_S=\prod_{p\in S}p^{f_p}$. It takes only finitely many values, determined by fixed congruences on these pairs. The identity $N_E=D_S|P|/q$ is used only on globally primitive pairs. For such pairs the definition gives
\[
 \frac q{D_S}=
 \prod_{p\in S}p^{v_p(P)-f_p}
 \prod_{p\notin S}p^{v_p(P)-f_p}=\frac{|P|}{N_E}.
\]
On the other hand, for a pair failing primitivity at $p\notin S$, the last line of \eqref{edef} guarantees $p\mid q$. Testing primitivity just at the prime divisors of $q$ therefore detects every outstanding failure. For every pair under consideration,
\begin{equation}\label{div}
 q\mid |P|,\qquad p\notin S,\ e_p>0\ \Longrightarrow\ p^2\mid P .
\end{equation}
Indeed a failure at $p$ forces both parameters divisible by $p$, which makes the reduced polynomial divisible by $p^2$ in every model. The singular locus may be ignored for Haar densities and is always omitted from integer counts.

For example, return to the $C_3$ model and fix $p\notin S$. If $a$ is a unit and $v_p(b)=2$, then $v_p(P)=2$ and $f_p=1$, so $e_p=1$. If instead $p\mid a$ and $p^3\mid b$, the pair fails the primitive test at $p$ and we again set $e_p=1$. Thus $p\mid q$ in both cases, and it is the test for primitivity at $p$ that distinguishes them.

\begin{lemma}[Local tail]\label{rho}
For $p\in S$ take the measure on $\cP_p$ and otherwise on $\Z_p^2$, always with $\Z_p^2$ of volume one. For $h\ge1$ set $\rho(p^h)=\vol\{e_p\ge h\}$ in the specified domain, and extend multiplicatively with $\rho(1)=1$. Then
\[
 \rho(p^h)\ll_G p^{-h-1}\ (p\notin S),\qquad
 \rho(p^h)\ll_{G,p}p^{-h}\ (p\in S).
\]
In particular, writing $\tau(n)$ for the divisor function, for every $0<s<1$ one has
\begin{equation}\label{summ}
 \sum_{n\ge1}\tau(n)n^s\rho(n)<\infty .
\end{equation}
\end{lemma}
\begin{proof}
\emph{Good primes with a unit coordinate, and nonprimitive pairs.}
At $p\notin S$ the nonprimitive branch contributes at most $p^{-i-j}$ for $h=1$ and zero otherwise. If at least one coordinate is a unit, a zero of $P$ is simple modulo $p$. For the binary forms this follows from the two affine charts, and for \eqref{special} it follows by inspection of $P$. There are $O(p)$ zeros over $\mathbb F_p$. By Hensel's lemma, a solution of $P\equiv0\bmod p^m$ at which a partial derivative of $P$ is a $p$-adic unit has exactly $p$ lifts to solutions modulo $p^{m+1}$, among the $p^2$ lifts of the pair. We refer to this as \emph{simple lifting}. It follows that the pairs which reduce to a given simple zero modulo $p$ and satisfy $v_p(P)\ge m$ have measure $p^{-2}\cdot p^{-(m-1)}=p^{-m-1}$. Since $e_p\ge h$ here requires $v_p(P)\ge h+1$, each of the $O(p)$ zeros contributes $p^{-h-2}$, and the measure is $O(p^{-h-1})$.

\emph{Good primes dividing both coordinates of a primitive pair.}
Here put $r=v_p(a)\ge1$ and $t=v_p(b)\ge1$. Lemma~\ref{scale} gives $f_p=2$, so that $e_p=v_p(P)-2$. The entries of the following table come from the factorizations of $P$ and from primitivity, which bounds $r$ or $t$. For $C_2$, with weights $(2,4)$, $P=b(a^2-4b)$ and $e_p=t+v_p(a^2-4b)-2$. Away from $2r=t$ the valuation of the second factor is simply $\min(2r,t)$. Primitivity excludes $r\ge2$ together with $t\ge4$, so the equality $2r=t$ forces $r=1$, $t=2$, and in that case the second factor may have arbitrarily large valuation, which we denote by $\nu$. If $r=1$, then $v_p(a^2-4b)$ is $1$, $\nu$ or $2$ according as $t=1$, $t=2$ or $t>2$, so $e_p$ is $0$, $\nu$ or $t$. If $r\ge2$, then $t\le3<2r$, so $v_p(a^2-4b)=t$ and $e_p=2t-2$. For $C_3$, with weights $(1,3)$, $P=b(a^3-27b)$ and primitivity gives $t\le2<3r$, so $v_p(P)=2t$ and $e_p=2t-2$. For $C_4$, with weights $(1,2)$, $P=ab(a^2+16b)$ and primitivity gives $t=1<2r$, so $v_p(P)=r+2$ and $e_p=r$. For $C_2\times C_2$, with weights $(2,2)$, $P=ab(a-b)$ and primitivity gives $\min(r,t)=1$; writing $(a,b)=p(a',b')$, we have $v_p(P)=3+v_p(a'b'(a'-b'))$. The possibilities, up to null sets, are
\begin{center}\small
\begin{tabular}{@{}lll@{}}
\toprule
model&valuations&$e_p$\\\midrule
$C_2$&$r=1,\ t=1$&$0$\\
&$r=1,\ t=2$&$\nu$\\
&$r=1,\ t>2$&$t$\\
&$r\ge2,\ 1\le t\le3$&$2t-2$\\
$C_3$&$1\le t\le2$&$2t-2$\\
$C_4$&$t=1$&$r$\\
$C_2\times C_2$&$\min(r,t)=1$&$1+v_p(a'b'(a'-b'))$, $(a',b')=(a,b)/p$\\
\bottomrule
\end{tabular}
\end{center}
For $r=1,t=2$ in the first model, the condition $\nu\ge h$ fixes one residue of $b\bmod p^h$ for each $a\in p\Z_p$. For $r\ge2$, the cost at a given $t$ is at most $p^{-2-t}$, bounded by $p^{-1-(2t-2)}$ because $t\le3$. The $C_3$ estimate uses $p^{-1-t}$ and $t\le2$. For $r=1,t>2$ in the $C_2$ row one needs $p\mid a$ and $p^{\max(3,h)}\mid b$, costing at most $p^{-1-h}$. The $C_4$ row requires $p^h\mid a$ and $p\mid b$. In the last row division by $p$ in both coordinates costs $p^{-2}$. If $h>1$, the new pair must lie on $a'b'(a'-b')=0\bmod p^{h-1}$ with a unit coordinate, costing a further $O(p^{-(h-1)})$ by simple lifting. This proves uniformity in $h$ as well as $p$.

\emph{Exceptional primes.}
For $p\in S$ the reduced polynomial is smooth at its zeros over $\Q_p$ away from the origin. For a binary form this follows from distinct projective roots and for the remaining forms from their explicit factors. Around each zero in $\cP_p$ choose analytic coordinates with $P$ as one coordinate and the Jacobian of fixed nonzero absolute value. Finitely many such charts cover these zeros. On the compact complement $v_p(P)$ is bounded. In each chart the condition $v_p(P)\ge h$ restricts one coordinate to $p^h\Z_p$. Thus the contribution is $O_{G,p}(p^{-h})$, and the compact complement contributes only for bounded $h$.

\emph{Summing the local bounds.}
At a good prime,
\[
 \sum_{h\ge1}(h+1)p^{hs}\rho(p^h)
 \ll \frac1p\sum_{h\ge1}(h+1)p^{-h(1-s)}
 \ll_s p^{s-2}.
\]
The sum over primes converges since $s<1$. At each of the finitely many exceptional primes the corresponding series converges geometrically. Expanding the product of one plus these local sums proves \eqref{summ}.
\end{proof}

In particular the Euler product in \eqref{condconst} is positive and absolutely convergent. Outside $S$ the difference of the factor from one is bounded by $p^{-i-j}+O(p^{\alpha-2})$, and the local factors at $S$ are finite and positive. For example, in one of the ten families \eqref{binary}, where primitivity means $\gcd(a,b)=1$, if $\nu_p$ denotes the number of projective zeros of $P\bmod p$ for $p\notin S$, the local factor is
\[
 1-p^{-2}+\frac{\nu_p(p-1)}{p^2}
 \left(\frac{1-p^{-1}}{1-p^{\alpha-1}}-1\right).
\]
Indeed there are $\nu_p(p-1)$ nonzero affine representatives of the projective zeros modulo $p$. Within each such class, successive simple lifting gives
\[
 \Pr(v_p(P)-1=j\mid P\equiv0\bmod p,\ (a,b)\in\cP_p)
        =(1-p^{-1})p^{-j}\qquad(j\ge0)
\]
whenever the conditioning event has positive measure. Summing this distribution against $p^{\alpha j}$ gives the fraction in the local factor. The simultaneous-divisibility rows above supply the additional terms for the four families \eqref{special}; for $C_2\times C_2$ the complete factor is the expression $V_p$ in the proof of Proposition~\ref{reverse}.

\subsection{Large prime squares}\label{ss:squares}
Lemma~\ref{rho} controls divisibility by integers that are small compared with the box. It does not suffice when $P$ is divisible by the square of a single large prime, and for such pairs we need a separate global bound.
\begin{lemma}\label{squares}
For $B\ge2$, $2\le M\le B$, the number of \emph{all} integer pairs in $\cB(B)$ with $P\ne0$ and $p^2\mid P$ for some $p>M$, $p\notin S$, is
\[
 \ll_G B^w/M+B^{w-1/2}\log(2B).
\]
\end{lemma}
\begin{proof}
The axes give $O(B^{w-1})$. Off the axes there are exactly $2\lfloor B/p\rfloor$ nonzero multiples of $p$ in the first coordinate and $2\lfloor B^k/p\rfloor$ in the second. Thus pairs divisible in both coordinates by such a prime cost $O(B^w\sum_{p>M}p^{-2})$, with no boundary error. Otherwise the square must divide one factor, by disjointness of the zeros modulo $p$.

For $b$ and $a^k-\beta b$ in the special models, count $b$ for fixed $a$. Since the relevant coefficient of $b$ is a unit, there is one residue class modulo $p^2$. A nonzero value is $O(B^k)$, so the total cost is
\[
 \ll\sum_{M<p\ll B^{k/2}} B(B^k/p^2+1)
 \ll B^w/M+B^{1+k/2}.
\]
The last exponent is at most $w-1/2$ since $k\ge1$. The factor $a$ is handled by counting multiples of $p^2$ directly. For an ordinary linear form use a unit coefficient to solve for one variable, with $p\ll B^{1/2}$.

For an irreducible binary factor $\Phi$ of degree $r=2$ or $3$, there are at most $r$ projective roots modulo $p^2$ by simple lifting. Each root gives a congruence lattice of determinant $p^2$ on which $p^2\mid\Phi$. For example a root $[1:t]$ yields $b\equiv ta\bmod p^2$, whose lattice has basis $(1,t),(0,p^2)$. The other affine chart interchanges the two variables. For a nonzero lattice vector $\mathbf v$ we have $\Phi(\mathbf v)\ne0$ by irreducibility, hence
\[
       p^2\le |\Phi(\mathbf v)|\ll_G\|\mathbf v\|^r .
\]
It follows that $\|\mathbf v\|\gg p^{2/r}$. Let $\lambda_1$ be the shortest length, so $\lambda_1\le(4/\pi)^{1/2}p$ by Minkowski's convex body theorem \cite[Chapter~III, Theorem~II]{Cas}: a disc centred at the origin whose area exceeds $4p^2$, four times the determinant of the lattice, contains a nonzero lattice vector. A shortest vector is primitive in the lattice and the parallel lines through lattice points are spaced by $p^2/\lambda_1$. To see the spacing, complete the shortest vector to a lattice basis and write the area $p^2$ of its parallelogram as base times height. Each of the resulting parallel lines meets the box in a segment of length $O(B)$, and consecutive lattice points on a line have distance $\lambda_1$. It follows that the number of vectors in the box is
\[
 \ll (1+B/\lambda_1)(1+B\lambda_1/p^2)
 \ll 1+B/p^{2/r}+B^2/p^2.
\]
Sum over $M<p\ll B^{r/2}$. For cubics the middle term costs $O(B^{3/2})$ and for quadratics $O(B\log(2B))$, even on summing over integers. This proves the assertion.
\end{proof}

\subsection{Real tails}\label{ss:realtails}
The same smoothness used at the small primes gives
\[
 \vol\{1\le R\le2,\ |P|\le z\}\ll_G\min(1,z)
 \qquad(z>0)
\]
by a finite cover with real coordinates. Since $L>w$, it follows that $V_P^\sigma$ is finite, and for $B,Y>0$
\begin{equation}\label{realtail}
 \vol\{R>B,\ 0<|P|\le Y\}\ll_G
 \min\{Y^\alpha,YB^{w-L}\}.
\end{equation}
Indeed the shell $A<R\le2A$ maps to $1<R\le2$ under $(a,b)\mapsto(a/A,b/A^k)$. Its contribution is at most
\[
             O\big(A^w\min(1,Y/A^L)\big).
\]
For $Y=1$ the shells above $A=1$ give a convergent series, proving finiteness. Scaling the full region gives the first bound in \eqref{realtail}. Summing $YA^{w-L}$ over $A=2^jB$, $j\ge0$, gives the second. This estimate is uniform even when the quotient in the conductor inequality grows with $X$.

\section{The conductor asymptotic}\label{global}
In this section we prove Theorem~\ref{thN} at the level of primitive parameter pairs of a given sign. The passage to exact torsion is left to Section~\ref{finish}. As in the discriminant count, the region $|P|\le X$ can be unbounded: for example, $ab(a-b)$ remains bounded along $a\to+\infty$, $b=a^{-2}$. Its area is finite, but this alone does not allow us to apply Lemma~\ref{grid}.

There are two sets of integer pairs to estimate and one real integral to extend. First, in Section~\ref{heightcut}, we bound the primitive pairs of conductor at most $X$ outside a box $R\le B$. This is the only step requiring \eqref{HM}. Next, in Section~\ref{boxsieve}, we control $q>M$ inside the box on all pairs primitive at $S$, since the truncated sum can count pairs that fail primitivity elsewhere. In Section~\ref{ss:onesum} we detect the exact value of $q$ and primitivity by a single truncated M\"obius sum, count the resulting residue classes by Lemma~\ref{grid}, and extend the real volumes beyond the box by \eqref{realtail}. The same subsection collects all the error terms in a table. Finally, Section~\ref{ss:mainterm} identifies the sum of local densities with the Euler product in \eqref{condconst}. Since \eqref{HM} is used only in the first step, the same argument gives an unconditional count in a box (Proposition~\ref{boxcount}), from which Theorem~\ref{thNH} will follow in Section~\ref{finish}.

\subsection{Truncating the height}\label{heightcut}

The height moment \eqref{HM} answers the frequency question raised in Section~\ref{whyordering}: it bounds the number of curves of small conductor and large height.

\begin{lemma}\label{hmtail}
Assume \eqref{HM}. For every $\eps>0$ and all $X\ge1$, $Y>0$,
\[
 \#\{[E]\in\E:j(E)\ne0,1728,\ N_E\le X,\ H(E)\ge Y\}\ll_\eps X^{1+\eps}Y^{-1/6}.
\]
\end{lemma}
\begin{proof}
Let $S_\eps$ denote the sum in \eqref{HM} with $s=1+\eps$, which is finite. Each class in the set has $H(E)^{1/6}N_E^{-1-\eps}\ge Y^{1/6}X^{-1-\eps}$, so the number of classes is at most $S_\eps X^{1+\eps}Y^{-1/6}$.
\end{proof}

For example, the conductor count for $C_3$ has a main term of order $X^{2/3}$ under \eqref{HM}. For any fixed $\delta>0$, taking $Y=X^{2+\delta}$ gives $O_\eps(X^{2/3-\delta/6+\eps})$, which is smaller than the main term for $\eps<\delta/6$. The modified Szpiro bound alone still allows heights up to a constant times $X^{6+\eps}$. We treat $j=0,1728$ separately below.

Set
\[
 T=X^{1/L},\qquad \delta=1/200,\qquad B=T^{1+\delta},
 \qquad M=T^{1/10},\qquad s=(1+\alpha)/2 .
\]

We choose $\alpha<s<1$ for two reasons. The inequality $s<1$ gives the convergent series \eqref{summ}, while $s>\alpha$ allows us to discard its tail after weighting by the real area. The midpoint $s=(1+\alpha)/2$ will also let us take the geometric mean of the two bounds in \eqref{realtail}. We reserve $s$ for this local estimate in the rest of the proof.
We may assume throughout that $T$ is sufficiently large. By Lemmas~\ref{marks} and \ref{scale}, for $j\ne0,1728$ the contribution from primitive parameters with $N_E\le X$, $R>B$ is, under \eqref{HM},
\[
 \ll_\eps X^{1+\eps}B^{-D_0/6}
 =T^{w-\delta(L-w)+L\eps}.
\]
Indeed, $R>B$ implies $H(E)\gg B^{D_0}$, so we apply Lemma~\ref{hmtail} with $Y$ a suitable constant times $B^{D_0}$. The number of pairs per class is bounded, and $D_0/6=L-w$. Since $(L-w)/L=1-\alpha\ge1/4$, taking $\eps=1/10000$ saves more than $1/2000$ in the exponent of $X$. This is the only application of \eqref{HM} in the proof of the asymptotic.

At $j=0$ or $1728$, the nonzero short coefficient is sixth- or fourth-power-free. If $r$ is the product of its prime factors larger than 3, then $r^2\mid N_E$ by additive reduction. There are $O(5^{\omega(r)})$ choices of the coefficient for each $r$, since outside $2,3$ every nonzero valuation is between one and five, and the sign and valuations at $2,3$ have boundedly many choices. Here $\omega(r)$ counts distinct prime divisors. Since $r\le X^{1/2}$ and $5^{\omega(r)}\ll_\eps r^\eps$, the total is $O_\eps(X^{1/2+\eps})$, sufficient for $\alpha>1/2$. For $\alpha\le1/2$ all rows are binary families \eqref{binary}. Each has only finitely many parameters over either special $j$, so their contribution is $O(1)$.

\smallskip\noindent\emph{Remark on the hypothesis behind the height moment.} Jeong, Oh and Park~\cite[Proposition 3.1]{JOP} prove that \eqref{HM} follows from the truncated Vojta conjecture for rational points, which we have denoted by (V).

\smallskip\noindent\phantomsection\label{V}\emph{The truncated Vojta conjecture~\textup{(V)}.} This is the following specialization of \cite[Conjecture 2.3]{Voj}. For every smooth projective integral $W/\Q$, reduced divisor $D$ with geometric normal crossings, big line bundle $L_0$, finite set of places $S_0$ containing infinity, and $\eta>0$, there is a proper closed subset containing $D$ outside which
\[
 h_{K_W+D}(P)\le N^{(1)}_{S_0}(D,P)+\eta h_{L_0}(P)+O(1)
 \qquad(P\in W(\Q)).
\]
Here $K_W$ is a canonical divisor of $W$, the symbols $h_{K_W+D}$ and $h_{L_0}$ denote Weil heights attached to the divisor $K_W+D$ and to the line bundle $L_0$, and $N^{(1)}_{S_0}(D,P)$ is the truncated counting function of $D$. With fixed integral models the truncated term counts each prime of contact outside $S_0$ once with weight $\log p$.

\subsection{A uniform truncation on the unsieved box}\label{boxsieve}
After the first truncation we still count only primitive pairs with $N_E\le X$. To estimate this count by congruences, we shall sum a weight over the larger box of pairs primitive at $S$. The weight agrees with the desired indicator for $q\le M$. For $q>M$ even a nonprimitive pair can contribute to the truncated sum. This is why Lemma~\ref{largeq} must be proved on the larger set.

\emph{The modulus for divisibility.} Fix a positive integer $r$. We determine a modulus to which the condition $r\mid q$ can be tested, together with the other conditions that will be imposed with it. Let $p^v\parallel r$ with $v\ge1$. The condition at $p$ is $e_p\ge v$, with $e_p$ as in \eqref{edef}.

Suppose first that $p\notin S$. Whether $(a,b)$ lies in $\cP_p$ depends on the divisibility of $a$ by $p^i$ and of $b$ by $p^j$. Since $i,j\le4$, this is determined by $(a,b)$ modulo $p^4$. If the pair is not in $\cP_p$, then $e_p=1$, and $e_p\ge v$ holds exactly when $v=1$. If it is in $\cP_p$, then $e_p=v_p(P)-f_p$. By Lemma~\ref{scale} the exponent $f_p\in\{0,1,2\}$ is determined by which of $P$, $a$, $b$ are divisible by $p$, hence by $(a,b)$ modulo $p$, and the condition $v_p(P)\ge v+f_p$ is then a congruence modulo $p^{v+2}$ at most. Since $\max(4,v+2)\le4v$, the residue of $(a,b)$ modulo $p^{4v}$ decides both whether the pair lies in $\cP_p$ and whether $e_p\ge v$. For example, in the $C_3$ family with $v=1$ the condition $e_p\ge1$ holds in exactly three cases: $p\mid a$ and $p^3\mid b$, when the pair is not in $\cP_p$; $p^2\mid P$ with $a$ or $b$ a unit, when $f_p=1$; and $p\mid a$ with $p^2\parallel b$, when $f_p=2$ and $v_p(P)=4$. All three are conditions modulo $p^3$.

Suppose next that $p\in S$. By Lemma~\ref{modulus}, membership in $\cP_p$ and the exponent $f_p$ are determined by $(a,b)$ modulo $p^{h_p}$, and $e_p=v_p(P)\ge v$ is a congruence modulo $p^v$. Put $h_0=\prod_{p\in S}p^{h_p}$. The residue of $(a,b)$ modulo $h_0$ determines primitivity at $S$ and the value of $D_S=\prod_{p\in S}p^{f_p}$, whether or not the primes of $S$ divide $r$.

By the Chinese remainder theorem, the following conditions together select a union of residue classes of $\Z^2$ modulo $h_0r^4$: that $r\mid q$; that the pair is primitive at $S$; that $D_S$ has a prescribed value; and that the pair lies in $\cP_p$ for every $p$ in a prescribed set of prime divisors of $r$.

\begin{lemma}\label{largeq}
Among integer pairs in $\cB(B)$ primitive at $S$ and with $P\ne0$, the number with $q>M$ is $O_G(T^{w-1/100})$.
\end{lemma}
\begin{proof}
If $q$ has a prime factor larger than $M^{1/2}$, use \eqref{div} and Lemma~\ref{squares}. The cost is
\[
 \ll B^w M^{-1/2}+B^{w-1/2}\log(2B).
\]
For large $T$ every prime in $S$ is below $M^{1/2}$, so \eqref{div} indeed applies to the large prime in this case.

Suppose now that every prime divisor of $q$ is at most $M^{1/2}$. Successively multiply prime factors with repetition until the product $n$ first reaches $M^{1/2}$. Then $M^{1/2}\le n\le M$ and $n\mid q$. By the preceding modulus calculation this divisibility and primitivity at $S$ select residue classes modulo $h_0n^4$ of density at most $\rho(n)$. The congruences may include $P=0$, which is excluded from the real region.
For one such $n$ Lemma~\ref{grid} bounds the count by
\[
 \ll B^w\rho(n)+B^{w-1}n^4+n^8.
\]
The main terms sum to $O(B^wM^{-s/2})$ since $n^s\ge M^{s/2}$ and \eqref{summ} holds. The discrepancy terms may be summed over all $n\le M$. The resulting bound is
\[
 \ll B^w M^{-s/2}+B^{w-1}M^5+M^9.
\]
We compare each term with $T^w$, recalling $B=T^{1+\delta}$ with $\delta=1/200$ and $M=T^{1/10}$. Since $w\le4$ and $s=(1+\alpha)/2\ge3/5$ (because $\alpha=6/(6+d)\ge1/5$),
\[
 B^wM^{-s/2}=T^{w+w\delta-s/20}\le T^{w+4/200-3/100}=T^{w-1/100}.
\]
The large-prime term is $B^wM^{-1/2}=T^{w+w\delta-1/20}\le T^{w-3/100}$. Next, $B^{w-1}M^5=T^{w-1/2+(w-1)\delta}\le T^{w-1/2+3/200}$, and $M^9=T^{9/10}\le T^{w-1}$ since $w\ge2$. Finally $B^{w-1/2}\log(2B)\ll T^{w-1/2+w\delta+1/1000}$. All these are $O(T^{w-1/100})$.
\end{proof}

\subsection{Exact quotients and primitivity in one sum}\label{ss:onesum}
We want to split the conductor inequality according to $q=n$. Testing equality to $n$ directly would require excluding every extra prime factor. Instead, divisibility by $nl$ is a finite congruence condition, and the identity
\[
 \ind_{q=n}=\sum_{l:\,nl\mid q}\mu(l)
\]
holds for every positive integer $q$. We will truncate the sum in the product $nl$. This keeps the moduli small enough for the lattice estimate.

For $n\ge1$ let $\iota_n$ be the indicator of primitivity at all primes dividing $n$. Write $\mathcal D_S$ for the finite set of possible values of $D_S$. For each $D'\in\mathcal D_S$ and $n,l\ge1$ let $\theta_{D'}(n,l)$ be the density of the following congruences:
\[
 \text{primitive at }S,\qquad D_S=D',\qquad \iota_n=1,\qquad nl\mid q .
\]
Apply the modulus calculation of Section~\ref{boxsieve} with $r=nl$: each $\theta_{D'}(n,l)$ is the density of a union of residue classes modulo $h_0(nl)^4$. The sets for different values $D'$ are disjoint. Dropping the condition $\iota_n=1$ can only enlarge their union, which is therefore contained in the set of pairs that are primitive at $S$ and satisfy $e_p\ge v_p(nl)$ for every prime $p\mid nl$. By the Chinese remainder theorem the density of this last set is the product of its local densities. At a prime $p\mid nl$ the local density is $\vol\{(a,b)\in\cP_p:e_p\ge v_p(nl)\}$ if $p\in S$, and $\vol\{(a,b)\in\Z_p^2:e_p\ge v_p(nl)\}$ if $p\notin S$. In both cases this is $\rho(p^{v_p(nl)})$, by the definition in Lemma~\ref{rho}. At a prime of $S$ not dividing $nl$ the local density is $\vol(\cP_p)\le1$. Hence
\[
 \sum_{D'\in\mathcal D_S}\theta_{D'}(n,l)\le\rho(nl).
\]
In particular, for $p\mid(n,l)$ the exponent tested is $v_p(n)+v_p(l)$. Testing $n\mid q$ and $l\mid q$ separately would give only the maximum of these two valuations.

On the box with $\sigma F>0$ and primitivity at $S$ give each pair the weight
\begin{equation}\label{weight}
 \sum_{nl\le M}\mu(l)\,\iota_n\,\ind_{nl\mid q}\,
                  \ind_{|P|\le Xn/D_S}.
\end{equation}
\emph{Pointwise identity and the discarded pairs.}
When $q\le M$ the restriction $nl\le M$ is automatic if $nl\mid q$. We may therefore write the weight as
\[
 \sum_{n\mid q} \iota_n\,\ind_{|P|\le Xn/D_S}
       \sum_{l\mid q/n}\mu(l)
       =\iota_q\,\ind_{|P|\le Xq/D_S}.
\]
Every failure of primitivity outside $S$ divides $q$ by \eqref{edef}. Thus $\iota_q=0$ for a nonprimitive pair. If $\iota_q=1$, the pair is globally primitive and the last inequality is equivalent to $N_E\le X$. This order of the two tests is important because the conductor identity is justified only on primitive pairs.

Take $G=C_3$, a prime $p>37$ and $(a,b)=(4p,p^3)$. This pair fails primitivity at $p$, yet $P_3=37p^6$, $D_S=1$ and $q=p$ since $37$ occurs only to the first power. Take $T=p^5$, so $M=\sqrt p$. The pair lies in the box and $0<P_3<X=T^6$ with $F_3=37p^{12}>0$. In \eqref{weight} only $n=l=1$ survives, giving weight one. The term $n=1,l=p$ that would cancel it has been discarded. Thus a bound confined to globally primitive pairs would miss part of the error.

When $q>M$ there are at most $\sum_{n\mid q}\tau(q/n)\le\tau(q)^2$ terms of absolute value at most one. Since $q\le|P|\ll B^L$, the divisor bound gives $\tau(q)^2\ll T^{1/1000}$ uniformly, using that $L\le10$. Lemma~\ref{largeq} bounds the total error by $O(T^{w-9/1000})$, including the omitted genuine solutions.

\emph{Counting the residue classes.}
Define
\[
 W^\sigma(B,Y)=\vol\{R\le B,\ \sigma F>0,\ |P|\le Y\}.
\]
For each fixed $D',n,l$, the arithmetic conditions have density $\theta_{D'}(n,l)$, and the remaining inequalities describe exactly this region with $Y=Xn/D'$. Thus the count of primitive parameters in the box, apart from the error just bounded and the grid discrepancy, is
\[
 \sum_{D'\in\mathcal D_S}\sum_{nl\le M}\mu(l)\,
       \theta_{D'}(n,l) W^\sigma(B,Xn/D').
\]
Apply Lemma~\ref{grid} with modulus $h_0(nl)^4$. A product $r=nl$ occurs $\tau(r)$ times and the set $\mathcal D_S$ has bounded size, so the total discrepancy is
\[
 \ll \sum_{r\le M}\tau(r)\big(r^4 B^{w-1}+r^8\big)
 \ll (M^5B^{w-1}+M^9)\log(2M).
\]
\emph{Extending the real region.}
The two bounds in \eqref{realtail} play complementary roles. The bound linear in $n$ gives decay in $T$, but summing it directly would require the endpoint $s=1$ of \eqref{summ}. The full volume has the summable weight $n^\alpha$ and gives no decay. We take the geometric mean of the two estimates. More precisely, \eqref{realtail} with $Y=Xn/D'$ bounds the error for each term before weighting by
\[
 \ll T^w\min(n^\alpha,nT^{-\delta(L-w)})
 \le T^{w-\delta(L-w)/2} n^s .
\]
Here $YB^{w-L}\ll T^w nT^{-\delta(L-w)}$ and $s=(1+\alpha)/2$. To sum the bound, put $r=nl$ and use
\[
 \sum_{D'}\sum_{n,l\ge1}n^s\theta_{D'}(n,l)
 \le\sum_{r\ge1}\rho(r)\sum_{n\mid r}n^s
 \le\sum_{r\ge1}\tau(r)r^s\rho(r)<\infty .
\]
This is the step that allows the real region to increase with the quotient.

\emph{Extending the sum of densities.}
 The full volume is $V_P^\sigma T^w(n/D')^\alpha$. On $r=nl>M$, $n^\alpha\le r^\alpha\le M^{\alpha-s}r^s$. Extending the sum of the main terms to infinity therefore costs at most
\[
 \ll T^w M^{\alpha-s}\sum_{r\ge1}\tau(r)r^s\rho(r).
\]
\emph{Size of the combined error.}
The main scale is $T^w=X^\alpha$. A saving $T^{-\eta}$ relative to that scale gives $X^{-\eta/L}$, with $L\le10$. For clarity we collect the bounds, including the earlier truncation of the height.
\begin{center}\small
\begin{tabular}{@{}lll@{}}
\toprule
Source of error & Saving in the exponent of $X$ & Lower bound\\
\midrule
Height tail, $j\ne0,1728$ & $\delta(1-\alpha)-1/10000$ & $1/800-1/10000$\\
Large $q$, including divisor weights & $9/(1000L)$ & $9/10000$\\
Grid discrepancy, absorbing the logarithm & $(1/2-(w-1)\delta-1/100)/L$ & $1/100$\\
Real volume outside the box & $\delta(1-\alpha)/2$ & $1/1600$\\
Extension of the density sum & $(s-\alpha)/(10L)$ & $1/800$\\
\bottomrule
\end{tabular}
\end{center}
Here $\alpha\le3/4$ and $w\le4$. In the grid estimate we used $\log(2M)\ll T^{1/100}$ and $M^9\le M^5B^{w-1}$. The special $j$-invariants have already been treated separately. The smallest lower bound in the table is $1/1600$, from extending the real volume. All errors are therefore $O(X^{\alpha-1/2000})$.

\subsection{Identification of the main term}\label{ss:mainterm}
It remains to identify
\[
 \sum_{n,l\ge1}\mu(l)n^\alpha
 \sum_{D'\in\mathcal D_S}(D')^{-\alpha}\theta_{D'}(n,l).
\]
Give $\prod_p\Z_p^2$ its product Haar probability measure. On the subset primitive at $S$, use \eqref{edef} at each local coordinate. The quantity $\theta_{D'}(n,l)$ is exactly the integral of the indicator of the corresponding local conditions by the Chinese remainder theorem. Since $\sum_p\rho(p)<\infty$ by Lemma~\ref{rho}, the Borel--Cantelli lemma gives $e_p=0$ for all but finitely many primes almost surely on this domain. The series of absolute integrals is bounded by \eqref{summ}. We may therefore sum before integrating.

For almost every tuple primitive at $S$, $q$ is finite. On such a tuple the sum inside the integral is
\[
 D_S^{-\alpha}\sum_{n\mid q}n^\alpha \iota_n
       \sum_{l\mid q/n}\mu(l)
   =\iota_q(q/D_S)^\alpha.
\]
This is the same cancellation as in \eqref{weight}, now with no truncation. Since $\iota_q$ enforces primitivity everywhere on this domain, the integrand equals $\ind_{\rm primitive}\,(q/D_S)^\alpha$. Its integral equals the product in \eqref{condconst}.

To justify this last step, let $\mathcal T$ run through increasing finite sets containing $S$ and exhausting the primes. Consider the functions
\[
 \prod_{p\in\mathcal T}\ind_{\cP_p}\,p^{\alpha(v_p(P)-f_p)},
\]
with each factor defined to be zero off $\cP_p$. If any primitive test fails, the product eventually vanishes. Otherwise it tends to $(q/D_S)^\alpha$ since $q$ has finite support almost surely. On the domain primitive at $S$ these products are bounded by $q^\alpha$, whose integral is at most $\sum_{n\ge1} n^\alpha\rho(n)$ by summing over $n\mid q$. We can therefore apply dominated convergence. Each finite integral factors by independence, which proves the claimed Euler product. Multiplying by the real area $V_P^\sigma$ now gives the main coefficient $m_G C_G^\sigma$ for primitive parameter pairs.

\smallskip\noindent\emph{The count in a box.}
Only Section~\ref{heightcut} used \eqref{HM}. The arguments of Sections~\ref{boxsieve}--\ref{ss:mainterm} concern the pairs in the box $R\le B$ alone. They remain valid, with different implied constants, when $B$ is replaced by $cB$ for a fixed $c>0$. Indeed $B$ enters them only through the bounds of Lemma~\ref{largeq}, the estimate $q\le|P|\ll B^L$ behind the divisor bound, the grid discrepancy, and the term $YB^{w-L}$ of \eqref{realtail}, and each of these changes by a constant factor. We record the outcome.

\begin{proposition}\label{boxcount}
Fix $c>0$ and a sign $\sigma$, and let $T=X^{1/L}$ and $\delta=1/200$. Unconditionally, the number of primitive parameter pairs with $\sigma F>0$, $R\le cT^{1+\delta}$ and $N_E\le X$ is
\[
 m_GC_G^\sigma X^\alpha+O_{G,c}(X^{\alpha-1/2000}).
\]
\end{proposition}
\begin{proof}
This is the content of Sections~\ref{boxsieve}--\ref{ss:mainterm}, with $cB$ in place of $B$. The first row of the table of errors does not occur, and the smallest of the remaining savings is $1/1600$. The pairs with $j(E)\in\{0,1728\}$ that lie in the box are included in the lattice count and need no separate treatment here.
\end{proof}

\section{Exact groups and relative frequencies}\label{finish}
So far our asymptotic formulas count primitive parameter pairs. By Lemma~\ref{marks} this means that a curve $E$ is counted once for each injection of $G$ into $E(\Q)_{\tor}$. In Section~\ref{ss:removing} we pass to exact torsion. Curves with strictly larger torsion contribute a smaller power of $X$, because $d$ increases under proper inclusion, and division by $m_G$ then gives Theorems~\ref{thD} and~\ref{thN}, including their assertions about signs. The same subsection deduces Theorem~\ref{thNH} from Proposition~\ref{boxcount}. Section~\ref{ss:consequences} draws two consequences: the proportion of negative discriminants among curves with nontrivial torsion, and a comparison with the family of curves having no rational point of order two. In Section~\ref{comparison} we return to the opening question and prove Proposition~\ref{reverse}. The inequalities $\kappa_H>1$ and $\kappa_N<1$ are established there by explicit rational bounds, independently of the numerical values in Table~\ref{nums}. Finally, Section~\ref{ss:totalproofs} proves Proposition~\ref{totalsHM} and Corollaries~\ref{trivialcor}, \ref{density} and~\ref{c2dominates}.

\subsection{Removing the markings}\label{ss:removing}
Fix a nontrivial group $G$, a sign and either ordering. In this paragraph write $\mathcal A_H(X)$ for the exact count with group $H$ and $\mathcal P_G(X)$ for the primitive parameter count for the model of $G$. As before, $\operatorname{Inj}(G,H)$ denotes the set of injective homomorphisms from $G$ to $H$. Lemma~\ref{marks} gives
\[
 \mathcal P_G(X)=m_G \mathcal A_G(X)+
     \sum_{\substack{G\hookrightarrow H\\ |H|>|G|}}
            |\operatorname{Inj}(G,H)|\,\mathcal A_H(X).
\]
The sum runs over the proper overgroups of $G$ in Table~\ref{groups}. All terms are nonnegative, hence $\mathcal A_H(X)\le \mathcal P_H(X)/m_H$. Thus the estimates for the parameter counts themselves suffice to bound the entire sum over proper overgroups, with no need to estimate an error recursively.

Inspection of Table~\ref{groups} shows that $d$ increases strictly under proper inclusion. For discriminants the smallest positive difference between distinct $1/d$ in the table is $1/72$. For conductors the smallest positive difference between distinct $6/(6+d)$ is $1/20$. These differences absorb the logarithms as well as the stated error exponents.

For the noncyclic groups $F$ is positive away from its zeros, since the real cubic has three distinct roots. For each nontrivial cyclic group inspection of the factors shows a real zero across which the sign changes. In the $C_5$ row, for instance, the factor $a^2+11ab-b^2$ has two distinct real directions disjoint from the coordinate axes. Thus each permitted sign contains an open set of positive area after scaling. Every primitive local domain has positive measure away from the discriminant locus. The convergence and positivity proved above therefore give all the sign assertions. This completes the proofs of Theorems~\ref{thD} and \ref{thN}.

\smallskip\noindent\emph{Proof of Theorem~\ref{thNH}.}
Put $B=T^{1+\delta}$ with $T=X^{1/L}$ and $\delta=1/200$, and let $Y=X^{\theta_G}$. Since $D_0/L=6d/(6+d)$ by \eqref{weights}, we have $Y=B^{D_0}$. By Lemma~\ref{scale} there are constants $0<c_1<c_2$, depending only on $G$, such that every nonsingular primitive pair satisfies
\[
 R\le c_1B\ \Longrightarrow\ H(E)\le Y\ \Longrightarrow\ R\le c_2B .
\]
The number of primitive pairs with $\sigma F>0$, $N_E\le X$ and $H(E)\le Y$ therefore lies between the two counts given by Proposition~\ref{boxcount} for $c=c_1$ and $c=c_2$. Both are $m_GC_G^\sigma X^\alpha+O_G(X^{\alpha-1/2000})$, and so is the number in question.

By Lemma~\ref{marks} this number equals $m_GN_G^\sigma(X;Y)$, plus a bounded multiple of the number of curves $E$ with $H(E)\le Y$ whose torsion subgroup is a proper overgroup $G_1$ of $G$. We bound the latter without using the conductor. By Lemma~\ref{scale} applied to $G_1$, such a curve is represented by a primitive pair of the family of $G_1$ in a box $R\ll_{G_1}Y^{1/D_0(G_1)}$, and this box contains $O(Y^{w(G_1)/D_0(G_1)})=O(Y^{1/d(G_1)})$ integral pairs. Inspection of Table~\ref{groups} shows that $d(G_1)\ge3d/2$ for every proper overgroup $G_1$ of $G$. Hence
\[
 Y^{1/d(G_1)}\le X^{2\theta_G/(3d)}=X^{(201/300)\alpha},
\]
which is $O(X^{\alpha-1/2000})$ because $\alpha\ge1/5$. Dividing by $m_G$ gives the asymptotic formula for $N_G^\sigma(X;X^{\theta_G})$ in Theorem~\ref{thNH}, and the assertions on the sign are proved as above. The lower bound for $N_G^\sigma(X)$ follows by dropping the condition on the height.

\subsection{Two consequences}\label{ss:consequences}
Let $D_*^\pm$ include all groups other than the trivial one. For the negative sign the dominant term is $B_{C_2}^-\sqrt X$. For the sum of both signs it is $A_{C_2}^+\sqrt X\log X$. Since
$B_{C_2}^-/A_{C_2}^+=(17\pi/48)/(17/24)=\pi/2$, we obtain
\[
 \frac{D_*^-(X)}{D_*^+(X)+D_*^-(X)}\sim\frac{\pi}{2\log X}.
\]
Thus almost all curves with nontrivial torsion, ordered by discriminant, have two real components. By conductor both signs retain positive proportions under \eqref{HM}. For a fixed cyclic group the limiting positive proportion in conductor order is $V_P^+/(V_P^++V_P^-)$. In particular no $p$-adic factors have to be evaluated to answer that question. For $C_3$ this proportion is exactly $1/3$, as shown in the proof of Proposition~\ref{reverse} below.

The same counts allow a comparison with the family of curves without a rational point of order two. This family consists of the curves with trivial torsion and those with nontrivial torsion of odd order, so the two counts differ by the count for nontrivial odd-order torsion. For either discriminant sign this difference is $D_{C_3}^\sigma(X)+O(X^{1/6})$, since only $C_5,C_7,C_9$ remain. By Theorem~\ref{thD} it is therefore $X^{1/3}(A_{C_3}^\sigma\log X+B_{C_3}^\sigma)+O(X^{1/3-1/200})$. In particular it is $O(X^{1/3}\log X)$, which is smaller than every error term in Corollary~\ref{trivialcor}. Each discriminant formula of that corollary therefore holds, under the same hypothesis, for the curves without a rational point of order two.

\subsection{A reversal of relative frequency}\label{comparison}
We return to the two groups of the opening question. Their exponents agree in each ordering, so the comparison depends on the logarithm in the discriminant count and on the leading constants in the other two.

\begin{proposition}\label{reverse}
Let $G'=C_2\times C_2$. With $H(E)=\max\{4|A|^3,27B^2\}$ on the primitive short equation, we have
\[
  1.00437<\kappa_H:=\lim_{X\to\infty}\frac{H_{C_3}(X)}{H_{G'}(X)}<1.00444.
\]
Unconditionally $D_{C_3}(X)/D_{G'}(X)\to\infty$. Finally let
\[
 \kappa_N:=\frac{C_{C_3}^++C_{C_3}^-}{C_{G'}^+}
\]
with the constants of Theorem~\ref{thN}. Then $0<\kappa_N<1$. Unconditionally, with the common height bound $Y=X^{201/100}$ and the counts of Theorem~\ref{thNH} summed over the two signs,
\[
 \lim_{X\to\infty}\frac{N_{C_3}(X;Y)}{N_{G'}(X;Y)}=\kappa_N ,
\]
and under \eqref{HM} also $N_{C_3}(X)/N_{G'}(X)\to\kappa_N$.
\end{proposition}
\begin{proof}
For height we must distinguish two constants whose ratio is close to one. We therefore enclose a real integral between explicit bounds. For the conductor we need only an upper bound below one. We shall obtain it by comparing the local factors prime by prime, without evaluating the full product.

\emph{1. The height constants.}
For $G'$ write the roots of the short cubic as $r,s,-r-s$. They are integers. Then $A=-(r^2+rs+s^2)$ and $B=rs(r+s)$. Since the discriminant is positive, the height bound reduces to $r^2+rs+s^2\le(X/4)^{1/3}$. At $X=1$ the ellipse has area $2\pi/(\sqrt{3}\cdot 4^{1/3})$. A division by $(p^4,p^6)$ in the coefficients is possible precisely when $p^2$ divides both $r$ and $s$, as is seen by scaling the roots. There are six orderings of three distinct roots. Thus
\[
 H_{G'}(X)\sim \frac{\pi}{3\sqrt{3}\cdot 4^{1/3}\zeta(4)}X^{1/3}.
\]

For $C_3$ we adapt the parametrization of Harron and Snowden~\cite[Section~5]{HS} to our height. A rational point $(x,y)$ of order three is integral by the Nagell--Lutz theorem. Its tangent has slope $\vartheta$ with $\vartheta^2=3x$ by the duplication formula. Hence $\vartheta=3t$ with $t\in\Z$, $x=3t^2$, and
\[
 A=6ty-27t^4,\qquad B=y^2-18t^3y+54t^6 .
\]
Conversely these formulas give a flex on every nonsingular member. By Mazur there are exactly two nonzero rational points of order three whenever one exists. They give $(t,y)$ and $(-t,-y)$. Primitivity excludes $p\mid t$ and $p^3\mid y$ simultaneously. Indeed, if the short coefficients can be divided by $p^4,p^6$, the point on the divided equation has integral ordinate and its slope is again an integral multiple of three.

Write
\[
  W(u)=\max\{4|6u-27|^3,27(u^2-18u+54)^2\},\qquad
  I=\int_{\R}W(u)^{-1/3}\dd u .
\]
For $t>0$ put $y=t^3u$. The area at height one, after identifying opposite generators, is $\int_{\R}\int_0^{W(u)^{-1/12}}t^3\dd t\dd u=I/4$. The line $t=0$ contributes $O(X^{1/4})$. We obtain
\[
 H_{C_3}(X)\sim\frac{I}{4\zeta(4)}X^{1/3},\qquad
 \kappa_H=\frac{3\sqrt{3}\cdot 4^{1/3}}{4\pi}I.
\]
To justify both area counts, the two regions at height one are bounded with piecewise algebraic boundary. In the second case boundedness follows since $W$ is positive and grows as $|u|^4$ at infinity. Omitting singular members does not change the areas. At height $Y\ge1$ the respective dilations are $(Y^{1/6},Y^{1/6})$ and $(Y^{1/12},Y^{1/4})$. The lattice errors are $O(Y^{1/6})$ and $O(Y^{1/4})$ by counting boundary squares. M\"obius inversion at $Y=X/n^{12}$ therefore multiplies each area by $1/\zeta(4)$, with total error $O(X^{1/4})$. All proper overgroups contribute $O(X^{1/6})$ by~\cite{HS}.

To bound the small difference from one, observe that the integrand increases up to $u=4$ and decreases thereafter. For $u\le0$ both terms of $W$ decrease. To compare the two terms on $[0,9/2]$, use
\[
 4(6u-27)^3+27(u^2-18u+54)^2=27u^3(u-4).
\]
Thus on $[0,4]$ the first term in $W$ dominates, and on $[4,9/2]$ the second dominates. Both increase from $9/2$ to $9$. From $9$ to $9+3\sqrt3$ the first already dominates at $9$ and increases as the second decreases. Thereafter both increase.

Split at $-64,4,64$. On the two tails $u=\pm64/v^3$ gives the monotone integrands
\[
 64(4096\mp1152v^3+54v^6)^{-2/3},\qquad 0\le v\le1,
\]
since the quadratic term in $W$ dominates there, as follows by expansion. On each of the four intervals take $2^{18}$ equal subintervals. If the cube of an endpoint value is $a/b$, bound the value between $j/10^{12}$ and $(j+1)/10^{12}$ by taking $j^3\le10^{36}a/b<(j+1)^3$. The lower and upper endpoint sums give
\[
 1.5301565<I<1.5302588 .
\]
These bounds imply the asserted inequalities for $\kappa_H$ (use $3.1415926<\pi<3.1415927$). The integer calculations are carried out by the script \texttt{comparison.py}~\cite{Code}.

\emph{2. The discriminant comparison and the real conductor areas.}
The discriminant assertion follows from Theorem~\ref{thD}. For the conductor, write $U_p,V_p$ for the local factors in \eqref{condconst} for $C_3,G'$ respectively. For $C_3$ simultaneous negation of $a,b$ preserves $F_3$ and $P_3$. Double the contribution of $b>0$ and put $a=3b^{1/3}t$, so $P_3=27b^2(t^3-1)$. Integrating first in $b$ gives
\[
 V_{P_3}^{\sigma}=\frac12\int_{\sigma(t^3-1)>0}|t^3-1|^{-2/3}\dd t.
\]
On $(-\infty,0)$, $(0,1)$ and $(1,\infty)$ the substitutions $u=(-t)^3/(1+(-t)^3)$, $u=t^3$ and $u=t^{-3}$ each give $\tfrac13\mathrm B(1/3,1/3)$ for the integral over that interval. Thus the positive sign accounts for one third of the total area $\mathrm B(1/3,1/3)/2$. For $G'$ the substitution $a=tb$ gives
\[
 \int_\R |t(t-1)|^{-2/3}\dd t=3\mathrm B(1/3,1/3)
\]
by splitting at $0$ and $1$. The marking multiplicities are $2$ and $6$. Hence $\kappa_N=\tfrac12\prod_p U_p/V_p$, which is positive. The two limits now follow from the counting theorems. Both groups have $d=3$, so that $\theta_{C_3}=\theta_{G'}=201/100$, and Theorem~\ref{thNH} applies to both counts with the same bound $Y$. Dividing the two asymptotic formulas gives the unconditional limit, and Theorem~\ref{thN} gives the limit under \eqref{HM} in the same way. The same argument shows that one third of the curves with torsion $C_3$, $N_E\le X$ and $H(E)\le X^{201/100}$ have positive discriminant in the limit.

It remains to show that the product of the local ratios is less than two. We show that each ratio for $p\ge5$ is less than one and keep just seven of them. This leaves room for upper bounds at $2$ and $3$.

\emph{3. Local factors for $p\ge5$.} Put $x=p^{-1}$, $y=p^{2/3}$, $z=(1-x)/(1-xy)$ and $\omega=1-x^2$. For $p\ge5$ we have
\begin{align*}
 U_p&=\omega+2x(1-x)(z-1)+x^2(1-x)(1+xy^2),\\
 V_p&=\omega+3x(1-x)(z-1)+x^2y\big(\omega+3x(1-x)(yz-1)\big).
\end{align*}
Pairs with a unit coordinate have measure $\omega$. In this set there are two disjoint branches of $P_3=0\bmod p$ and three of $P_{2,2}=0\bmod p$, each of measure $x(1-x)$. On any such branch $f_p=1$ and simple lifting gives mean weight $\sum_{j\ge0}(1-x)x^jy^j=z$. Replacing the initial weight one by $z$ accounts for the terms in $z-1$.

For $C_3$ with $p\mid a,b$, primitivity allows $t=v_p(b)=1,2$. The two sets have measures $x^{1+t}(1-x)$, and the weight is $y^{2t-2}$ since $v_p(P_3)=2t$ and $f_p=2$. This gives $x^2(1-x)(1+xy^2)$.

For $G'$ put $(a,b)=p(a',b')$. The new pair has a unit coordinate and
\[
 v_p(P_{2,2}(a,b))-2=1+v_p(P_{2,2}(a',b')).
\]
The measure and the first unit of valuation give $x^2y$. On each of the three branches modulo $p$, the remaining factor has conditional mean $yz$, since the full valuation starts at one. Thus the contribution is
$x^2y\big(\omega+3x(1-x)(yz-1)\big)$.

Subtracting the last summands, the inequality $y\omega>(1-x)(1+xy^2)$ follows from $y(1+x)-(1+xy^2)=(y-1)(1-xy)>0$. Since $z>1$, this proves $U_p<V_p$. Keeping just the primes $5\le p\le23$ gives an upper bound $0.42$ for the quotient product over $p\ge5$.

\emph{4. Local factors at $2$ and $3$.}
At $2$ the formula for $U_p$ gives an upper bound, since when both parameters are even the reduction is additive and hence $f_2\ge2$. Thus $U_2<1.75$. For $V_2$ retain the set $v_2(a)=k\ge4$, $b\equiv3\bmod4$ and its two images under the maps used for full two-torsion in Section~\ref{mass}. We saw there that the three sets are disjoint and that the maps preserve Haar measure and the curve. They also preserve $|P|_2$, so the three contributions are equal. On the original set put $x_{\rm old}=4\xi$, $y_{\rm old}=8\eta+4\xi$ to get
\[
\eta^2+\xi\eta=\xi^3-\frac{a+b+1}{4}\xi^2+\frac{ab}{16}\xi .
\]
Here $c_4$ is odd, so $f_2\le1$. The three sets together give
\[
 V_2\ge 3\sum_{k\ge4}2^{-k-3}2^{2(k-1)/3}
       =\frac{3}{32(1-2^{-1/3})}>0.45.
\]

At $3$ the formula for $V_p$ still holds. For a unit coordinate the three branches are distinct with unit $c_4$ at each zero. When both coordinates are divisible by $3$, the equation is minimal since after dividing both parameters by $3$ either $c_4$ or the discriminant is a unit. Its reduction is additive. For $G'$ the action on $E[2]$ is trivial. Hence the image of wild inertia at $3$ on the $2$-adic Tate module lies in the kernel of reduction modulo $2$, a pro-$2$ group. As wild inertia is pro-$3$, this image is trivial. Thus the Swan conductor vanishes, and the formula for $f_p$ recalled in the proof of Lemma~\ref{modulus} gives $f_3=2$ on this part. Substitution gives $V_3>2.41$.

For $U_3$ the set with $a$ a unit contributes $(1-x)(1-x+xz)$, since $v_3(P)=v_3(b)$ there and positive valuations give multiplicative reduction. If $3\mid a$, write $a=3a'$ and use $f_3\ge2$ by minimality and additive reduction. Now $P=27b((a')^3-b)$. To handle unit $b$, put $\nu=v_3((a')^3-b)$. For $m\ge1$ the condition $\nu\ge m$ then forces $a'$ to be a unit and fixes $b$ modulo $3^m$. In joint Haar measure on $(a',b)$ this gives
\[
 \vol\{\nu\ge m,\ b\in\Z_3^\times\}=(1-x)x^m.
\]
Consequently the conditional mean of $y^\nu$ given unit $b$ is $z$. Including the cost $x$ of $3\mid a$ and using $f_3\ge2$, this part contributes at most $x(1-x)yz$. For $t=v_3(b)=1,2$ the valuation $\nu$ is zero or $t$ according as $a'$ is a unit or not. Consequently, at $p=3$,
\[
 U_3\le (1-x)(1-x+xz)+x(1-x)yz
 +x(1-x)\sum_{t=1}^2 x^t\big((1-x)y^{1+t}+xy^{1+2t}\big)<2.84 .
\]
All finite decimal bounds on these factors follow by enclosing $p^{2/3}$ between consecutive multiples of $10^{-8}$ by cubing (and likewise for $2^{-1/3}$), as in \texttt{comparison.py}. We conclude that
\[
 \kappa_N<\frac{1.75\cdot2.84\cdot0.42}{2\cdot0.45\cdot2.41}<1.\qedhere
\]
\end{proof}

\begin{remark}[The two height constants]\label{heightremark}
The inequality $\kappa_H>1$ compares two constants that differ by less than half of one percent, so we record an independent check. Counting exactly the integral points $(t,y)$ and $(r,s)$ of the proof, with M\"obius inversion for primitivity, gives the following numbers of curves with $H(E)\le X$ whose torsion contains the given group. Curves with strictly larger torsion number $O(X^{1/6})$.
\begin{center}\small
\begin{tabular}{@{}lrrc@{}}
\toprule
$X$ & torsion containing $C_3$ & torsion containing $C_2\times C_2$ & ratio\\
\midrule
$10^{24}$ & $35347969$ & $35187549$ & $1.004559$\\
$10^{36}$ & $353454046786$ & $351903836873$ & $1.004405$\\
$10^{48}$ & $3534544011545823$ & $3519041123786749$ & $1.004405$\\
\bottomrule
\end{tabular}
\end{center}
At $X=10^{48}$ the two counts are $0.3534544\,X^{1/3}$ and $0.3519041\,X^{1/3}$, in agreement with the constants $I/(4\zeta(4))=0.3534543\ldots$ and $\pi/(3\sqrt3\cdot4^{1/3}\zeta(4))=0.3519041\ldots$ obtained in the proof.

Height asymptotics for all fifteen groups are given by Cullinan, Kenney and Voight~\cite{CKV}. For $G'$ the coefficient displayed at the end of the proof of \cite[Proposition~5.3.5, pp.~85--86]{CKV} is $121\pi\sqrt3\,2^{1/3}/(2160\zeta(4))$, which is $121/120$ times ours. Since $121/120$ is larger than $\kappa_H$, the comparison of the two groups is sensitive to this factor. For the convenience of the reader we indicate where it arises, in the coordinates of \cite[(5.3.6)]{CKV}.

Write $a=2r+s$, $b=r+2s$. The integral short equations with three rational roots correspond to the lattice $\Lambda=\{(a,b)\in\Z^2:3\mid a+b\}$, since $r=(2a-b)/3$, $s=(2b-a)/3$ and the roots of a monic integral cubic, if rational, are integral. After division of the coefficients by $3^4,3^6$ the roots become $r/9,s/9,-(r+s)/9$. Thus the excluded lattice is $9\Lambda$, of index $81$ in $\Lambda$. Modulo $27$ the excluded pairs are $(0,0),(9,18),(18,9)$ among $243$ admissible pairs. Equation~(5.3.9) of \cite{CKV} already includes the integrality factor $1/3$. The conditional exclusion is therefore $3/243=3^{-4}$, whereas the fraction in the ambient lattice is $3/729=3^{-5}$. The quotient $(1-3^{-5})/(1-3^{-4})=121/120$ is the ratio of these two normalizations of the local density at $3$. The exact counts above correspond to the conditional exclusion $3^{-4}$.
\end{remark}

\subsection{Total counts, trivial torsion and the dominance of \texorpdfstring{$C_2$}{C2}}\label{ss:totalproofs}
Here we prove the results of Section~\ref{trivial}. The common idea is that a curve which escapes the unconditional part of a count has small conductor and large height, and under \eqref{HM} Lemma~\ref{hmtail} bounds the number of such curves.

\begin{proof}[Proof of Proposition~\ref{totalsHM}]
We begin with the discriminant. Let $c_4(E)$ denote the invariant $c_4$ of a global minimal equation of $E$, and for $Z_0>0$ let $D_{\rm all}^{\pm}(X;Z_0)$ count the classes with $0<\pm\Delta_E\le X$ and $c_4(E)\le Z_0$. Chan and Koymans~\cite[Corollary~1.3]{CK} prove unconditionally that, for $Z_0\ge X^{2/3}$,
\[
 D_{\rm all}^{\pm}(X;Z_0)=c_\Delta^\pm X^{5/6}
  +O_\eps\big(Z_0^{\eps}\big(X^{2/3}+X^{1/6}Z_0^{1/4}\big)\big).
\]
We take $Z_0=X^{2/3}$, for which the error is $O_\eps(X^{2/3+\eps})$. It remains to show that the classes with $0<\pm\Delta_E\le X$ and $c_4(E)>X^{2/3}$ number $O_\eps(X^{2/3+\eps})$.

For such a class, the comparison $H(E)\asymp\max\{|c_4|^3,c_6^2\}$ of Section~\ref{whyordering} gives $H(E)\gg c_4(E)^3>X^2$, with an absolute implied constant. Ogg's formula~\cite{Ogg} (see~\cite[Chapter~IV, \S11]{SilAdv}) states that $v_p(N_E)=v_p(\Delta_E)+1-m_p$ at every prime $p$, where $m_p\ge1$ is the number of irreducible components of the special fibre of the minimal regular model of $E$ at $p$. Hence $v_p(N_E)\le v_p(\Delta_E)$ at every prime, so $N_E\le|\Delta_E|\le X$. We also need $j(E)\ne0,1728$ in order to apply Lemma~\ref{hmtail}. First, $j(E)\ne0$ because $c_4(E)\ne0$. Second, if $j(E)=1728$ then $c_6(E)=0$, and the identity $c_4^3-c_6^2=1728\Delta_E$ gives $c_4(E)^3=1728\Delta_E$, whence $c_4(E)\le12X^{1/3}<X^{2/3}$ once $X>1728$. Lemma~\ref{hmtail} with $Y\asymp X^2$ now bounds the number of these classes by $O_\eps(X^{1+\eps}X^{-1/3})=O_\eps(X^{2/3+\eps})$.

For the conductor we follow the proof of \cite[Theorem~1.1]{JOP}, which combines their Propositions~4.1 and~4.3. The second is unconditional. The first uses the hypothesis \hyperref[V]{(V)} only through their Proposition~3.2(1), namely the bound
\[
 \#\{[E]\in\E:j(E)\ne0,1728,\ N_E<X,\ H(E)/N_E>Y\}\ll_\eps X^{5/6+\eps}Y^{-1/6}
 \qquad(Y>0).
\]
This bound follows from \eqref{HM} directly, without (V). Indeed, each class in the set satisfies $H(E)^{1/6}>Y^{1/6}N_E^{1/6}$, hence
\[
 \frac{H(E)^{1/6}}{N_E^{1+\eps}}>Y^{1/6}N_E^{-5/6-\eps}>Y^{1/6}X^{-5/6-\eps},
\]
and comparison with the convergent sum $S_\eps$ gives at most $S_\eps X^{5/6+\eps}Y^{-1/6}$ classes.

We indicate how this bound enters. The proof of \cite[Proposition~4.1]{JOP} involves a truncation parameter $Q$ with $1\le Q\le X^{1/2}$, and it applies the bound twice. The first application, at $(X,Y)=(X,Q)$, discards the curves with $H(E)>XQ$. The second is at $(X,Y)=(X/\ell^8,Q/(32\ell^4))$ for each integer $\ell\ge1$ with $\ell^8<X$; here $\ell$ indexes the integral pairs $(\ell^4A_0,\ell^6B_0)$, with $(A_0,B_0)$ primitive, over which their sum runs. The second application gives $X^{5/6+\eps}Q^{-1/6}$ times a factor $\ll\ell^{-6}$, which is summable over $\ell$. The curves with $j(E)\in\{0,1728\}$ contribute $O_\eps(X^{1/2+\eps})$ unconditionally. Combined with the unconditional count of \cite[Proposition~4.3]{JOP}, this gives
\[
 N_{\rm all}(X)=c_NX^{5/6}+O_\eps\Big(X^{\eps}\big(X^{5/6}Q^{-1/6}+X^{1/3}Q^{4/3}\big)\Big),
\]
and the choice $Q=X^{1/3}$ makes both terms $X^{7/9+\eps}$. The count in \cite{JOP} is for $N_E<X$; applying it with $\lfloor X\rfloor+1$ in place of $X$ gives the same formula for $N_E\le X$. Thus the proof of \cite[Theorem~1.1]{JOP}, with \eqref{HM} in place of (V), gives \eqref{JOPcount}.
\end{proof}

\begin{proof}[Proof of Corollary~\ref{trivialcor}]
For each sign the trivial count is $D_{\{0\}}^\pm(X)=D_{\rm all}^\pm(X)-D_*^\pm(X)$. By Theorem~\ref{thD} and \eqref{nontriv}, unconditionally
\[
 0\le D_*^\pm(X)\le D_*(X)\ll X^{1/2}\log X .
\]
This is smaller than both error terms in (i) and (ii), since $1/6+1/(4\lambda)\ge2/3>1/2$. Inserting the total count \eqref{CKcount} and this bound for $D_*^\pm(X)$ into the identity above proves (i). Summing over the two signs and using \eqref{CKsum} instead proves (ii).

For (iii), we insert into the same identity the discriminant formula of Proposition~\ref{totalsHM} and the same bound for $D_*^\pm(X)$. For the conductor, $N_{\{0\}}(X)=N_{\rm all}(X)-N_*(X)$, and Theorem~\ref{thN} with \eqref{nontriv} gives $N_*(X)\ll X^{3/4}=o(X^{7/9})$ under \eqref{HM}. Inserting this and the conductor formula of Proposition~\ref{totalsHM} completes the proof.
\end{proof}

\begin{proof}[Proof of Corollary~\ref{density}]
We first show, unconditionally, that $D_{\rm all}(X)\gg X^{5/6}$ and $N_{\rm all}(X)\gg X^{5/6}$. Let $y^2=x^3+Ax+B$ be the primitive short equation of $E$. Its discriminant $\Delta_{\rm short}=-16(4A^3+27B^2)$ is $\Delta_E$ times a twelfth power (Section~\ref{whyordering}), so
\[
 |\Delta_E|\le|\Delta_{\rm short}|\le16\bigl(4|A|^3+27B^2\bigr)\le32H(E).
\]
By Ogg's formula, as in the proof of Proposition~\ref{totalsHM}, also $N_E\le|\Delta_E|$. Every curve with $H(E)\le X/32$ is therefore counted by both $D_{\rm all}(X)$ and $N_{\rm all}(X)$. By the height count of Section~\ref{whyordering} there are $c_H(X/32)^{5/6}+O(X^{1/2})\gg X^{5/6}$ such curves.

Dividing the bounds $D_*(X)\ll X^{1/2}\log X$ (unconditional) and $N_*(X)\ll X^{3/4}$ (under \eqref{HM}) of \eqref{nontriv} by these lower bounds gives the two estimates, since $1/2-5/6=-1/3$ and $3/4-5/6=-1/12$. For the two equivalences we use the asymptotic formulas \eqref{nontriv} in the numerators, and in the denominators the formulas $D_{\rm all}(X)\sim c_\Delta X^{5/6}$ and $N_{\rm all}(X)\sim c_NX^{5/6}$ of Proposition~\ref{totalsHM}, or \eqref{CKsum} for the discriminant under $abc$.
\end{proof}

\begin{proof}[Proof of Corollary~\ref{c2dominates}]
In each ordering, $1-\mathcal A_{C_2}(X)/\mathcal A_*(X)$ is the ratio of the count for the thirteen nontrivial groups other than $C_2$ to the count $\mathcal A_*(X)\ge\mathcal A_{C_2}(X)$, where $\mathcal A$ stands for $H$, $D$ or $N$. By Table~\ref{groups} every group $G\ne\{0\},C_2$ has $d(G)\ge3$.

By height, Harron and Snowden~\cite{HS} give $H_{C_2}(X)\asymp X^{1/2}$ and $H_G(X)\ll X^{1/3}$ for the other groups, so the ratio is $O(X^{1/3-1/2})=O(X^{-1/6})$. By discriminant, Theorem~\ref{thD} gives $D_{C_2}(X)\asymp X^{1/2}\log X$, since $A_{C_2}^+>0$, and $D_G(X)\ll X^{1/3}\log X$ for the other groups, so the ratio is $O(X^{-1/6})$. By conductor, under \eqref{HM}, Theorem~\ref{thN} gives $N_{C_2}(X)\asymp X^{3/4}$, since $C_{C_2}^+>0$, and $N_G(X)\ll X^{6/(6+3)}=X^{2/3}$ for the other groups, so the ratio is $O(X^{2/3-3/4})=O(X^{-1/12})$.
\end{proof}

\section{Coefficients and numerical values}\label{numerics}
This final section is a guide to the constants. Table~\ref{coeffs} lists, for each group and each sign, the value of the coefficients $A_G^\sigma$, $B_G^\sigma$ and $C_G^\sigma$ of Theorems~\ref{thD}, \ref{thN} and~\ref{thNH}, or the equation that defines them, and Section~\ref{guide} explains how to read it. We also recall the two constants for trivial torsion. Section~\ref{ss:numvalues} gives numerical estimates for all the coefficients in Table~\ref{nums} and derives from them the ratios $\kappa_\Delta$ and $\kappa_N$ of the comparison in Section~\ref{opening}. Section~\ref{ss:convergence} records how slowly the leading terms are approached, and notes the presence of secondary terms in the discriminant counts for $C_2\times C_2$ and $C_5$ (Remark~\ref{secondary}). Nothing in this section is used in the proofs.

\subsection{Where to find the coefficients}\label{guide}
For discriminants, Table~\ref{coeffs} distinguishes the four groups with a logarithmic term from the remaining groups. For conductors the same formula applies to every nontrivial group.

To illustrate how to use Table~\ref{coeffs}, take $G=C_6$. The positive count uses the progression constants in \eqref{progress}, obtained from the regularized lengths of Section~\ref{realsections}. For the negative count the subtraction vanishes, and \eqref{second} reduces to the area formula \eqref{finiteconstant} by Section~\ref{bothconst}.

\begin{table}[!ht]
\caption{Coefficients in Theorems~\ref{thD} and~\ref{thN}. Each entry gives the value or the equation defining it. The symbol $\pm$ means that the formula applies separately to each sign.}\label{coeffs}
\centering\small
\renewcommand{\arraystretch}{1.5}
\begin{tabular*}{0.96\textwidth}{@{\extracolsep{\fill}}lcccc@{}}
\toprule
$G$ & $\sigma$ & $A_G^\sigma$ & $B_G^\sigma$ & $C_G^\sigma$\\
\midrule
$C_2$ & $+$ & $17/(24\zeta(6))$ & \eqref{second} & \eqref{condconst}\\
      & $-$ & $0$ & $17\pi/(48\zeta(6))$ & \eqref{condconst}\\
$C_3$ & $\pm$ & $1/(4\zeta(4))$ & \eqref{second} & \eqref{condconst}\\
$C_4$ & $+$ & $3/(8\zeta(3))$ & \eqref{second} & \eqref{condconst}\\
      & $-$ & $0$ & $3\pi\sqrt2/(8\zeta(3))$ & \eqref{condconst}\\
$C_6$ & $+$ & $5/(24\zeta(2))$ & \eqref{second} & \eqref{condconst}\\
      & $-$ & $0$ & \eqref{finiteconstant} & \eqref{condconst}\\
\midrule
$C_n$, $n=5,7,8,9,10,12$ & $\pm$ & $0$ & \eqref{finiteconstant} & \eqref{condconst}\\
$C_2\times C_m$, $m=2,4,6,8$ & $+$ & $0$ & \eqref{finiteconstant} & \eqref{condconst}\\
 & $-$ & $0$ & $0$ & $0$\\
\midrule
$\{0\}$ & \multicolumn{4}{c@{}}{$c_\Delta$ and $c_N$ in \eqref{totals} after summing over signs}\\
\bottomrule
\end{tabular*}
\end{table}

For the ten nontrivial groups outside the four logarithmic cases, the area $V_F^\sigma$ in \eqref{finiteconstant} is defined in Lemma~\ref{sector}. The exponent $u_p$ in that formula measures the change from the model discriminant to the minimal discriminant (Lemma~\ref{scale}). In \eqref{condconst} the local exponent is $q_p=v_p(P)-f_p$, where $f_p$ is the conductor exponent. Both formulas use the ambient Haar measure on $\Z_p^2$, so that the local factors already account for primitivity.

\smallskip\noindent\emph{The two constants for trivial torsion.} By Section~\ref{trivial} these are the constants for the total counts in Section~\ref{unrestricted}. Write $F_0(A,B)=4A^3+27B^2$ and $V_\infty=\vol\{(A,B)\in\R^2:0<|F_0(A,B)|<1\}$. For each prime $p$ let $\mu_p(j)$ be the measure of the nonsingular short equations $y^2=x^3+Ax+B$ with $(A,B)\in\Z_p^2$ primitive at $p$ and
\[
 v_p(16F_0(A,B))-f_p=j,
\]
where $f_p$ is the conductor exponent of the curve. Here primitivity excludes the pairs with $p^4\mid A$ and $p^6\mid B$, and the ambient measure of $\Z_p^2$ is one. By Chan and Koymans~\cite[(1.1) and Theorem~1.1]{CK} and Jeong, Oh and Park~\cite[(7)]{JOP}, respectively,
\begin{equation}\label{totals}
\begin{aligned}
 c_\Delta&=\frac{\sqrt3(1+\sqrt3)}{10\zeta(10)}
                \int_1^\infty\frac{\dd t}{\sqrt{t^3-1}},\\
 c_N&=16^{-5/6}V_\infty\prod_p\left(\sum_{j\ge0}p^{5j/6}\mu_p(j)\right).
\end{aligned}
\end{equation}

\subsection{Numerical values}\label{ss:numvalues}
The coefficients resolve the comparison at the beginning of the paper. Put $G'=C_2\times C_2$. Since all curves with full rational two-torsion have positive discriminant, Theorems~\ref{thD} and~\ref{thN} give
\begin{align*}
 \kappa_\Delta=\lim_{X\to\infty}\frac{D_{C_3}(X)}{D_{G'}(X)\log X}
  &=\frac{1}{2\zeta(4)B_{G'}^+}=\frac{4^{5/3}}{7\,\mathrm B(1/3,1/3)}\approx 0.27168538,\\
 \kappa_N=\lim_{X\to\infty}\frac{N_{C_3}(X)}{N_{G'}(X)}
  &=\frac{C_{C_3}^++C_{C_3}^-}{C_{G'}^+}\approx 0.16164108
  \qquad\text{under \eqref{HM}}.
\end{align*}
The closed form for $\kappa_\Delta$ comes from one for $B_{G'}^+$. In \eqref{finiteconstant} the area is $V_F^+=\vol\{|ab(a-b)|\le1/4\}=3\cdot4^{-2/3}\,\mathrm B(1/3,1/3)$ by the integral evaluated in the proof of Proposition~\ref{reverse}, the multiplicity is $m_{G'}=6$, and the product over the primes is \eqref{mass22}. Hence
\[
 B_{C_2\times C_2}^+=\frac{7\,\mathrm B(1/3,1/3)}{8\cdot4^{2/3}\,\zeta(4)}=1.70038299\ldots .
\]
The near equality in height order and the reversal in conductor order concern only the leading constants, because the two groups have the same $d$. When two groups have different values of $d$, the one with smaller $d$ predominates in all three orderings, since $1/d$ and $6/(6+d)$ are both strictly decreasing in $d$.

In Table~\ref{nums} the negative values of $B_{C_2}^+$ and $B_{C_3}^+$ are constant terms beside positive multiples of $\log X$.

\begin{table}[!ht]
\caption{Numerical estimates for the coefficients in Table~\ref{coeffs}. The signs refer to $\Delta_E$ in both orderings. Zeros are exact. The last row combines the two signs.}\label{nums}
\centering\footnotesize
\setlength{\tabcolsep}{3pt}
\renewcommand{\arraystretch}{1.17}
\begin{tabular*}{\textwidth}{@{\extracolsep{\fill}}lrrrrrr@{}}
\toprule
&\multicolumn{4}{c}{Minimal discriminant}&\multicolumn{2}{c}{Conductor}\\
\cmidrule(lr){2-5}\cmidrule(l){6-7}
$G$&$A_G^+$&$A_G^-$&$B_G^+$&$B_G^-$&$C_G^+$&$C_G^-$\\
\midrule
$C_{2}$ & $0.69625809$ & $0$ & $-1.43274777$ & $1.09367964$ & $212.00194635$ & $87.81408143$\\
$C_{3}$ & $0.23098460$ & $0.23098460$ & $-0.57328490$ & $0.68359426$ & $5.12062645$ & $10.24125289$\\
$C_2\times C_2$ & $0$ & $0$ & $1.70038299$ & $0$ & $95.03697480$ & $0$\\
$C_{4}$ & $0.31196526$ & $0$ & $0.44959379$ & $1.38602515$ & $28.54265095$ & $17.64032842$\\
$C_{5}$ & $0$ & $0$ & $1.27863676$ & $2.21466382$ & $1.10940610$ & $2.67985584$\\
$C_{6}$ & $0.12665148$ & $0$ & $1.40497353$ & $1.19366207$ & $14.97261168$ & $6.56906248$\\
$C_2\times C_4$ & $0$ & $0$ & $1.27863676$ & $0$ & $5.21085067$ & $0$\\
$C_{7}$ & $0$ & $0$ & $0.34385727$ & $0.88644185$ & $0.42883034$ & $1.24067982$\\
$C_{8}$ & $0$ & $0$ & $1.63147552$ & $0.62065708$ & $2.39016357$ & $1.57124228$\\
$C_2\times C_6$ & $0$ & $0$ & $0.75960247$ & $0$ & $2.37713932$ & $0$\\
$C_{9}$ & $0$ & $0$ & $0.28373876$ & $0.70917285$ & $0.30005692$ & $0.85607458$\\
$C_{10}$ & $0$ & $0$ & $1.38443375$ & $0.46515578$ & $1.83059118$ & $0.86102064$\\
$C_{12}$ & $0$ & $0$ & $0.99089785$ & $0.44316119$ & $1.18194099$ & $0.76289753$\\
$C_2\times C_8$ & $0$ & $0$ & $0.35466119$ & $0$ & $0.54053646$ & $0$\\
\midrule
$\{0\}$ & \multicolumn{4}{c}{$c_\Delta\approx 1.14810795$} & \multicolumn{2}{c@{}}{$c_N\approx 91.04838404$}\\
\bottomrule
\end{tabular*}
\end{table}

Two entries of Table~\ref{nums} coincide, namely $B_{C_5}^+$ and $B_{C_2\times C_4}^+$. This is not a misprint. For $C_2\times C_4$ the area in \eqref{finiteconstant} is
\[
 \int_\R|t|^{-1/3}\,|t+4|^{-2/3}\,|t+8|^{-1/3}\dd t=2^{1/3}\,\mathrm B(1/6,2/3),
\]
and the corresponding area for $C_5$ with $\sigma=+1$ agrees with this value to the eighteen digits computed, while for $\sigma=-1$ it is $\sqrt3$ times as large to fifteen digits. The arithmetic factors, divided by $m_G$, are both $1/(4\zeta(2))$ numerically. We have not looked for a proof of these two identities.

The code and the computational notes that accompany this paper~\cite{Code} explain how we evaluated the real integrals and Euler products. They are available at \url{https://github.com/adrianbs11/elliptic-torsion-counts}. The eight decimal places reflect agreement between two computations with different parameters. We do not claim certified error bounds for the numerical entries.

\subsection{Rate of convergence}\label{ss:convergence}
The leading terms of Theorems~\ref{thD} and~\ref{thN} are approached slowly, and a comparison of Table~\ref{nums} with tables of curves must take this into account. We record some exact counts, obtained with the scripts \texttt{convergence.py} and \texttt{Three\_torsion\_check.py} of~\cite{Code}.

\smallskip\noindent\emph{Minimal discriminant.}
Table~\ref{conv} lists the number of curves with $|\Delta_E|\le X$ whose torsion contains $C_3$, $C_2\times C_2$, respectively $C_5$, beside the main term $X^{1/d}(A_G^\sigma\log X+B_G^\sigma)$ of Theorem~\ref{thD} for the group itself.

\begin{table}[!ht]
\caption{Exact counts of curves with $0<\sigma\Delta_E\le X$ whose torsion contains $G$, and the main term of Theorem~\ref{thD} for $G$.}\label{conv}
\centering\small
\begin{tabular}{@{}lcrrr@{}}
\toprule
$G$ & $\sigma$ & $X$ & count & main term\\
\midrule
$C_3$ & $+$ & $10^{12}$ & $58080$ & $58091$\\
 & & $10^{15}$ & $740421$ & $740464$\\
 & & $10^{18}$ & $9000335$ & $9000226$\\
 & & $10^{21}$ & $105956060$ & $105958107$\\
\midrule
$C_3$ & $-$ & $10^{12}$ & $70658$ & $70659$\\
 & & $10^{15}$ & $866127$ & $866152$\\
 & & $10^{18}$ & $10257094$ & $10257105$\\
 & & $10^{21}$ & $118526894$ & $118526899$\\
\midrule
$C_2\times C_2$ & $+$ & $10^{9}$ & $1345$ & $1700$\\
 & & $10^{12}$ & $15005$ & $17004$\\
 & & $10^{15}$ & $158783$ & $170038$\\
 & & $10^{18}$ & $1637155$ & $1700383$\\
\midrule
$C_5$ & $+$ & $10^{12}$ & $51$ & $128$\\
 & & $10^{18}$ & $738$ & $1279$\\
 & & $10^{24}$ & $8887$ & $12786$\\
\midrule
$C_5$ & $-$ & $10^{12}$ & $150$ & $221$\\
 & & $10^{18}$ & $1667$ & $2215$\\
 & & $10^{24}$ & $18282$ & $22147$\\
\bottomrule
\end{tabular}
\end{table}

For $C_3$ the counts agree with the main term to within $0.02\%$ for both signs. The differences are far smaller than the number of curves with strictly larger torsion, which is of order $X^{1/6}\log X$ for positive and $X^{1/6}$ for negative discriminants. Thus, at the displayed values, the main term of Theorem~\ref{thD} approximates the number of curves whose torsion contains $C_3$ more closely than the number with torsion exactly $C_3$. Both statements are consistent with the theorem, whose error term exceeds $X^{1/6}\log X$.

For $C_2\times C_2$ and $C_5$ the deficits are systematic.

\begin{remark}[Secondary terms]\label{secondary}
The deficits for $C_2\times C_2$ and $C_5$ in Table~\ref{conv} are secondary terms: the discriminant counts for these two groups have negative terms of order $X^{1/4}$ and $X^{1/7}$, respectively, below the main terms of Theorem~\ref{thD}. Secondary terms in the discriminant counts, for these and for the other families, will be treated in a separate paper by the author.
\end{remark}

\smallskip\noindent\emph{Conductor.}
Here the convergence is slower still. The Euler factors in \eqref{condconst} are $1+O(p^{\alpha-2})$ with $\alpha$ close to one, and the weights $p^{\alpha q_p}$ give a substantial share of the main term to curves with a large quotient $|P|/N_E$, which typically have parameters far beyond the natural scale $X^{1/L}$. Table~\ref{convN} lists exact counts by conductor, obtained from the $L$-functions and modular forms database~\cite{LMFDB}, which contains every elliptic curve over $\Q$ of conductor at most $500000$.

\begin{table}[!ht]
\caption{Curves with torsion exactly $C_3$, respectively $C_2\times C_2$, and $N_E\le X$, from~\cite{LMFDB}, with the main terms $C_GX^{2/3}$ of Theorem~\ref{thN}, summed over signs.}\label{convN}
\centering\small
\begin{tabular}{@{}rrrrrrrr@{}}
\toprule
$X$ & $C_3$ & main term & quotient & $C_2\times C_2$ & main term & quotient & ratio\\
\midrule
$10^4$ & $2375$ & $7130$ & $0.33$ & $3595$ & $44112$ & $0.08$ & $0.661$\\
$10^5$ & $15065$ & $33096$ & $0.46$ & $26533$ & $204751$ & $0.13$ & $0.568$\\
$5\cdot10^5$ & $51405$ & $96774$ & $0.53$ & $99933$ & $598695$ & $0.17$ & $0.514$\\
\bottomrule
\end{tabular}
\end{table}

Both counts reach only a fraction of their main terms, and this fraction grows slowly with $X$. The reversal of the comparison in Section~\ref{opening} is nevertheless already visible: $C_2\times C_2$ is the more frequent group at each of these bounds, and the ratio of the two counts decreases from $0.66$ to $0.51$, in the direction of $\kappa_N\approx0.16$. For $C_2$ the asymptotic regime is further away still. At $X=5\cdot10^5$ the leading term $(C_{C_2}^++C_{C_2}^-)X^{3/4}\approx5.6\cdot10^6$ of Theorem~\ref{thN} exceeds the leading term $c_NX^{5/6}\approx5.1\cdot10^6$ for all curves, since the inequality $(C_{C_2}^++C_{C_2}^-)X^{3/4}<c_NX^{5/6}$ holds only for $X>1.6\cdot10^6$; the true total is $N_{\rm all}(5\cdot10^5)=3064705$.

\section*{Acknowledgements}
The author gratefully acknowledges the Centro de Investigaci\'on en Matem\'atica Pura y Aplicada (CIMPA) and the School of Mathematics of the University of Costa Rica for their administrative assistance and support throughout this project. This work was carried out as part of the research project 821-C5-139, led by the author and registered with the Vicerrector\'ia de Investigaci\'on of the University of Costa Rica.

\section*{Declaration of generative AI use}
During the preparation of this work the author initially used ChatGPT (OpenAI, models GPT Astra~6.2 and~6.3) to explore the main questions of the paper, to carry out numerical experiments, and to draft an initial version of the manuscript. The author subsequently used both ChatGPT and Claude (Anthropic, models Opus~5.5, Opus~5.6 and Fable~5.2) to revise the paper, through a continuous process of revision, rewriting and adjustment carried out with these models. The author takes full responsibility for the contents of the paper.

\printbibliography
\end{document}